\documentclass[letterpaper]{article}

\usepackage[T1]{fontenc}

\usepackage{geometry}
\usepackage{setspace}

\usepackage[style = chem-acs, natbib = true]{biblatex}
\usepackage{graphicx}
\usepackage{float}
\newfloat{scheme}{htbp}{los}
\floatname{scheme}{Scheme}
\floatname{chart}{Chart}
\newfloat{graph}{htbp}{loh}

\usepackage{chemformula} 
\usepackage[version = 4]{mhchem}

\usepackage{amsmath}
\usepackage{makecell}
\usepackage{booktabs}   
\usepackage{multirow}   
\usepackage{rotating}   
\usepackage{placeins}   
\usepackage{etoolbox}   
\usepackage{pifont}

\usepackage{nomencl}
\makenomenclature
\usepackage[hidelinks]{hyperref}
\usepackage[capitalise, nameinlink]{cleveref}
\crefname{table}{Tab.}{Tab.}

\usepackage{authblk}
\author[1,2]{Ariana Y. Ojeda-Paredes}
\author[1]{Manuel Dahmen*}
\affil[1]{Forschungszentrum J\"ulich GmbH, Institute of Climate and Energy Systems, Energy Systems Engineering (ICE-1), 52425 J\"ulich, Germany}
\affil[2]{RWTH Aachen University, 52062 Aachen, Germany}

\title{Optimal design and flexible operation of an integrated pulp and paper mill and its local energy supply system}

\date{*Email: m.dahmen@fz-juelich.de}

\begin{document}

\maketitle

\begin{abstract}
This work studies the design and flexible operation of an integrated pulp and paper mill and its local energy supply system with on-site variable renewable electricity (VRE) generation. We formulate a simultaneous design and scheduling model including pulping, steam and electricity generation, and battery, steam and material storage, for three packaging paper grades with different pulp compositions. VRE generation reduces the total annualized cost (TAC) and global warming impact (GWI), and coupling it with the process saves 43 and 17 EUR/t\textsubscript{paper} for the grid-dependent folding boxboard and testliner, against 3 EUR/t\textsubscript{paper} for the nearly self-sufficient kraftliner. Flexible operation reduces the GWI of these grades by up to 35\%, but the TAC by 1.5\% at most, as oversizing process units offsets 25 to 68\% of electricity cost savings. Thus, grid-dependent mills benefit most from coupling VRE generation with the process, whereas the economic benefit of flexibility is limited by its investment.
\end{abstract}

\section{Introduction} \label{sec:intro} 

Pulp and paper production is an energy-intensive process. In 2019, the German pulp and paper industry (PPI) used approximately 58 TWh of primary and secondary energy, representing 8\% of the final energy use of the manufacturing industry \citep{Moennig2024}. Despite a growing share of alternative fuels, around 16 TWh in 2024 \citep{Papierindustrie2025}, fossil fuels remain the main energy source. For instance, natural gas alone represents around 54\% (20.7 TWh) of total fuel demand. This dependence on fossil fuels is a major driver of the global warming impact (GWI) of the sector, making the transition away from fossil energy carriers a priority for the PPI.

A wide range of mitigation strategies have been explored in the literature. These include fuel switching from fossils to carbon neutral fuels (see, e.g., \cite{CIAMBELLOTTI2025, MAKI2021106036, MATI2023100114}), implementation of high efficiency cogeneration systems (see, e.g., \cite{Gambini2019}), and advanced heat recovery systems such as industrial heat pumps (see, e.g., \cite{Ciambelloti2024, MOSTAFABABAEI2025138881}). In addition, research is focused on the electrification of heat supply in PPI (see, e.g., \cite{Marsidi2018}). For instance, electric boilers could replace natural gas boilers to decarbonize steam generation, especially in regions with increasingly decarbonized power grids due to renewable integration \citep{Tello2025, GONZALEZ2025146196}. 

Beyond the technology-oriented studies, mathematical optimization has been widely applied to evaluate energy efficiency and emission reduction measures in PPI. For instance, \citet{ZENG2018542} integrated process modeling and energy-efficient scheduling for the drying section of a tissue paper mill, demonstrating substantial energy-saving potential. Likewise, \citet{MESFUN201398} applied process integration techniques to optimize the evaporation train and cogeneration system configuration in a kraft pulp and paper mill, aiming to minimize thermal energy demand. \citet{MARSHMAN20103514} focused on optimizing cogeneration operation to enhance thermal efficiency and improve the economic performance of a pulp and paper mill.

In parallel, demand response (DR) strategies have been investigated to reduce energy costs by shifting electricity consumption in response to time-varying electricity prices, e.g., for energy-intensive industries in Germany within the Kopernikus project SynErgie \citep{Sauer2022}. In the PPI, \citet{HELIN20171681} developed an optimization model to assess the DR potential of a Finnish pulp and paper mill with mechanical pulping, showing that although technical flexibility exists, the profitability of participating in regulating power markets is limited by the costs of deviating from a production schedule optimized against spot prices. Moreover, \citet{HERRE2020115857} assessed the DR potential of a Swedish pulp and paper mill that integrates electric boilers and steam accumulation, finding that optimizing the production schedule against spot price forecasts can lead to energy cost savings of up to 7.4\%.

These studies demonstrate that integrating design-level and operational-level optimization can enhance energy efficiency, reduce emissions, and improve economic performance in the PPI.

In addition to the energy efficiency measures and demand-side strategies described previously, on-site renewable electricity generation, especially from solar photovoltaic (PV) and wind power, is gaining interest in the PPI as a complementary decarbonization route \citep{CEPI2024}. With renewables accounting for more than 60\% of its primary energy use, the European PPI is already regarded as the largest industrial producer and consumer of clean energy \citep{CEPI2025}. Consequently, several studies have investigated the potential of pulp and paper mills to operate as energy prosumers. For example, \citet{INGVARSSON2023100401} developed a dispatch optimization model for a chemical pulp mill, showing that coordinated control of steam and electricity subsystems can shift electricity exports to high-price periods, resulting in electricity market revenues by up to 8\% without impacting pulp output.

Although existing studies address energy efficiency improvements, carbon mitigation strategies, and demand-side flexibility, most contributions focus on specific subsystems or isolated technologies, e.g., drying optimization \citep{ZENG2018542}, steam electrification in pulp production \citep{HERRE2020115857}, or turbine configurations \citep{Gambini2019}, without addressing the broader interactions within a fully integrated pulp and paper plant. Moreover, existing works on prosumer behavior typically focus on operational strategies in response to market signals, without considering how the choice and configuration of energy technologies (e.g., boilers, turbines, renewables) and their internal interactions (e.g., between heat and electricity subsystems) influence the flexibility of the pulp and paper mills. To the best of our knowledge, an integrated approach that couples process flexibility with on-site renewable generation of an integrated pulp and paper mill to evaluate the process configurations under time-varying electricity prices has not been proposed yet, in particular not with simultaneous design and operation decisions.

\begin{figure}[!ht]
\centering
  \includegraphics[width=1\textwidth]{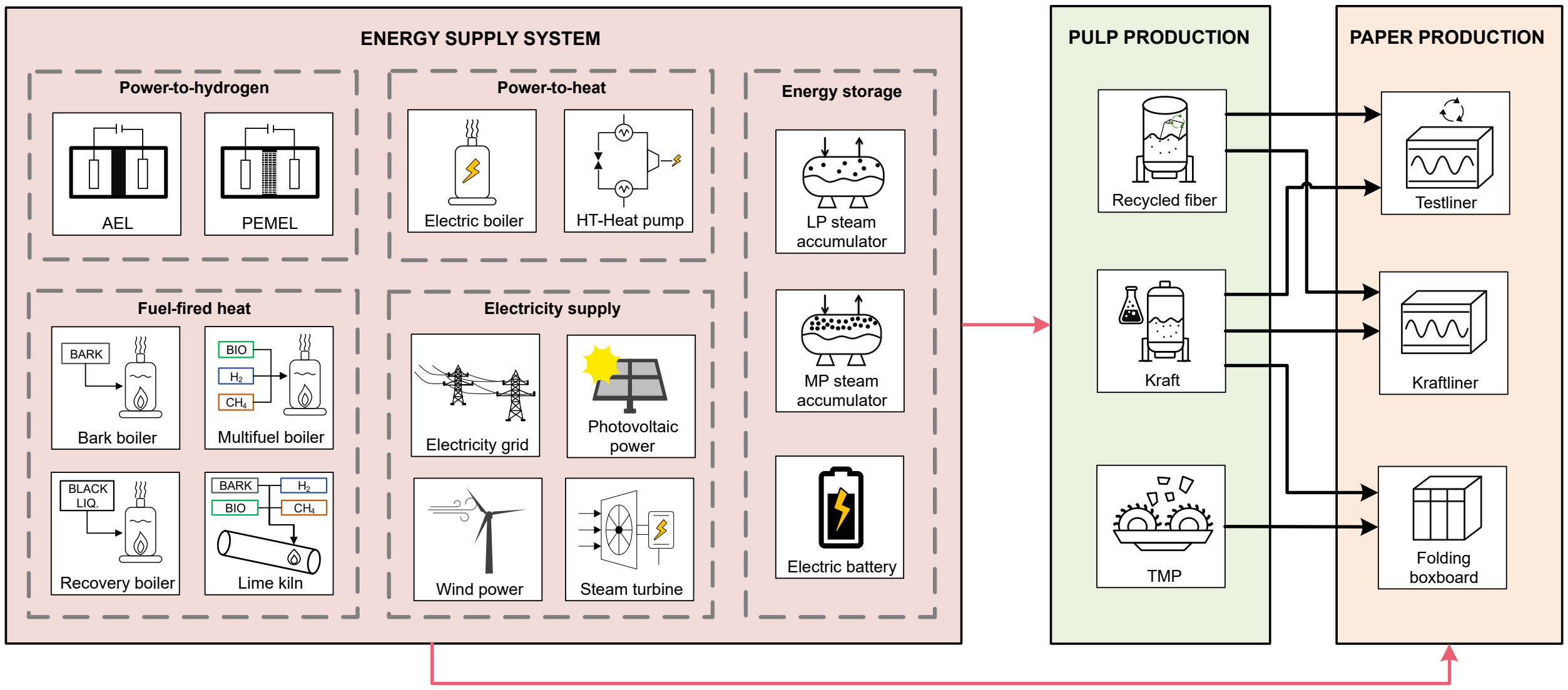}
\caption{Technology options in a pulp and paper production plant and its energy supply system. The steam turbine is operated in cogeneration, i.e., it expands the high-pressure steam of the recovery boiler to supply medium- and low-pressure steam while generating electricity. These icons are used throughout the results section to indicate the selected technologies.
\label{fig:super_intro}
} 
\end{figure}

We propose a superstructure optimization approach for the simultaneous design and operation of an integrated pulp and paper production site, i.e., including both pulping and papermaking units, and its local energy supply system, and apply it to three packaging paper and board grades. To this end, we build on superstructure optimization \citep{biegler1997}, similar to our previous works on Ordinary Portland cement production \citep{OJEDAPAREDES2025109200} and low-carbon concrete production \citep{OJEDAPAREDES2026109750}, to identify the best combination of technologies and their optimal operation. The superstructure model includes various technologies for on-site electricity generation, i.e., a steam turbine operated in cogeneration, and variable renewable electricity (VRE) generation (PV and wind power). Steam can be supplied by fuel-fired technologies (multi-fuel boiler, bark boiler, and recovery boiler) or by power-to-heat technologies (electric boiler and high-temperature heat pump (HT-HP)), where the high-pressure steam of the recovery boiler is expanded in the steam turbine to supply medium- and low-pressure steam. The multi-fuel boiler can be operated with external biomass (wood chips), natural gas, or hydrogen. The model further includes three pulping routes (chemical, thermomechanical, and recycled fiber pulping), which allow the production of three packaging paper and board grades. The grades differ in their pulp composition and therefore in their energy demand, which allows us to assess the local energy supply system under different process conditions. The different technology options are illustrated in \cref{fig:super_intro}. Based on the superstructure model, we formulate a bi-objective optimization problem that determines the design and operational decisions simultaneously under time-varying electricity prices, minimizing the total annualized cost (TAC) and the GWI. We further quantify the synergy between the VRE units and the flexible process operation, i.e., how much of the achievable benefit results from installing the units and how much from coupling them to the process, and analyze how the admissible VRE capacity affects this synergy.

The article is structured as follows. \cref{sec:process} introduces the pulp and paper production process, the superstructure technologies, and the main modeling assumptions and parameters. \cref{sec:equations} details the mathematical model, solution strategy, and scenarios. \cref{sec:Results} discusses the optimal designs, the impact of flexible operation, and the integration savings. Finally, \cref{sec:conclusion} provides concluding remarks.

\FloatBarrier

\section{System description} \label{sec:process}

In this section, we describe the reference integrated pulp and paper production process (\cref{sec:pulp_and_paper}) and the technologies included in the superstructure (\cref{sec:superstructure}), together with the commodity prices, CO\textsubscript{2} certificate costs (\cref{sec:comm_prices}) and emission factors (\cref{sec:emissions}) used in the economic and environmental assessment.

\subsection{Pulp and paper production} \label{sec:pulp_and_paper}

\begin{figure}[!ht]
\centering
  \includegraphics[width=1\textwidth]{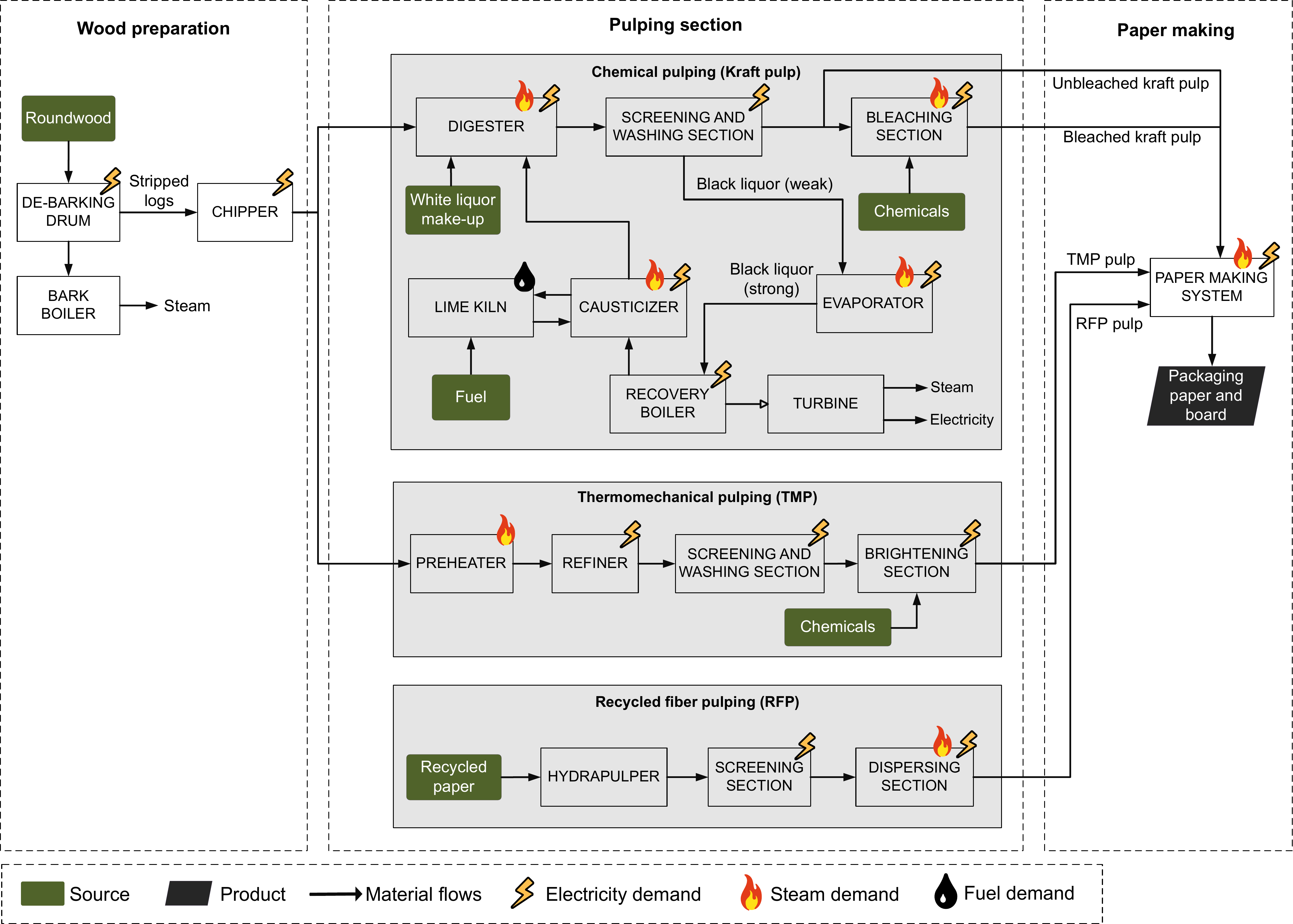}
\caption{Process flowsheet of the reference integrated pulp and paper production system considered in this study, based on process descriptions from \citep{BAT_Suhr_2015, Kuparinen2019, Rahnama2021}. The gray rectangles represent the considered technologies to produce pulp: chemical, thermomechanical and recycled fiber pulping.
\label{fig:process_PP}
} 
\end{figure}

The reference papermaking process considered in this study is defined based on integrated pulp and paper mill configurations described in the Best Available Techniques Reference Document \citep{BAT_Suhr_2015}, complemented with process descriptions and modeling data reported in previous studies \citep{ICF2015, Kuparinen2019, Rahnama2021}. Producing paper from virgin wood involves three main stages: wood preparation, pulping, and paper making, see \cref{fig:process_PP}. In addition, recovered paper is included as an alternative fiber source, allowing recycled fiber pulping to supply pulp to the paper making system.

\FloatBarrier

In the wood preparation section, roundwood (logs with bark) enters the debarking unit, where the bark is removed and subsequently valorized by combustion in a boiler to produce steam. The debarked logs are then transported to the chipper and converted into wood chips. As we neglect deicing of wood logs, only electrical energy is required in the wood preparation section. 

In the pulping section, the fibers are liberated from the wood matrix and converted into pulp for the paper machine. Pulp can be produced through different routes, as commonly reported in the literature (see, e.g., \cite{BAT_Suhr_2015, Li2023_PulpingReview}). In this study, pulp production is represented through chemical pulping, thermomechanical pulping (TMP), and recycled fiber pulping (RFP), as these routes allow capturing the main energy demands and integration opportunities relevant for the system boundaries of an industrial integrated pulp and paper mill. A detailed description of each pulping technology is provided in \cref{sec:pulping}.

After pulping, the produced pulp streams are fed to the paper making system, where they are mixed, diluted with water, and converted into the final paper product. In industrial mills, paper production takes place in a continuous paper machine that integrates several process steps, such as sheet forming, pressing, drying, surface treatment, and calendering. Given the high level of integration of these operations, we do not model them individually in this study. Instead, we represent the paper making stage as a single aggregated unit describing the continuous conversion of pulp into paper. Furthermore, we assume packaging paper and board as the reference product, as it represents the dominant paper category in Germany, accounting for approximately 58.9\% of total paper production in 2022 \citep{Papierindustrie2024}.

The PPI exhibits a wide range of production scales depending on the product type and mill configuration. Typical paper machine capacities range from approximately 250,000 t/y for printing and writing grades to up to 400,000 t/y for case materials, whereas smaller capacities are commonly observed for tissue (around 60,000 t/y) and cartonboard (approximately 150,000 t/y) \citep{BAT_Suhr_2015}. In the case of integrated mills, i.e., mills combining pulp and paper production, reported capacities vary depending on the product mix. For example, corporate reports from major European producers indicate annual paper production capacities in the range of approximately 115,000 to 260,000 t/y for integrated mills producing packaging and speciality papers \citep{Sappi2025}. Based on this information, we consider an industrial-scale integrated pulp and paper production site with a production capacity of 200,000 tonnes of paper and board products per year. Similar to \citet{Kuparinen2019}, we assume an operational period of 350 days per year.

\begin{sidewaysfigure}[ht!]
    \includegraphics[width=1 \textwidth]{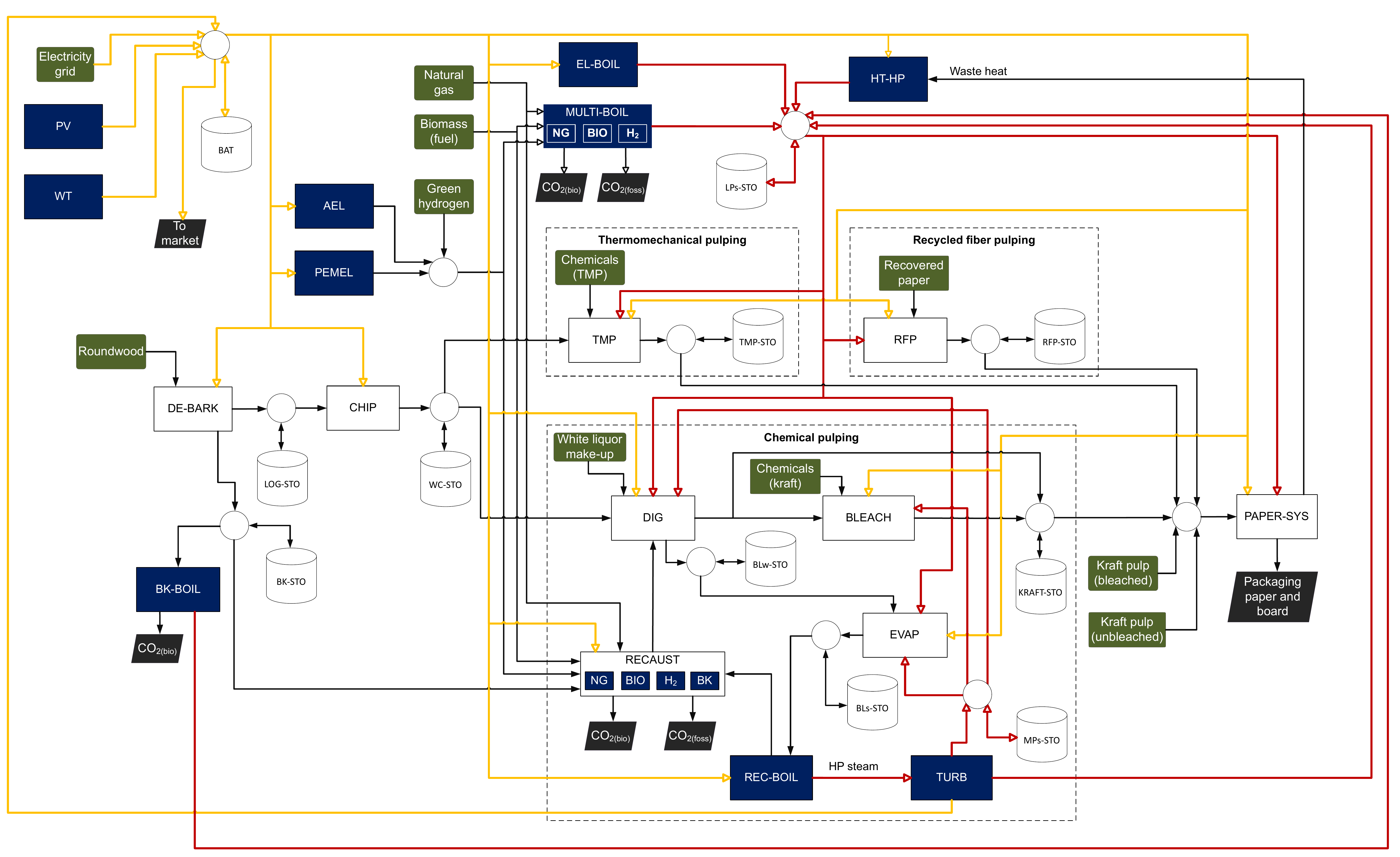}
    \caption{Superstructure of pulp and paper (P\&P) production. The unit operations of the P\&P production system are represented by white rectangles, while the technologies for energy generation and supply are represented by dark blue squares. The storage units are depicted as vertical cylinders. Heat flows are indicated by red solid lines, electricity flows by yellow solid lines, and mass flows by black solid lines. Sources and sinks are indicated by green rounded squares and black rhombuses, respectively. Dashed boxes group the unit operations belonging to each pulping route. We use the abbreviations: de-barking drum (DE-BARK), wood chipper (CHIP), thermomechanical pulping plant (TMP), recycled fiber pulping plant (RFP), kraft cooking plant (DIG), bleaching section (BLEACH), evaporator (EVAP), steam turbine (TURB), recovery boiler (REC-BOIL), recausticizing plant (RECAUST), paper making system (PAPER-SYS), bark boiler (BK-BOIL), photovoltaic (PV), wind turbine (WT), alkaline electrolyzer (AEL), proton exchange membrane electrolyzer (PEMEL), electric boiler (EL-BOIL), multifuel boiler (MULTI-BOIL), high-temperature heat pump (HT-HP), bark storage (BK-STO), stripped logs storage (LOG-STO), wood chips storage (WC-STO), weak black liquor storage (BLw-STO), strong black liquor storage (BLs-STO), kraft pulp storage (KRAFT-STO), thermomechanical pulp storage (TMP-STO), recycled fiber pulp storage (RFP-STO), low pressure steam storage (LPs-STO), medium pressure steam storage (MPs-STO), battery (BAT), high pressure (HP), natural gas (NG), bark as fuel (BK), hydrogen (H\textsubscript{2}), biogenic CO\textsubscript{2} (CO\textsubscript{2(bio)}) and fossil CO\textsubscript{2} (CO\textsubscript{2(foss)}).}
    \label{fig:Superstructure}
\end{sidewaysfigure}
\FloatBarrier

\subsection{Superstructure of the integrated pulp and paper system} \label{sec:superstructure}
\cref{fig:Superstructure} shows the technologies included in the superstructure that could be potentially installed, together with their interconnections with the unit operations, storage units, sources and sinks. Here, we briefly describe the pulping technologies (\cref{sec:pulping}), the technologies for thermal energy supply (\cref{sec:Energy_system}), local electricity generation (\cref{sec:electricity_system}), and the storage units (\cref{sec:Storage_units}). The commodity prices and CO\textsubscript{2} certificate costs, and emission factors are described in \cref{sec:comm_prices} and \cref{sec:emissions}, respectively. 

\subsection{Technologies for pulp production} \label{sec:pulping}
 The pulping technologies considered in this study are described in the following subsections. Chemical pulping is represented by the kraft process, which accounts for approximately 75\% of global pulp production \citep{BAJPAI2021107}, and mechanical pulping by TMP, the most widely applied mechanical pulping technology \citep{en13195113}. RFP is included because recovered paper is the dominant fiber source of the German paper industry, with a utilization rate, i.e., the share of recycled fibers in the total fiber input, of around 80\% \citep{Papierindustrie2024}. The specific electricity and steam demands of the process units, together with the corresponding steam pressure levels, are summarized in \cref{tab:pp_electricity} and \cref{tab:pp_steam}. 
 
\begin{table}[!ht]
\caption{Specific electricity requirement}
\centering
\begin{tabular}{lccc}
\hline
Unit name & Value & Unit & Reference \\
\hline
De-barking drum & 8.5 & kWh/t\textsubscript{wood} & [1] \\
Chipper & 30.3 & kWh/t\textsubscript{wood} & [1] \\
Kraft cooking plant & 101$^\text{(a)}$ & kWh/t\textsubscript{AD pulp} & [2] \\
Kraft bleaching section & 73 & kWh/t\textsubscript{AD pulp} & [2] \\
Kraft evaporator & 29 & kWh/t\textsubscript{AD pulp} & [2] \\
Kraft recovery boiler & 58 & kWh/t\textsubscript{AD pulp} & [2] \\
Kraft recausticizing plant & 55 & kWh/t\textsubscript{AD pulp} & [2] \\
Thermomechanical pulping plant & 2850$^\text{(b)}$ & kWh/t\textsubscript{AD pulp} & [1] \\
Recycled fiber pulping plant & 432$^\text{(c)}$ & kWh/t\textsubscript{AD pulp} & [1] \\
Paper making system & 530.5$^\text{(d)}$ & kWh/t\textsubscript{paper} & [3] \\
\hline 
\end{tabular}
\begin{minipage}{\textwidth}
\footnotesize
Notes:\\
t\textsubscript{AD pulp} refers to air-dry ton of pulp, i.e., pulp with 90\% dry content.\\
$^{(a)}$ Aggregated demand of cooking section (43) and washing and screening section (58).\\
$^{(b)}$ Aggregated demand of refiner (2700, mean of the range reported in [1]), screening and washing section (50) and brightening section (100).\\
$^{(c)}$ Aggregated demand of hydrapulper (342, mean of the range reported in [1]), screening section (50) and dispersing section (40).\\
$^{(d)}$ Aggregated demand of refining and screening (0.84), forming, pressing and finishing (0.92) and drying (0.05), reported as 10\textsuperscript{6}~Btu
per ton of paper.\\[3mm]
{[1]: \citet{Rahnama2021}}\\
{[2]: \citet{IEGHG2016_pulp_paper}}\\
{[3]: \citet{US2005}}\\
\end{minipage}
\label{tab:pp_electricity}
\end{table}

\begin{table}[!ht]
\centering
\caption{Specific steam requirement \label{tab:pp_steam}}
\begin{tabular}{lccc} \hline
\centering
Process unit name & Medium pressure & Low pressure & Reference\\\hline
Kraft cooking plant  & 1.8 GJ/t\textsubscript{AD pulp} & 0.151 GJ/t\textsubscript{AD pulp} & [1] \\
Kraft bleaching section   & 0.927 GJ/t\textsubscript{AD pulp} & Not required & [1] \\
Kraft evaporator  & 0.627 GJ/t\textsubscript{AD pulp} & 1.936 GJ/t\textsubscript{AD pulp} &[1] \\
Kraft recausticizing plant   & Not required & 0.02 GJ/t\textsubscript{AD pulp} & [2] \\
Thermomechanical pulping plant   & Not required & 0.48 GJ/t\textsubscript{AD pulp}$^\text{(a)}$ & [3] \\
Recycled fiber pulping plant   & Not required & 0.54 GJ/t\textsubscript{AD pulp} & [3] \\
Paper making system   & Not required & 4.22 GJ/t\textsubscript{paper} & [4] \\
\hline
\end{tabular}
\begin{minipage}{\textwidth}
\footnotesize
Notes:\\
t\textsubscript{AD pulp} refers to air-dry ton of pulp, i.e., pulp with 90\% dry content.\\
$^{(a)}$ Mean of the range reported in [3].\\[3mm]
{[1]}: \citet{IEGHG2016_pulp_paper}\\
{[2]: \citet{Bonhivers2013_ProcessIntegrationPulpPaper}}\\
{[3]}: \citet{Rahnama2021}\\
{[4]: \citet{US2005}}\\
\end{minipage}
\end{table}

\subsubsection{Kraft pulping} \label{sec:kraft}

Kraft pulping digests the chips with white liquor, i.e., an aqueous alkaline solution of sodium hydroxide and sodium sulphide, typically at temperatures between 155 and 175°C \citep{BAT_Suhr_2015, Rahnama2021}, with the required heat supplied as medium-pressure steam \citep{BAT_Suhr_2015}. During cooking, lignin and part of the hemicellulose are dissolved, while the cellulose fibers are largely retained \citep{BAT_Suhr_2015}. Following \citet{Kangas2014EvaluationOF}, we consider a kraft pulp yield of 47.4\% on debarked wood. After cooking, the pulp suspension consists of fibers and spent cooking liquor, referred to as black liquor. In subsequent washing units, the fibers are separated from the liquor, and the washed pulp is screened to remove knots and fiber bundles that have not been completely separated during cooking \citep{BAT_Suhr_2015}. Depending on the end-use requirements of the paper product, the screened pulp can subsequently be sent to the bleaching section to adjust optical properties such as brightness \citep{BAJPAI201615}. We therefore consider that both unbleached and bleached market kraft pulp can be supplied to the paper making system, depending on the paper grade produced.

The separated black liquor, containing dissolved organic and inorganic compounds, is sent to the chemical recovery system. The weak black liquor is first concentrated in evaporators. The resulting strong black liquor is fired in the recovery boiler, which produces high-pressure steam and an inorganic smelt; dissolving this smelt in water yields green liquor. The green liquor, mainly composed of sodium carbonate and sodium sulphide, is causticized with lime to regenerate white liquor, which is returned to the digester \citep{BAT_Suhr_2015}. Lime is recovered from the resulting lime mud in the lime kiln and recycled within the process, whereas make-up chemicals compensate for the losses of the recovery cycle \citep{BAT_Suhr_2015}. Unlike the other units of the recovery cycle, the lime kiln requires an external fuel input, as the calcination of lime mud is an endothermic reaction requiring high temperatures \citep{BAT_Suhr_2015}. The high-pressure steam raised in the recovery boiler is expanded in the steam turbine to generate electricity and to supply medium- and low-pressure steam to the process \citep{BAT_Suhr_2015}. The recovery boiler and the steam turbine are described in \cref{sec:Energy_system,sec:electricity_system}, respectively.

\cref{fig:process_PP} shows the detailed process steps. For simplicity and due to the lack of investment cost data, we group the digester and the washing and screening section into a single block, i.e., the kraft cooking plant (DIG in \cref{fig:Superstructure}), and the lime kiln and the causticizer into the recausticizing plant (RECAUST in \cref{fig:Superstructure}). The specific electricity and steam demands of the kraft pulping units are given in \cref{tab:pp_electricity,tab:pp_steam}. Detailed information on the investment costs and process parameters used for modeling can be found in the supporting materials.

\subsubsection{Thermomechanical pulping}
In TMP, wood chips are preheated with steam prior to refining \citep{Sundholm1999_MechanicalPulping}. After preheating, the chips enter the refiner, where mechanical fiber separation takes place at elevated temperature and pressure, typically in the range of 3-5 bar and 140-155 °C \citep{Sundholm1999_MechanicalPulping}. In contrast to chemical pulping, the fibers are separated mechanically rather than by dissolving lignin, which results in a substantially higher yield but at the expense of a high electricity demand for refining. Following \citet{Sundholm1999_MechanicalPulping}, we consider a TMP yield of 97.5\% on debarked wood. The resulting pulp is subsequently screened and washed to remove coarse particles and fiber bundles \citep{BAT_Suhr_2015}, and can be brightened if the paper grade requires enhanced optical properties, see \cref{fig:process_PP}. In \cref{fig:Superstructure}, we represent the preheater, the refiner, the screening and washing section, and the brightening section as a single block, i.e., the TMP plant. The specific electricity and steam demands of the TMP units are given in \cref{tab:pp_electricity,tab:pp_steam}. Detailed information on the investment costs and process parameters used for modeling can be found in the supporting materials.

\subsubsection{Recycled fiber pulping}
Prior to mixing with pulp derived from virgin fibers, recovered paper must be processed to enable fiber reuse. Recovered paper is repulped through mechanical agitation in the presence of water, leading to the disintegration of the paper into individual fibers, followed by screening to remove contaminants and by dispersing to break down residual specks and ink particles \citep{BAT_Suhr_2015}, see \cref{fig:process_PP}. Following \citet{Ewijk2018}, we consider a recycled fiber pulp yield of 81\%, i.e., the remaining share of the recovered paper input is rejected as contaminants and fiber losses. In \cref{fig:Superstructure}, we represent the hydrapulper, the screening section and the dispersing section as a single block, i.e., the RFP plant. The specific electricity and steam demands of the RFP units are given in \cref{tab:pp_electricity,tab:pp_steam}. Detailed information on the investment costs and process parameters used for modeling can be found in the supporting materials.

\subsection{Thermal energy supply} \label{sec:Energy_system}
In pulp and paper production, thermal energy is mainly required in the pulping and papermaking sections, predominantly in the form of steam. Steam is used to raise the temperature of raw materials and process streams, to supply the heat required for chemical reactions and separations, and to remove moisture from intermediate and final products \citep{BAT_Suhr_2015}. The specific steam demands of the process units are given in \cref{tab:pp_steam}. In addition, the lime kiln of the chemical recovery cycle requires a direct fuel input, as discussed in \cref{sec:kraft}.

In integrated mills based on chemical pulping, a substantial share of the steam demand is covered by fuels available on site as process residues, i.e., black liquor and bark \citep{BAT_Suhr_2015}. The recovery boiler combusts the concentrated black liquor and raises high-pressure steam, for which we assume a production of 6.9\,tonnes of steam per air-dry tonne of pulp following \citet{IEGHG2016_pulp_paper}. This steam is expanded in the steam turbine described in \cref{sec:electricity_system}. The bark separated in the debarking drum can be combusted either in the lime kiln of the recausticizing section or in the bark boiler to supply low-pressure steam to the process units. Both the recovery boiler and the bark boiler are inherent to the process configuration, i.e., the recovery boiler is available only if the chemical pulping route is selected, and the amount of bark available is determined by the roundwood input. Consequently, the papermaking section and the pulping routes without a chemical recovery cycle, i.e., TMP and RFP, rely on additional heat sources to meet their steam demand.

To cover the remaining steam demand, we include a multifuel boiler in the superstructure, for which biomass, natural gas and hydrogen are considered as fuel options. According to CEPI, biomass, mainly originating from process residues, accounted for approximately 65.5\% of the total fuel input of the European PPI in 2023, followed by natural gas with about 28.7\%, whereas fuel oil, coal and other fuels together represented less than 6\% \citep{CEPI2024}. Additionally, hydrogen has been investigated as a low-carbon alternative to natural gas for steam generation in paper mills, provided that it is produced from renewable electricity \citep{Marsidi2018, MATI2023100114}. For biomass, we assume wood chips originating from forestry and sawmill by-products, with a representative chemical composition of CH\textsubscript{1.44}O\textsubscript{0.66} \citep{Nussbaumer2003}, and we model natural gas as pure methane, similar to our previous works \citep{OJEDAPAREDES2025109200, OJEDAPAREDES2026109750}. Hydrogen can either be purchased from the market or produced on site by water electrolysis. For electrolytic production, we consider alkaline (AEL) and proton exchange membrane (PEMEL) electrolyzers, similar to our prior works \citep{OJEDAPAREDES2025109200, OJEDAPAREDES2026109750}, with efficiencies of 67\% for AEL and 64\% for PEMEL on a lower heating value (LHV) basis \citep{BUTTLER20182440}. For all fuel-fired units, we assume a heat supply efficiency of 100\% on an LHV basis. The combustion reactions and the LHV of the fuels, and cost parameters of all units are reported in the supporting materials.

Besides fuel-fired steam generation, we consider two options to supply process heat from electricity. First, direct electric heating replaces fuel combustion by an electric boiler \citep{Rahnama2021, JOYO2025116070, Tello2025}, a commercially available technology that can be retrofitted into existing steam systems \citep{Rahnama2021}. Second, we include a HT-HP that recovers waste heat at temperatures below 100\,°C and converts it to process heat at up to 160\,°C \citep{Rahnama2021}. Industrial HT-HP operating in this range are commercially available at scale \citep{MARINA2021110545, zuberiheatpumps2022}. We represent the heat pump as a single aggregated unit that recovers waste heat from the dryer exhaust air of the paper machine and upgrades it to the low-pressure steam level. \citet{SIVILL20051273} indicate that the heat recovery systems of modern paper machines allow more than 50\% of the heat input to be reused. Following this, we assume that 50\% of the heat supplied to the paper machine is recoverable from the dryer exhaust air. In the superstructure, this waste heat is upgraded to low-pressure steam by the heat pump. Rather than deriving the performance of the unit from the temperature lift, which would require resolving the conditions of the individual streams, we adopt a coefficient of performance of 2.73, reported by \citet{MOSTAFABABAEI2025138881} for a HT-HP supplying steam at 150\,°C in a pulp and paper mill, a value that lies within the range reported in the literature for industrial applications \citep{MARINA2021110545}. Consistently, further process-internal heat recovery is not considered, as it would require a pinch-based heat integration, which is beyond the scope of this work. The dryer exhaust is the only waste heat source included, since it is available in all configurations and for all paper grades, whereas the remaining recovery potential depends on the selected pulping route.

\subsection{Local electricity generation} \label{sec:electricity_system}

The electricity demand of the process units (\cref{tab:pp_electricity}) and of the electrified units, i.e., the electric boiler, the HT-HP and the electrolyzers, can be covered by the grid or by on-site generation. We assume that the site is connected to the electricity grid through a bidirectional connection, i.e., electricity can be imported to cover the process demand and exported to the market (prosumer). We assume that neither the import nor the export capacity is limited, i.e., no curtailment of the local generation is considered. In addition to the grid, we consider two on-site renewable generation options, i.e., PV and wind power, and one process-integrated option, i.e., the steam turbine. 

PV and wind power are assumed to be installed within or in the vicinity of the mill, and to feed directly into the internal electricity network of the site, so that the generated electricity can either supply the process or be exported. In kraft pulp mills, steam turbines are widely used to generate electricity from high-pressure steam through cogeneration, while the extracted medium- and low-pressure steam supplies the process heat demands \citep{BAT_Suhr_2015}. As industrial kraft mills may employ extraction-condensing turbine configurations \citep{Kangas2014EvaluationOF, BAT_Suhr_2015}, we consider a steam turbine with extractions at the medium- and low-pressure levels and a condensing tail, which allows the turbine to shift between process steam supply and power generation depending on the steam raised in the recovery boiler and on the other steam sources available. The turbine is part of the conventional configuration of an integrated kraft mill and is therefore available whenever high-pressure steam is produced in the recovery boiler, i.e., if the chemical pulping route is selected. The enthalpy values and the efficiencies used to model the steam turbine are reported in the supporting materials.

\subsection{Storage units} \label{sec:Storage_units}

Storage units are included in the superstructure to decouple the operation of consecutive process units and thus to provide operational flexibility to the integrated pulp and paper system. For the material streams, we include storage for stripped logs, bark, wood chips, TMP, RFP and kraft pulp, and weak and strong black liquor. We assume that stripped logs are stored in large, open-air woodyards located at the mill site, while wood chips and bark are stored in outdoor piles, consistent with storage configurations reported in the literature \citep{Gejdos2021, Silveira2023InfluenceOS}. Since we consider short-term intermediate storage, well below the periods after which a deterioration of wood chip properties has been reported \citep{Gejdos2021}, we neglect changes in the material properties during storage. For pulp storage, we consider vertical pulp chests equipped with agitators to keep the fiber suspension homogeneous prior to papermaking \citep{EINMOZAFFARI20052399}, and we assume that weak and strong black liquor are stored in liquid storage tanks.

Thermal energy storage is considered a promising option for demand-side management in industrial energy systems, with steam accumulators among the most cost-efficient solutions \citep{GALTELAND2026127723}. We therefore include steam accumulators for the storage of medium- and low-pressure steam. Furthermore, we include a battery as electrical energy storage. The economic parameters are reported in the supporting materials. 

\subsection{Commodities and CO\textsubscript{2} certificate price} \label{sec:comm_prices}
To evaluate the operational expenditures of the integrated pulp and paper system, we account for the prices of roundwood, make-up chemicals for white liquor, chemicals for pulp bleaching or brightening, recovered paper, bleached and unbleached kraft pulp, electricity from the grid, natural gas, biomass (wood chips), renewable hydrogen, and, in the case of CO\textsubscript{2} emissions, the payment of CO\textsubscript{2} certificates.

For roundwood, we consider the market price of industrial softwood \citep{WBV2025}. Although white liquor is largely regenerated within the chemical recovery cycle, make-up chemicals are considered as a commodity to compensate for process losses. We also consider the purchase of chemicals for bleaching kraft pulp and brightening TMP, which are required for specific paper grades. Even though we consider an integrated mill, we include the option of purchasing bleached and unbleached kraft pulp, since 45\% of the European sulphate pulp production is traded as market pulp \citep{BAT_Suhr_2015}. Their prices are derived from the ratio of the reported import value to the imported quantity \citep{Eurostatkraft}. In contrast, mechanical and recycled fiber pulping are almost exclusively integrated \citep{BAT_Suhr_2015}, and are therefore not considered as purchasable commodities. For recovered paper, we consider the average price for paper and cardboard \citep{eurostatrecovered}. 

For the electricity supply, we consider day-ahead prices from the German electricity market \citep{SMARD2026}. Electricity imported from the grid is subject to an additional grid fee, for which we consider the average value for industrial consumers in Germany \citep{Bericht2025}. Since we allow selling the electricity generated on site to the day-ahead market, we consider that this electricity can be sold at the day-ahead price without grid fees. For natural gas, we consider the average price for large-scale industrial consumers in 2025 \citep{Bericht2025}. For biomass, we consider the market price of wood chips with a moisture content of 35\%, based on German market data \citep{CARMEN2025}. We model renewable hydrogen as an externally supplied commodity at a price reported for north-western European production regions \citep{oei_12964}. Finally, fossil CO\textsubscript{2} emissions originating from natural gas combustion are subject to the payment of CO\textsubscript{2} certificates based on the average European Union Allowances (EUA) price in 2025 \citep{EEX2025}. All the prices and corresponding assumptions are reported in the supporting materials.

\subsection{Emission factors} \label{sec:emissions}

We quantify the GWI of the system from two contributions. The first comprises the emissions released on site, where natural gas is the only fossil carbon source, as the combustion of biomass, black liquor and bark is treated as carbon-neutral \citep{ABBASI2010919}. The second comprises the indirect emissions related to the commodities entering the system.

These indirect emissions cover the upstream production, processing and transportation of the energy carriers, chemicals and raw materials consumed in the system. For the electricity imported from the grid, we use the hourly consumption-based emission intensity of North Rhine-Westphalia obtained from the CO2Map.de public API \citep{co2map2026}. The same emission intensity is applied to the electricity exported to the market, which is credited following an avoided-burden approach \citep{environments12110396}, consistent with the treatment of the electricity exported from waste-to-energy plants \citep{PfadtTrilling2021, HERRAIZ2026104588}. Hydrogen is assumed to be supplied as green hydrogen produced by water electrolysis from wind power, for which we account for the corresponding upstream emissions \citep{BHANDARI2014151, SpathMann2004}. For natural gas, biomass, roundwood, the chemicals for pulp bleaching and brightening, recovered paper and kraft pulp, we account for the upstream emissions of their production and transportation. In the case of white liquor, the upstream emissions are those of the make-up chemicals required to compensate for the process losses. All emission factors are reported in the supporting materials.

\section{Model and problem formulation} \label{sec:equations}

In the following, we formulate a model for the optimal design and operation of an integrated pulp and paper production plant and its local energy supply system. As in our previous works \citep{OJEDAPAREDES2026109750, OJEDAPAREDES2025109200}, our model relies on linear mass and energy balances, linear performance models of the units, nonlinear cost correlations, and additional linear constraints representing design and operational limits. Following \citet{OJEDAPAREDES2026109750}, we assume a quasi-stationary system behavior under a discrete-time representation \citep{Floudas2004ContinuoustimeVD}, i.e., the system instantaneously reaches a new steady state after each operational change \citep{VOLL2013374}. The model is implemented in COMANDO \citep{LANGIU2021107366}. COMANDO enables component-based modeling, superstructure optimization, and two-stage stochastic programming, which makes it suitable for the simultaneous design and operation problem studied here. The automatic linearization implemented in COMANDO, which relies on the convex-combination method \citep{vielma2010mixed}, is used to approximate the nonlinear terms of the model, i.e., the nominal capacities raised to the cost exponents in the investment cost correlations, as piece-wise linear functions, yielding a mixed-integer linear program (MILP). This bi-objective MILP considers TAC and GWI as the economic and environmental objectives, respectively. The Pareto-optimal plant designs with respect to TAC and GWI are generated using the augmented $\epsilon$-constraint method \citep{MAVROTAS2009455}. All MILPs are solved with Gurobi 9.5.1 \citep{GurobiOptimization2020} to a relative optimality gap of 0.1\%; computations run on a desktop computer (Intel i7-8700, 32 GB RAM, Windows 10 Enterprise LTSC).

\subsection{Time series: electricity and renewables data}\label{sec:time_cluster}

We consider time series for 2025 at an hourly resolution (8760 hourly values over 365 days) for the electricity grid, i.e., electricity prices and emission factor, and for the renewable power production, i.e., wind power and PV generation capacity factors. Specifically, for the electricity price, we consider German day-ahead electricity prices \citep{SMARD2026}. For the hourly grid emission factor, we use the hourly consumption-based emission intensity of North Rhine-Westphalia (NRW) obtained from the CO2Map.de public API \citep{co2map2026}. For the renewable power production, we consider the time series of the capacity factors for 2025 for Aachen, Germany, obtained from the Renewables.ninja platform \citep{Ninjaren2026}, which is based on \citet{PFENNINGER20161251} for solar PV power and \citet{STAFFELL20161224} for wind power. For the PV system, we assume an azimuth of $103^\circ$ and a surface tilt of $10^\circ$ \citep{SASS2020106760, GERMSCHEID2024108656}. Similar to \citet{GERMSCHEID2024108656}, we assume a hub height of 80 m for the wind turbine, and we consider a Vestas V90 2000 turbine model.

To reduce the size of the optimization problem while preserving variability in daily profiles, we aggregate the annual time series into a set of representative days. The representative-day approach is widely used in energy systems optimization \citep{Thiran2023}. We first reshape each of the four hourly time series into 365 daily profiles of 24 consecutive hours and concatenate them, so that each day is represented by a 96-dimensional vector (four variables $\times$ 24 hours). As the variables differ in magnitude and units, we standardize each dimension before aggregation using the z-score \citep{Mohamad2013StandardizationAI}, specifically the \texttt{StandardScaler} class from the \texttt{sklearn.preprocessing} module. We then apply k-means clustering using the scikit-learn package in Python \citep{pedregosa2011}. The influence of the number of representative days on the optimization outcome is assessed in the supporting materials. Beyond eight representative days, the objective values fluctuate within a narrow band that does not narrow further as the resolution increases, with deviations from the 16-day case of at most 0.13\% in TAC and 0.003 t\textsubscript{CO\textsubscript{2}-eq}/t\textsubscript{paper} in GWI for all paper grades. As the outcome is not strongly affected by this choice within that range, we use $K = 8$ clusters. Each cluster $k \in \mathcal{K}$ is described by a centroid, which defines a typical 24-hour profile of electricity price, grid emission factor, PV capacity factor, and wind capacity factor, and by a weight $\omega_k$ corresponding to the number of days in the full year represented by the cluster.

As mentioned in \cref{sec:pulp_and_paper}, we assume an operational period of 350 days per year for the plant, similar to \citet{Kuparinen2019}. We therefore rescale the weights from the full year (365 days in 2025) to 350 operating days as
\begin{equation}
\omega_k = \omega_k^{(365)} \cdot \frac{350}{365}
\qquad \forall k \in \mathcal{K}.
\label{eq:clust2}
\end{equation}
so that $\sum\limits_{k \in \mathcal{K}} \omega_k = 350$. We define the model time set as

\begin{equation}
\mathcal{T} = \mathcal{K} \times \mathcal{H},
\label{eq:clust3}
\end{equation}
where \(\mathcal{K}=\{1,\dots,8\}\) is the set of representative days and \(\mathcal{H}=\{1,\dots,24\}\) is the set of hourly periods within a day. 

\subsection{Balance and constitutive equations} \label{sec:balances_components}

We model the integrated pulp and paper production plant, its energy system, and the storage units as unit operations, referred to as components, following the component-oriented approach of our previous works \citep{OJEDAPAREDES2025109200, OJEDAPAREDES2026109750}. We define the set of components $\mathcal{C}$ comprising the storage units $\mathcal{W}$, described by the state-of-charge equations in \cref{sec:design}, and the non-storage components $\mathcal{C}^{ns}$, for which stationary mass and energy balances are formulated. Within $\mathcal{C}^{ns}$, we further distinguish two groups that require additional constitutive equations: the conversion units $\mathcal{U}$, e.g., the recovery boiler or the causticizing plant, and the electricity-generation units $\mathcal{G}$, e.g., the steam turbine or the PV unit. In addition, we introduce the subsets participating in the plant-wide energy balances: $\mathcal{E}^{el} \subseteq \mathcal{C}^{ns}$ of components with electricity demand, $\mathcal{E}^{st}_{\ell} \subseteq \mathcal{C}^{ns}$ of components with steam demand at pressure level $\ell \in \{\mathrm{LP}, \mathrm{MP}\}$, and $\mathcal{B}_{\ell} \subseteq \mathcal{C}^{ns}$ of components supplying steam at level $\ell$. All time-dependent variables are indexed by the cluster–hour pair $(k,h)\in\mathcal{T}$ defined in \cref{sec:time_cluster}.

The stationary energy balance for a component $c\in\mathcal{C}^{ns}$ is formulated as
\begin{align}
\sum_{i\in\mathcal{F}_{c}^{E,in}}\dot E^{in}_{c,i,k,h} = \sum_{j\in\mathcal{F}_{c}^{E,out}}\dot E^{out}_{c,j,k,h}
\qquad \forall c\in\mathcal{C}^{ns},\;(k,h)\in\mathcal{T},
\label{eq:01_energy_balance}
\end{align}
where ${\dot E}_{c,i,k,h}^{in}$ and ${\dot E}_{c,j,k,h}^{out}$ are the energy flows entering and leaving component $c$. The sets $\mathcal{F}_{c}^{E,in}$ and $\mathcal{F}_{c}^{E,out}$ contain the incoming and outgoing energy flows of component $c$, respectively, as given by the connectivity of the superstructure (\cref{fig:Superstructure}). An output energy flow ${\dot E}_{c,j,k,h}^{out}$ can be determined based on the input energy flow ${\dot E}_{c,i,k,h}^{in}$ and the efficiency of conversion $\eta_{c,i\rightarrow j}$ by
\begin{align}
    \dot E_{c,j,k,h}^{out}= \eta_{c,i\rightarrow j} \cdot \dot E_{c,i,k,h}^{in}.
    \label{eq:02_energy_eff}
\end{align}

The stationary mass balance for a component $c\in\mathcal{C}^{ns}$ can be written as
\begin{align}
    \sum_{m\,\in\,\mathcal{M}}\dot S_{m,c,k,h} + 
  \sum_{i\in\mathcal{F}_{c}^{M,in}}\dot M_{c,i,k,h}^{in}= \sum_{j\in\mathcal{F}_{c}^{M,out}}\dot M_{c,j,k,h}^{out}
  +  \sum_{n\,\in\,\mathcal{N}}\dot S_{n,c,k,h}
  \qquad \forall c\in\mathcal{C}^{ns},\;(k,h)\in\mathcal{T},
    \label{eq:04_mass_total}
\end{align}
where $\dot M^{in}_{c,i,k,h}$ and $\dot M^{out}_{c,j,k,h}$ are the mass flows exchanged with other components, and $\dot S_{m,c,k,h}$ and $\dot S_{n,c,k,h}$ are the flows supplied by source $m$ and delivered to sink $n$, respectively. The sets $\mathcal{F}_{c}^{M,in}$ and $\mathcal{F}_{c}^{M,out}$ collect the incoming and outgoing mass flows of each component according to the superstructure connectivity (\cref{fig:Superstructure}). The material sources in $\mathcal{M}$ are roundwood, recovered paper, white liquor make-up, bleaching chemicals (e.g., NaOH, H\textsubscript{2}O\textsubscript{2}), bleached and unbleached kraft pulp, biomass, natural gas, and hydrogen. The material sinks in $\mathcal{N}$ are the paper products, biogenic CO\textsubscript{2}, and fossil CO\textsubscript{2} emissions.

In many process units, an outgoing mass flow is obtained from an incoming flow through a fixed conversion factor:
\begin{align}
\dot M^{out}_{c,j,k,h} = \zeta_{c,i\rightarrow j} \cdot \dot M^{in}_{c,i,k,h},
\label{eq:conversion_factor}
\end{align}
where the factor $\zeta_{c,i\rightarrow j}$ represents, depending on the unit, a pulp yield (e.g., of the Kraft digester, TMP, and recycled-fiber plants), a split fraction (e.g., the bark fraction of the de-barking drum), or a consistency relation between wet and dry streams. The unit-specific values are listed in Tab. 1. of the supporting materials. 

The conversion units $\mathcal{U}$ are the components whose product flows are determined by the stoichiometry of the corresponding reaction, namely the causticizing plant, the fuel-fired boilers and the water electrolyzers. In a conversion unit $u$, the mass flow $\dot M_{u,j,k,h,o}^{out}$ of a generated product $o$ is calculated as
\begin{align}
    \dot M_{u,j,k,h,o}^{out}= \dot M_{u,i,k,h,r}^{in} \cdot\left(\frac{{w}_{o}}{{w}_{r}}\right) \cdot\left(\frac{{\nu}_{u,o}}{{\nu}_{u,r}}\right),
    \label{eq:08_mass}
\end{align}
where $\dot M_{u,i,k,h,r}^{in}$ is the amount of a reactant $r$ from the set of reactants $\mathcal{R}_{u}$ that generates a product $o$ from the set of products $\mathcal{O}_{u}$. The parameters ${\nu_{u,o}}$ and ${\nu_{u,r}}$ are the stoichiometric coefficients of the product and the reactant, respectively, and $w_{o}$ and $w_{r}$ their molecular weights. Assuming that reactants and products enter and leave the unit at the same temperature, the heat flow associated with the reaction $\dot E_{u,heat,k,h}^{in/out}$, released (exothermic) or consumed (endothermic), is given by
\begin{align}
    \dot E_{u,heat,k,h}^{in/out}= \left(\frac{\dot M_{u,i,k,h,r}^{in}}{w_{r}}\right) \cdot \Delta H_{u},
    \label{eq:08_energy}
\end{align}
where $\Delta H_{u}$ is the enthalpy of reaction in the conversion unit $u$.

The electrical power demand $\dot E_{c,k,h}^{in,el}$ of a component $c \in \mathcal{E}^{el} \subseteq \mathcal{C}^{ns}$ is given by
\begin{align}
    \dot E_{c,k,h}^{in,el}= PC_c \cdot \dot M_{c,k,h}^{ref} \qquad \forall c \in \mathcal{E}^{el},\;(k,h)\in\mathcal{T},
    \label{eq:08_electricity}
\end{align}
where $PC_c$ is the specific electricity requirement of component $c$ and $\dot M_{c,k,h}^{ref}$ is the corresponding reference mass flow, i.e., the input or output flow that defines the basis of the specific consumption (roundwood, air-dry pulp, or paper; see \cref{tab:pp_electricity}).

Similarly, the steam demand $\dot E_{c,\ell,k,h}^{in,st}$ of a component $c \in \mathcal{E}^{st}_{\ell}$ at pressure level $\ell$ is given by
\begin{align}
    \dot E_{c,\ell,k,h}^{in,st}= f^{st}_{c,\ell} \cdot \dot M_{c,k,h}^{ref} \qquad \forall \ell \in \{\mathrm{LP}, \mathrm{MP}\},\; c \in \mathcal{E}^{st}_{\ell},\;(k,h)\in\mathcal{T},
    \label{eq:09_steam}
\end{align}
where $f^{st}_{c,\ell}$ is the specific steam requirement of component $c$ at level $\ell$, and $\dot M_{c,k,h}^{ref}$ the corresponding reference mass flow as in \cref{eq:08_electricity} (see \cref{tab:pp_steam}). 

The set of electricity-generation units $\mathcal{G}$ includes the steam turbine of the chemical pulping line and the on-site renewable units, i.e., the PV and wind power units. For the renewable units, the generated power is calculated by 
\begin{align}
    \dot E_{pv,k,h}^{out,el} &= CF_{pv,k,h} \cdot D^{nom}_{pv} \qquad (k,h)\in\mathcal{T},
    \label{eq:11_pv}\\
    \dot E_{wt,k,h}^{out,el} &= CF_{wt,k,h} \cdot D^{nom}_{wt} \qquad (k,h)\in\mathcal{T},
    \label{eq:12_wt}
\end{align}
where $D^{nom}_{pv}$ and $D^{nom}_{wt}$ are the installed PV and wind capacities, respectively, which are design decisions (\cref{sec:design}), and $CF_{pv,k,h}$ and $CF_{wt,k,h}$ are the capacity factors of the PV and wind units at time $(k,h)$, obtained from the representative days introduced in \cref{sec:time_cluster}. 

In the chemical pulping line, the steam turbine co-generates electricity and process steam. The high-pressure steam from the recovery boiler enters the turbine and is extracted at the medium- and low-pressure levels to supply the process, while the remainder is expanded to the condenser pressure. Following \citet{smith2016}, the generated power is obtained from the isentropic enthalpy drop of the steam expansion and the electrical, mechanical, and isentropic efficiencies:

\begin{align}
    \dot E^{out,el}_{turb,k,h} = {} & \eta_{el}\cdot\eta_{mech}\cdot\eta_{is}
    \left( \sum_{\ell} \dot M^{out}_{turb,\ell,k,h}\,\bigl(\hat{h}_{in} - \hat{h}_{\ell,is}\bigr)
    + \dot M^{cond}_{turb,k,h}\,\bigl(\hat{h}_{in} - \hat{h}_{cond,is}\bigr) \right) \nonumber \\
    & \qquad \ell \in \{\mathrm{LP}, \mathrm{MP}\},\;(k,h)\in\mathcal{T},
    \label{eq:turbine_power}
\end{align}
where $\dot M^{out}_{turb,\ell,k,h}$ is the steam mass flow expanded to level $\ell$ and $\dot M^{cond}_{turb,k,h}$ is the steam mass flow expanded through the condensing section. $\hat{h}_{in}$ is the specific enthalpy of the high-pressure steam entering the turbine, and $\hat{h}_{\ell,is}$ and $\hat{h}_{cond,is}$ are the specific enthalpies after an isentropic expansion to the pressure of level $\ell$ and of the condensing section, respectively.

The useful steam energy delivered to the medium- and low-pressure headers is
\begin{align}
    \dot E^{out,st}_{turb,\ell,k,h} = \dot M^{out}_{turb,\ell,k,h}\,\bigl(\hat{h}_{\ell,act} - \hat{h}^{ret}_{\ell}\bigr) \qquad \ell \in \{\mathrm{LP}, \mathrm{MP}\},\;(k,h)\in\mathcal{T},
    \label{eq:turbine_heat}
\end{align}
where $\hat{h}_{\ell,act}$ is the actual outlet enthalpy accounting for the isentropic efficiency and $\hat{h}^{ret}_{\ell}$ is the specific enthalpy of the condensate returning from the process at level $\ell$. The specific enthalpies and efficiency values are reported in the supporting materials. 

In addition, the HT-HP consumes electricity and delivers low-pressure steam by recovering waste heat from the dryer exhaust air of the paper machine. The heat delivered by the heat pump $\dot E^{out,st}_{hp,LP,k,h}$ is given by
\begin{align}
\dot E^{out,st}_{hp,LP,k,h} = \dot Q^{rec}_{hp,k,h} + \dot E^{in,el}_{hp,k,h}
\qquad (k,h)\in\mathcal{T},
\label{eq:hp_general}
\end{align}
where $\dot Q^{rec}_{hp,k,h}$ is the recovered waste heat and $\dot E^{in,el}_{hp,k,h}$ the compressor work. The coefficient of performance $COP$ relates the delivered steam to the electricity consumption, as
\begin{align}
    \dot E^{out,st}_{hp,LP,k,h} = COP \cdot \dot E^{in,el}_{hp,k,h}
    \qquad (k,h)\in\mathcal{T}.
    \label{eq:hp_cop}
\end{align}
The recovered waste heat is limited by the heat available in the dryer exhaust air. Following \citet{SIVILL20051273}, we consider a recoverable fraction $\phi = 0.5$ of the heat supplied to the paper machine, i.e., $\dot Q^{rec}_{hp,k,h} \leq \phi \cdot \dot E^{in,st}_{paper,k,h}$. From \cref{eq:hp_general} and \cref{eq:hp_cop}, the steam output of the heat pump is bounded by
\begin{align}
    \dot E^{out,st}_{hp,LP,k,h} \le \phi \cdot \dot E^{in,st}_{paper,k,h}
    \cdot \frac{COP}{COP-1} \qquad (k,h)\in\mathcal{T},
    \label{eq:hp_waste_heat}
\end{align}
where $\dot E^{in,st}_{paper,k,h}$ is the steam demand of the paper machine.

The on-site generation units can both supply the process electricity demand and export electricity to the market. We assume that the electricity generation, whether from the steam turbine or the renewable units, is fully used within the plant or exported, i.e., no curtailment is considered. The plant-wide electricity balance is then formulated as
\begin{align}
    \sum_{c \in \mathcal{E}^{el}} \dot E^{in,el}_{c,k,h} + \dot S_{exp,k,h} + \dot E^{in}_{bat,k,h}
    = \dot S_{grid,k,h} + \sum_{g \in \mathcal{G}} \dot E^{out,el}_{g,k,h} + \dot E^{out}_{bat,k,h}
    \qquad (k,h)\in\mathcal{T},
    \label{eq:electricity_balance}
\end{align}
where $\dot S_{grid,k,h}$ and $\dot S_{exp,k,h}$ are the electricity imported from the grid and exported to the market, treated as an energy source and sink of the system, respectively. $\dot E^{in}_{bat,k,h}$ and $\dot E^{out}_{bat,k,h}$ are the charge and discharge of the battery, respectively, which is modeled as a storage component (\cref{sec:design}). 

A steam balance is formulated for each pressure level $\ell$, where $\mathcal{B}_{\ell}$ denotes the set of units supplying steam at that level. For the low-pressure header, steam can be supplied by the fuel-fired and electric boilers, the heat pump, the turbine extraction and the thermal storage, whereas the medium-pressure header is supplied by the turbine extraction and the thermal storage:
\begin{align}
    \sum_{c \in \mathcal{B}_\ell} \dot E^{out,st}_{c,\ell,k,h} + \dot E^{out}_{th,\ell,k,h} = \sum_{c \in \mathcal{E}^{st}_\ell} \dot E^{in,st}_{c,\ell,k,h} + \dot E^{in}_{th,\ell,k,h} \qquad \ell \in \{\mathrm{LP},\mathrm{MP}\},\;(k,h)\in\mathcal{T}.
    \label{eq:steam_balance}
\end{align}

Here, $\dot E^{out,st}_{c,\ell,k,h}$ is the steam energy supplied by a unit $c \in \mathcal{B}_\ell$ and $\dot E^{in,st}_{c,\ell,k,h}$ the process steam demand at level $\ell$. The terms $\dot E^{in}_{th,\ell,k,h}$ and $\dot E^{out}_{th,\ell,k,h}$ are the charge and discharge of the thermal storage at level $\ell$, modeled as a storage component (\cref{sec:design}). 

\subsection{Design and operational constraints} \label{sec:design}
The nominal size of a component $c$ is represented by $D^{nom}_{c}$, and a binary variable $x_{c}$ indicates whether the component $c$ is installed. $D^{nom}_{c}$ is constrained by the minimum $D_{c}^{min}$ and maximum $D_{c}^{max}$ size by
\begin{align}
    x_{c} D_{c}^{min} \leq D_{c}^{nom} \leq x_{c} D_{c}^{max}.
    \label{eq:installation}
\end{align}
We set $D_{c}^{min}$ to zero, i.e., no minimum size is imposed on the installed units, and $D_{c}^{nom}$ is expressed in terms of mass or energy depending on the component. In particular, the nominal size of the storage units $w\in\mathcal{W}$ is represented by the installed storage capacity. For all components, except the PV, wind power and battery, $D_{c}^{max}$ is set to a sufficiently high value so as not to influence the optimal solution, i.e., the optimal capacities do not reach their upper bound.

For the PV, wind power and battery, we bound the admissible capacity by the nominal electricity consumption of the production process, following \citet{GERMSCHEID2024108656}, i.e., 
\begin{align}
    D^{max}_{pv} = D^{max}_{wt} = \dot E^{el}_{nom}, 
    \label{eq:vre_bound}
\end{align}
where $\dot E^{el}_{nom}$ depends on the paper grade produced. The admissible battery capacity is set such that its maximum discharge rate corresponds to the nominal electricity consumption of the process, i.e., $D^{max}_{bat} = \dot E^{el}_{nom}\,\tau$, where $\tau = 2$ h is the charging and discharging time \citep{Tesla2026}. With these bounds, the VRE units are dimensioned to supply the production process, so that the site does not primarily become an electricity provider. In \cref{sec:synergy}, we further assess how varying the admissible capacity of the PV and wind power units affects the results.

The quasi steady-state process operation, i.e., the flexible operation, of the non-storage components is represented by the operating level and constrained by
\begin{align}
    y_{c,k,h}\, p_{c}^{min}\, D_{c}^{nom} \leq D_{c,k,h}^{ope} \leq y_{c,k,h}\, D_{c}^{nom}
    \qquad \forall c\in\mathcal{C}^{ns}\setminus\{pv,wt\},\;(k,h)\in\mathcal{T},
    \label{eq:13_operation}
\end{align}
where $D^{ope}_{c,k,h}$ is the continuous decision variable, $y_{c,k,h}$ is a binary variable that indicates whether the component is operating, and $p_{c}^{min}$ is the minimal part-load factor. The PV and wind power units are excluded from \cref{eq:13_operation}, since their output is determined by the capacity factors in \cref{eq:11_pv,eq:12_wt}. For the units that cannot be shut down, e.g., the digester and the paper machine, we fix $y_{c,k,h} = 1$, so that they operate at or above their minimum part load in all periods. The minimum part-load factors and the classification of the units are reported in the supporting materials. As \cref{eq:13_operation} contains a bi-linear term, i.e., the product of $y_{c,k,h}$ and $D_{c}^{nom}$, we reformulate it following \citet{glover1975}.

The operation of the storage units $w \in \mathcal{W}$ is represented by the state of charge (SOC) and indexed by the cluster--hour pair $(k,h)\in\mathcal{T}$. The set $\mathcal{W}$ includes storages for bark, stripped logs, wood chips, weak and strong black liquor, TMP, RFP and kraft pulp, low- and medium-pressure steam, and electricity. The SOC of each storage unit $w$ is calculated, similarly to \citet{ROBEN2021127191}, as
\begin{align}
    SOC_{w,k,h} = SOC_{w,k,h-1} + \bigl(\dot F_{w,k,h}^{in} - \dot F_{w,k,h}^{out}\bigr)\,\Delta t \qquad \forall w\in\mathcal{W},\; (k,h)\in\mathcal{T},
    \label{eq:14_sto_1}
\end{align}
where $SOC_{w,k,h}$ represents the state of charge that is based on the state of charge $SOC_{w,k,h-1}$ from the previous time step, $\dot F_{w,k,h}^{in}$ and $\dot F_{w,k,h}^{out}$ denote the input and output flows to and from the storage, i.e., mass flows for the material storages and energy flows for the steam accumulators and the battery, and $\Delta t = 1$\,h. For $h=1$, the state of charge of the previous time step corresponds to $SOC_{w,k,24}$ of the same typical day, as imposed by the cyclic constraints introduced below. The state of charge is limited by the installed storage capacity,
\begin{align}
     0 \leq SOC_{w,k,h} \leq D^{nom}_{w} \qquad \forall w\in\mathcal{W},\; (k,h)\in\mathcal{T}.
    \label{eq:14_sto_2}
\end{align}

For the steam accumulators, we assume ideal, perfectly insulated vessels, i.e., adiabatic operation, and therefore no self-discharge. As charging and discharging efficiencies depend on the plant-specific piping layout \citep{GALTELAND2026127723}, for which no values are available for our case, we pragmatically set them to one. These assumptions are common in steam accumulator modeling \citep{MuyaoLi2024,GONZALEZGOMEZ2022115168}.

For the battery, we additionally account for the charging and discharging efficiencies $\eta^{in}_{bat}$ and $\eta^{out}_{bat}$, following \citet{BAUMGARTNER2019755} and \citet{GERMSCHEID2024108656},
\begin{align}
    SOC_{bat,k,h} = SOC_{bat,k,h-1} + \left(\eta^{in}_{bat}\,\dot F_{bat,k,h}^{in}
    - \frac{\dot F_{bat,k,h}^{out}}{\eta^{out}_{bat}}\right)\Delta t \qquad (k,h)\in\mathcal{T},
    \label{eq:14_sto_3}
\end{align}
with $\eta^{in}_{bat} = \eta^{out}_{bat} = \sqrt{0.9}$, corresponding to a round-trip efficiency of 90\% \citep{hecking2018leitstudie}. We further limit the charging and discharging flows of the battery by the discharge duration $\tau$,
\begin{align}
    \dot F_{bat,k,h}^{in} \leq \frac{D^{nom}_{bat}}{\tau} \qquad (k,h)\in\mathcal{T},
    \label{eq:14_sto_bat1}\\
    \dot F_{bat,k,h}^{out} \leq \frac{D^{nom}_{bat}}{\tau} \qquad (k,h)\in\mathcal{T},
    \label{eq:14_sto_bat2}
\end{align}
where $\tau = 2$\,h, based on commercially available battery systems \citep{Tesla2026}.

Moreover, for all storage units, we consider cyclic constraints, i.e., the state of charge in the last time step equals the one in the first time step of the same typical day, and all typical days share the same state of charge in the first time step,
\begin{gather}
    SOC_{w,k,24} = SOC_{w,k,1} \qquad \forall w\in\mathcal{W},\; k\in\mathcal{K},
    \label{eq:14_sto_5}\\
    SOC_{w,k+1,1} = SOC_{w,k,1} \qquad \forall w\in\mathcal{W},\; k=1,\dots,K-1.
    \label{eq:14_sto_6}
\end{gather}
Consequently, no material or energy is shifted between representative days, i.e., only intra-day flexibility is captured.

\subsection{Objectives} \label{sec:objectives}

In the bi-objective optimization problem, we account for an economic objective, i.e., TAC, and an environmental objective, i.e., GWI. The TAC is calculated by
\begin{align}
    TAC = \sum_{c\,\in\,\mathcal{C}} (CX_{c}\cdot CRF + OX_{c}^{fix}) + \sum_{k\in\mathcal{K}} \omega_k \sum_{h\in\mathcal{H}} \Big( \sum_{s\in\mathcal{S}} OX_{s,k,h}^{var} + OX_{CO_2,k,h}^{var} - R_{el,k,h}\Big)\Delta t.
    \label{eq:tac}
\end{align}
Here, ${CX_c}$ are the capital expenditures (CAPEX), annualized by the capital recovery factor $CRF$, and ${OX_{c}^{fix}}$ represents the fixed operating expenditures, i.e., maintenance costs. The terms $OX_{s,k,h}^{var}$ and $OX_{CO_2,k,h}^{var}$ are the variable operating expenditures from the consumption of commodity $s \in \mathcal{S}$ and from the payment of CO\textsubscript{2} certificates, respectively. Since the on-site generated electricity can be exported to the market, we account for the corresponding revenue with the term $R_{el,k,h}$. The set of commodities $\mathcal{S}$ includes material sources $m \in \mathcal{M}$ and electricity $\dot{S}_{grid,k,h}$ imported from the grid, and $\omega_k$ are the cluster weights.

We estimate the capital expenditure ${CX_c}$ of each component from its nominal capacity using a power-law correlation \citep{smith2016},
\begin{align}
    {CX}_{c}= {x}_{c}\cdot{CX}_{c}^{ref}\cdot\left(\frac{{D}_{c}^{nom}}{{D}_{c}^{ref}}\right)^{\alpha_c}\cdot \left(\frac{CEPCI^{2025}}{CEPCI^{ref}}\right) \qquad \forall c\in\mathcal{C},
    \label{eq:11_capex}
\end{align}
where ${CX_{c}^{ref}}$ and ${D_{c}^{ref}}$ are the cost and the capacity of the reference unit and ${\alpha_c}$ scales the cost with the size of the component. To account for the difference between the year of the cost correlation and the year considered in this study, we scale the costs with the Chemical Engineering Plant Cost Index (CEPCI), where $CEPCI^{ref}$ and $CEPCI^{2025}$ are the index values of the reference year and of 2025, respectively.

The capital recovery factor $CRF$ annualizes ${CX_c}$ over the project lifetime $\gamma$ at a discount rate $\sigma$, 
\begin{align}
    CRF= \frac{(1+\sigma)^{\gamma}\cdot \sigma} {(1+\sigma)^{\gamma} - 1}.
    \label{eq:10_CRF}
\end{align}
The fixed operating expenditures ${OX_{c}^{fix}}$ are calculated by 
\begin{align}
    OX_{c}^{fix}= T_{c}^{fix} \cdot CX_{c} \qquad \forall c\in \mathcal{C},
    \label{eq:OPEX_fix}
\end{align}
where $T_{c}^{fix}$ is the fraction of the investment cost related to operating expenditures. The corresponding parameter values are reported in the supporting materials.

The variable operating expenditures are calculated by
\begin{align}
    OX_{s,k,h}^{var} &= p_{s,k,h} \cdot \dot{S}_{s,k,h} && \forall s \in \mathcal{S},\; (k,h) \in \mathcal{T}, \label{eq:12_OP} \\
    OX_{CO_2,k,h}^{var} &= p_{CO_2} \cdot \dot{S}_{CO_2,k,h} && \forall (k,h) \in \mathcal{T}, \label{eq:12_OP_2}
\end{align}
where $p_{s,k,h}$ is the price of commodity $s$, $p_{CO_2}$ the price of the CO\textsubscript{2} certificate, and $\dot{S}_{s,k,h}$ and $\dot{S}_{CO_2,k,h}$ are the consumption rate of the commodity and the rate of fossil CO\textsubscript{2} emitted, respectively. Electricity is the only commodity whose price varies over time, i.e., $p_{el,k,h}$ corresponds to the hourly day-ahead price of the cluster centroids, while the remaining prices are constant within a scenario. For the electricity imported from the grid, we additionally account for the grid fee $c_{fee}$,
\begin{align}
    OX_{el,k,h}^{var} &= \bigl(p_{el,k,h} + c_{fee}\bigr) \cdot \dot{S}_{grid,k,h}
    && \forall (k,h) \in \mathcal{T}, \label{eq:12_OP_3}
\end{align}
whereas the electricity exported to the market is remunerated at the day-ahead price without grid fee,
\begin{align}
    R_{el,k,h} &= p_{el,k,h} \cdot \dot{S}_{exp,k,h} && \forall (k,h) \in \mathcal{T}. \label{eq:revenues}
\end{align}
Here, $\dot{S}_{grid,k,h}$ and $\dot{S}_{exp,k,h}$ are the electricity imported from the grid and exported to the market, respectively, as defined in \cref{eq:electricity_balance}.

The GWI is defined as
\begin{align}
GWI = \sum_{k\in\mathcal{K}} \omega_k \sum_{h\in\mathcal{H}} \Big( GWI^{dir}_{k,h} + \sum_{s\in\mathcal{S}} GWI^{ind}_{s,k,h} - GWI_{exp,k,h} \Big) \cdot \Delta t + \sum_{i\in\{pv,wt,bat\}} GWI_{i},
\label{eq:11_gwi}
\end{align}
where $GWI^{dir}_{k,h}$ and $GWI^{ind}_{s,k,h}$ denote the direct and the indirect impact at $(k,h)$, respectively, with $\Delta t = 1$\,h, and $GWI_{i}$ represents the annualized impact associated with the installed capacity of the PV, wind power and battery units, i.e., the manufacturing impact distributed over the respective lifetime. The term $GWI_{exp,k,h}$ accounts for the credit obtained when the on-site generated electricity is sold to the market, i.e., we account for an avoided burden \citep{environments12110396}, in line with other studies that credit the export of electricity \citep{PfadtTrilling2021, HERRAIZ2026104588, GERMSCHEID2024108656}.

As described in \cref{sec:emissions}, natural gas is the only fossil carbon source in our study, therefore the direct GWI term is calculated as
\begin{align}
    GWI^{dir}_{k,h} =  EF_{ng} \cdot \dot{S}_{ng,k,h} \qquad \forall (k,h) \in \mathcal{T},
    \label{eq:15_gwiDIR}
\end{align}
where $EF_{ng}$ is the emission factor for natural gas combustion and $\dot{S}_{ng,k,h}$ is the consumption rate of natural gas. 

The indirect GWI is calculated as
\begin{align}
    GWI^{ind}_{s,k,h} = EF^{ind}_{s,k,h} \cdot \dot{S}_{s,k,h}  \qquad \forall s \in \mathcal{S}, (k,h) \in \mathcal{T},
    \label{eq:20_gwiIND}
\end{align}
where $EF^{ind}_{s,k,h}$ denotes the upstream emission factor and $\dot{S}_{s,k,h}$ the consumption rate. Only the emission factor of the grid electricity varies over time. The remaining factors are constant within a scenario.

The avoided emissions from exporting on-site generated electricity to the grid are computed as
\begin{align}
    GWI_{exp,k,h} = EF^{ind}_{el,k,h} \cdot \dot{S}_{exp,k,h} \qquad \forall (k,h) \in \mathcal{T},
    \label{eq:20_gwi_exp}
\end{align}
where $EF^{ind}_{el,k,h}$ is the hourly consumption-based emission intensity of the grid, i.e., the same factor applied to the imported electricity in \cref{eq:20_gwiIND}.

Finally, the impact associated with the installation of the PV, wind power and battery units is formulated as
\begin{align}
    GWI_{i} = EF_{i} \cdot D_{i}^{nom} \qquad i\in\{pv,wt,bat\},
    \label{eq:21_gwi_cap}
\end{align}
where $EF_{i}$ is the annual life-cycle impact per unit of installed capacity $D_{i}^{nom}$. All emission factors are reported in the supporting materials.

\subsection{Scenario definition} \label{sec:scenarios}
We define the scenarios along two dimensions. First, we consider three packaging paper and board grades that differ in their pulp composition, i.e., kraftliner (70\% kraft, 30\% recycled fiber), folding boxboard (35\% kraft, 65\% TMP), and testliner (90\% recycled fiber, 10\% kraft), based on reported mill configurations \citep{BAT_Suhr_2015}. The three grades cover the pulping routes included in the superstructure. Second, we evaluate each paper grade with and without the option of installing PV and wind power units, which allows us to assess the effect of local renewable generation on the optimal design of the site.

Note that besides the internal biogenic fuels of the process, i.e., black liquor and bark, we consider externally sourced wood chips, natural gas and hydrogen as external fuels. In contrast to our previous works \citep{OJEDAPAREDES2025109200, OJEDAPAREDES2026109750}, we assume that wood chips can be sourced locally in the required amounts, without prohibitive transport costs or sustainability constraints, as the biomass required as an energy supply is small compared to the roundwood that the site already sources as a raw material.

\section{Results and discussion}\label{sec:Results}

In the following, we present the optimal designs of the integrated pulp and paper production site and its local energy supply system for the scenarios defined in \cref{sec:scenarios}, and assess how the flexible process operation interacts with the on-site renewable generation. In \cref{sec:steady_operation}, we analyze the steady-state process operation and the corresponding optimal designs. Then, we consider the flexible operation and assess the resulting economic and environmental savings and the load shifting (\cref{sec:flexible}). Finally, in \cref{sec:synergy}, we quantify the integration savings of the VRE generation units and the flexible production process and analyze how they depend on the admissible VRE capacity.

\subsection{Optimal design for the steady-state process operation} \label{sec:steady_operation}

\begin{figure}[!ht]
\centering
  \includegraphics[width=1\textwidth]{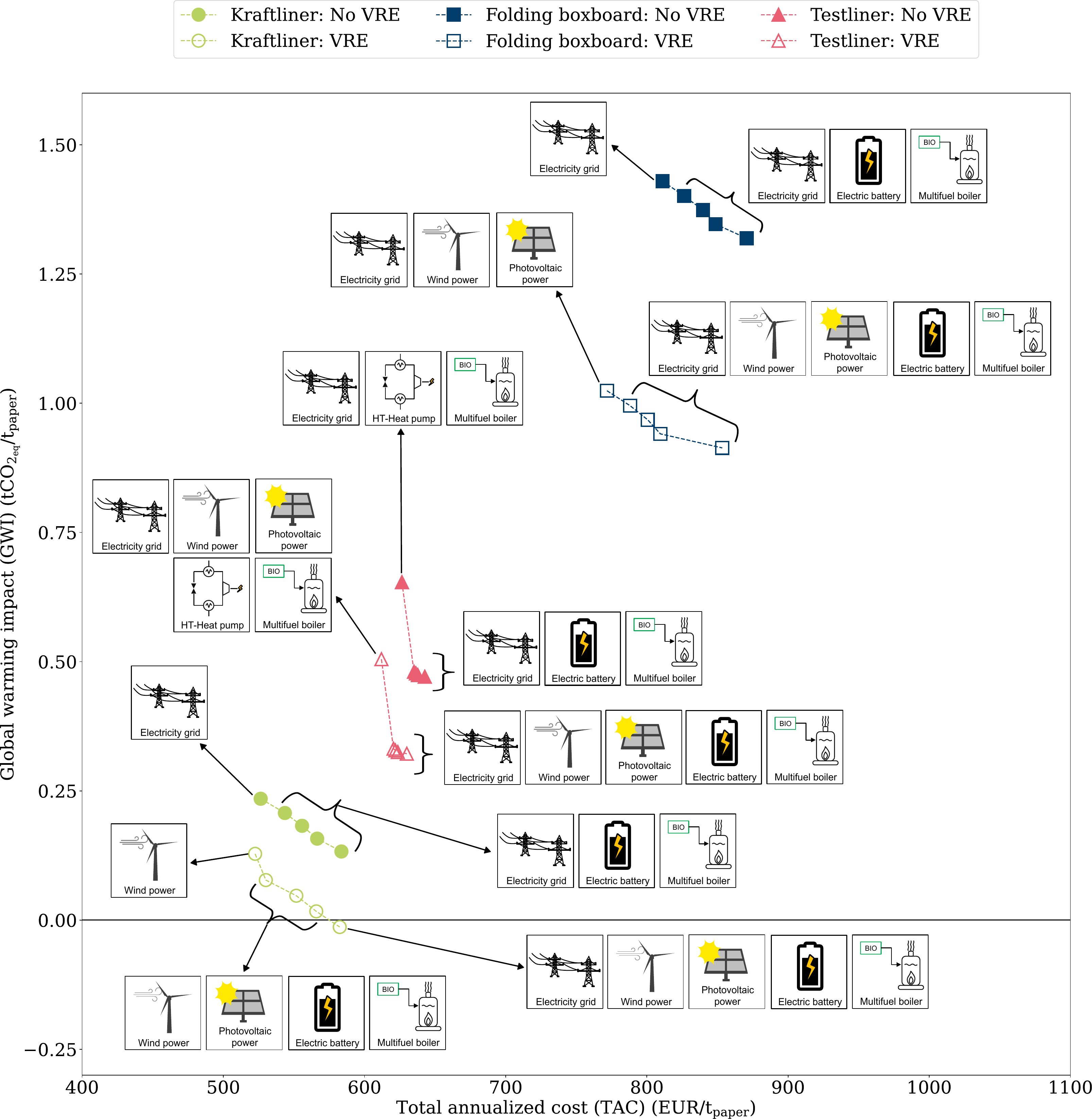}
\caption{Pareto fronts for the three packaging paper and board grades: kraftliner (circles), testliner (triangles) and folding boxboard (squares), with (unfilled markers) and without (filled markers) the option to install variable renewable electricity (VRE). Markers denote the Pareto-optimal designs, and the connecting lines are interpolated to guide the eye. Process configurations are shown for all Pareto-optimal designs; brackets group designs that select the same units and differ only in their capacities and in how much low-pressure steam comes from the multifuel boiler instead of turbine extraction. Only units whose selection varies across designs are depicted: the bark boiler, the recovery boiler, the lime kiln and the steam turbine are installed in all designs and are omitted. No fuel is indicated for the lime kiln, i.e., external biomass can be burned either there or in the multifuel boiler, with bark redirected accordingly, at no significant cost or emissions penalty.
\label{fig:steady_BIO}
} 
\end{figure}

\cref{fig:steady_BIO} shows the Pareto fronts for the three paper grades, i.e., for each configuration, five Pareto-optimal designs with respect to the TAC and the GWI, ranging from the minimum-TAC (min-TAC) to the minimum-GWI (min-GWI) design. The shapes of the Pareto fronts differ between the grades, since each grade has a different demand for steam and electricity and a different amount of internal fuel available. The kraftliner, with 70\% kraft pulp, has the largest amount of internal fuel of the three grades. Kraft pulping is reported to be self-sufficient in energy and to even generate a surplus of steam and electricity from the lignin dissolved in the black liquor \citep{NAQVI20108001}. In an integrated mill, however, this surplus may not suffice, since the paper machine is typically the largest thermal energy consumer \citep{MOSTAFABABAEI2025138881}. The folding boxboard contains 35\% kraft pulp, but its 65\% of TMP results in the highest electricity demand of the three grades. The testliner, with only 10\% kraft pulp, has the smallest amount of internal fuel, so that its small kraft line provides little cogeneration and its steam is supplied by the HT-HP and the multi-fuel boiler.

Along the Pareto fronts, without VRE generation units, the GWI is reduced by supplying the low-pressure steam from biomass combustion instead of from the turbine extraction or the HT-HP, which in turn changes how much electricity the site imports or exports. For the kraftliner, the low-pressure steam is supplied by the biomass boiler instead of the turbine extraction, so that the turbine expands to condensation and generates electricity beyond the demand of the process. Therefore, the site operates as a prosumer, as reported for chemical pulp mills \citep{INGVARSSON2023100401}, and exports up to 43 GWh/y, which yields a credit for avoided emissions that accounts for most of its GWI reduction of 43.5\%. For the testliner, the biomass boiler replaces the HT-HP, so that the site consumes less electricity and its grid import falls by 31.1\%, which gives a GWI reduction of 28\%. The folding boxboard reduces its GWI the least, i.e., by only 7.7\%, as its electricity demand exceeds what the recovery cycle can provide and cannot be reduced by changing the steam supply, so that its grid import decreases by only 6.6\%. The three grades reach these GWI reductions at comparatively low TAC increases of 10.9\% for the kraftliner, 2.6\% for the testliner and 7.3\% for the folding boxboard.

VRE generation units shift the fronts of the three grades towards lower TAC and GWI. Although they increase the CAPEX, they reduce the TAC, as they lower the electricity purchases of the folding boxboard and the testliner and add revenues from electricity sales for the kraftliner (see the cost breakdown in the supporting materials). The GWI reduction is considerably larger for the kraftliner, which reaches a negative value of $-0.013$ tCO\textsubscript{2eq}/t\textsubscript{paper}, against reductions of 30.7 and 31.6\% for the folding boxboard and the testliner compared to their min-GWI designs without VRE. For the kraftliner, the local generation again exceeds the demand of the process, and its exports increase from 35 to 106 GWh/y along the front. This credit is accounted for with the same emission factor as the imported electricity, so that the negative value obtained depends on the emission factor of the grid considered. For the folding boxboard and the testliner, the local generation only covers part of the demand, so that the GWI reduction is bounded by the grid import that remains.

For the grid-dependent grades, i.e., the folding boxboard and the testliner, the installed VRE capacity is limited by the admissible bound rather than by its cost, i.e., both the PV and the wind power units are installed at their maximum admissible capacity already in the min-TAC design. This bound corresponds to the nominal electricity consumption of the process (\cref{eq:vre_bound}), so that the VRE units are dimensioned to supply the process rather than to operate the site primarily as an electricity provider. In contrast, the kraftliner only installs wind power in the min-TAC design and adds PV towards the min-GWI designs. Wind power is selected first, as it generates more electricity per installed capacity than PV, which results in lower generation costs despite its higher specific investment cost. \citet{GERMSCHEID2024108656} report the same preference for an industrial site in the same region.

No energy storage is installed in the min-TAC designs of the three grades, as the potential savings do not outweigh the investment cost. In contrast, at the min-GWI designs, the battery is installed at its maximum admissible capacity for the three grades, i.e., it reduces the GWI but not the TAC. The steam accumulators for low-pressure and medium-pressure steam are not selected in any design, as steam produced from grid electricity is more emission-intensive than fuel-based steam even in the cleanest grid hours.

\FloatBarrier

\begin{figure}[!ht]
\centering
  \includegraphics[width=0.52\textwidth]{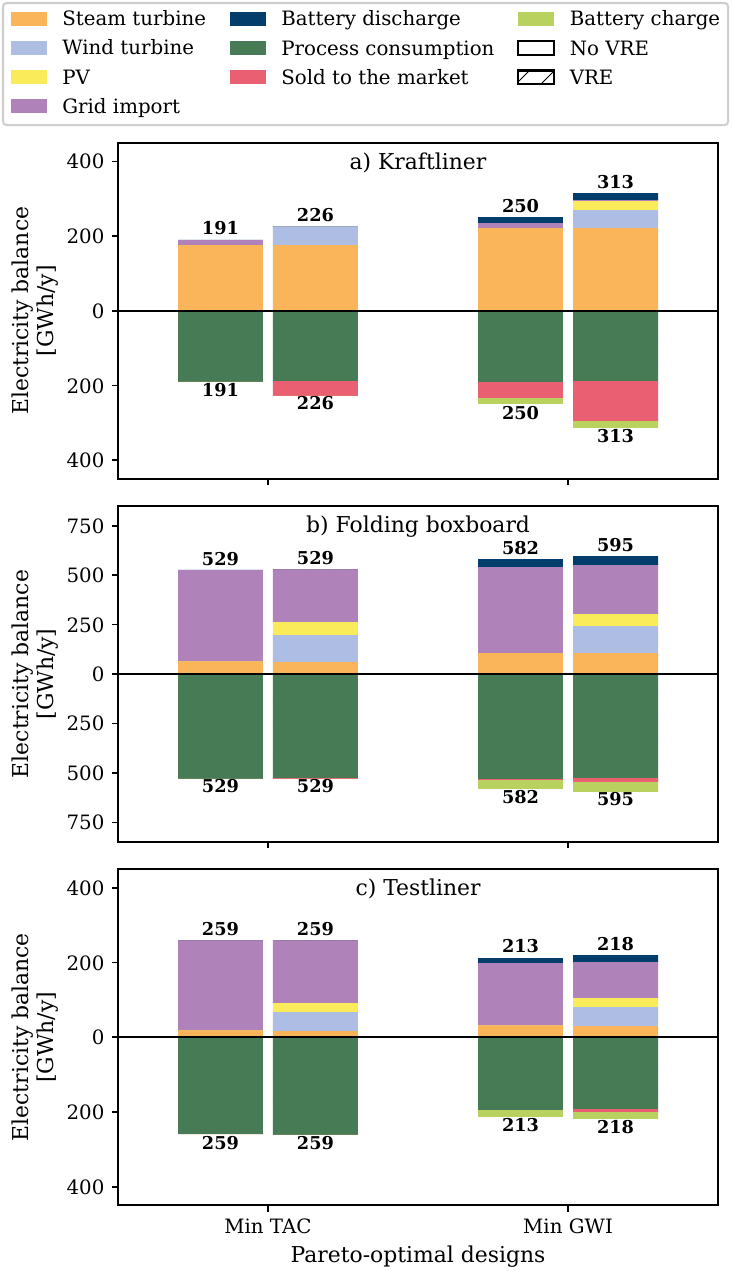}
\caption{Electricity balance of the min-TAC and min-GWI designs of \cref{fig:steady_BIO}, i.e., for three packaging paper and board grades: a) kraftliner, b) folding boxboard, and c) testliner. Results are shown for scenarios without VRE generation units (plain bars) and with VRE generation units (hatched bars). Positive values denote the electricity supplied by the steam turbine, the PV and wind power units, the grid and the discharge from the battery. Negative values denote the electricity consumed by the process units, the electricity sold to the market and the charge to the battery.
\label{fig:steady_electricity}
} 
\end{figure}

\cref{fig:steady_electricity} shows that the kraftliner is the least dependent on grid electricity of the three grades, whereas the folding boxboard and the testliner import electricity in all designs. In the min-TAC design without VRE generation units, the steam turbine of the kraftliner covers 92.5\% of its electricity demand, against on-site shares of 12.2 and 7.1\% for the folding boxboard and the testliner. With VRE generation units, the kraftliner covers its entire demand on site already in the min-TAC design, i.e., the wind power unit supplies the 14.3 GWh/y previously provided by the grid, and 35 GWh/y are exported to the market. The other two grades reach on-site shares of 50.4 and 35.7\% in the same design and still import 262.6 and 166.7 GWh/y of grid electricity.

Towards the min-GWI designs, the folding boxboard reduces its grid import only by generating more electricity on site, whereas the testliner also reduces its demand. The electricity consumed by the process units of the folding boxboard remains at 528.6 GWh/y, so that its grid import decreases by only 6.6\% without and 6.8\% with VRE generation units, and its on-site share rises to 18.3 and 51.8\%. The demand of the testliner instead decreases by 25.1\%, i.e., from 259.2 to 194.2 GWh/y, as the HT-HP is no longer selected and its steam is supplied by fuel combustion. Together with the larger turbine output, this reduces its grid import by 31.1\% without and 42.1\% with VRE generation units. Thus, the on-site share of the testliner increases from 14.9\% to 48.6\% not only because more electricity is generated on site, but also because less is required.

\FloatBarrier

\begin{figure}[!ht]
\centering
\includegraphics[width=0.85\linewidth]{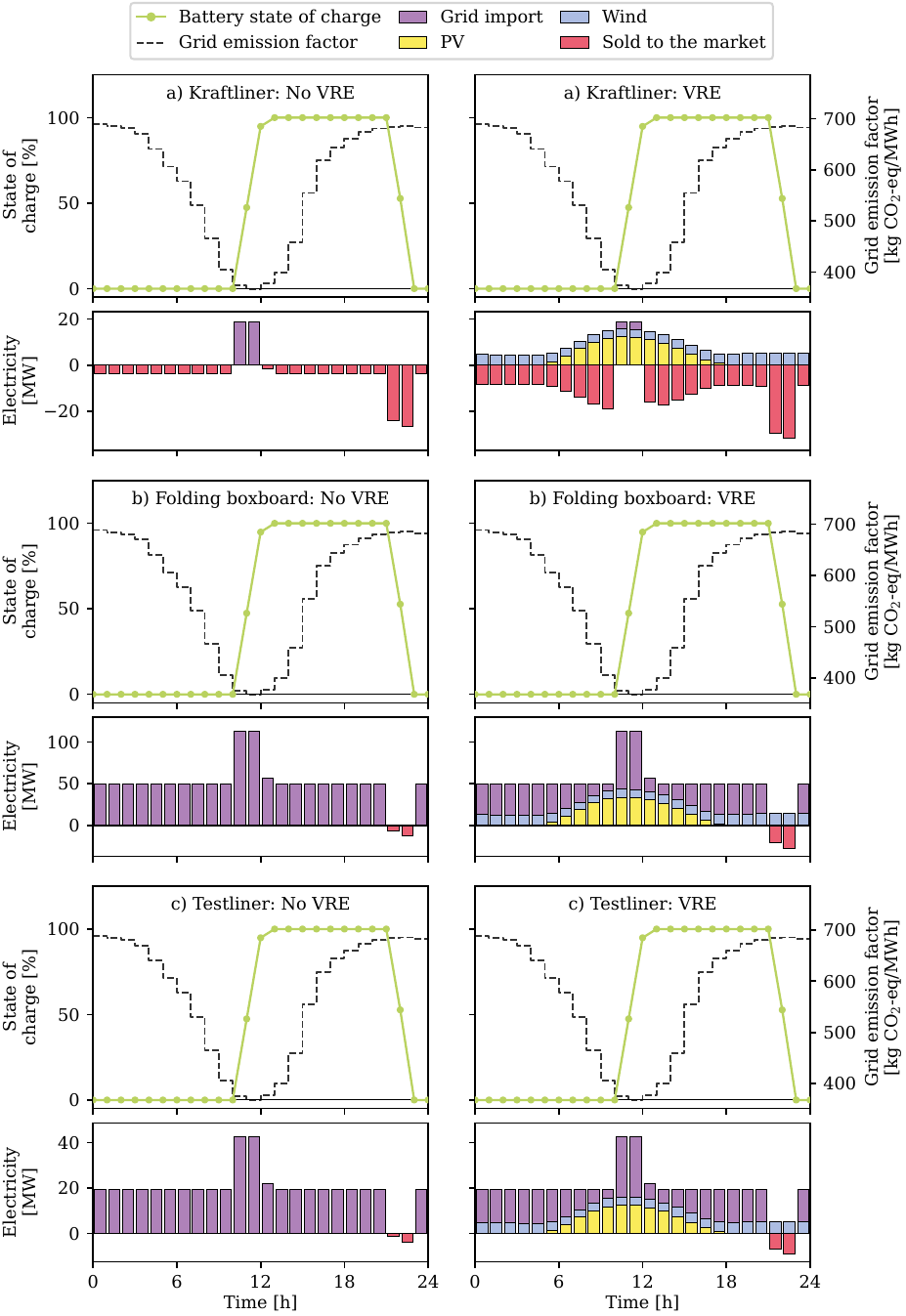}
\caption{Battery operation, variable renewable electricity (VRE) generation, grid electricity import and electricity sold to the market of the \textbf{min-GWI} designs, together with the grid emission factor, for the fourth typical day (cluster 4), which has a probability of occurrence of 21.4\%. Results are shown for the three packaging paper and board grades: a) kraftliner, b) folding boxboard and c) testliner, without (left) and with (right) VRE generation units.
\label{fig:steady_electricity_gwi}
}
\end{figure}

In contrast, the kraftliner still imports 13.3 and 3.3 GWh/y in its min-GWI designs without and with VRE generation units, although its steam turbine output rises to 222 GWh/y and thereby exceeds the 190.5 GWh/y consumed by the process units. This import can be explained by the operation of the battery (\cref{fig:steady_electricity_gwi}). For the three grades, the battery is charged in the hours of lowest grid emission factor and discharged when the factor is highest, whereas the use of the discharged electricity differs between the grades. The kraftliner charges the battery from the grid and sells the discharged electricity to the market, i.e., it withholds its exports during the clean hours and concentrates them in the carbon-intensive ones, so that it exports 43 and 105.8 GWh/y. The folding boxboard and the testliner instead consume most of the discharged electricity on site, so that the battery mainly shifts their grid import from the carbon-intensive to the cleanest hours and enables only small exports. With VRE generation units, the pattern is unchanged but the amount charged from the grid is smaller, as part of the charge comes from the local generation. Since the exported electricity is credited with the same time-varying emission factor as the imported electricity, shifting electricity between hours yields an environmental benefit.

Note that the maximum admissible capacity of the VRE units, i.e., PV and wind power, is bounded by the nominal electricity consumption of the process for each paper grade. Therefore, the share covered on site is limited by this bound, and a less restrictive bound would result in a larger on-site share. In \cref{sec:synergy}, we analyze how this bound affects the benefit of integrating the VRE generation units with the process.

\FloatBarrier

\subsection{Flexible process operation} \label{sec:flexible}

In the following, we assess the economic and environmental impact of the flexible operation of an integrated pulp and paper mill. In particular, we analyze the reduction of the TAC and of the GWI, the electricity cost savings, and the share of the electricity demand that is shifted in time, i.e., the load shifting potential.

To this end, we consider the scenarios with VRE generation units for the three paper grades, as VRE generation units are both economically and environmentally preferred (\cref{sec:steady_operation}). In the steady-state process operation, the process units have no over-capacity and therefore operate at a constant load. In contrast, for the flexible operation, we assume an over-capacity of up to five times the steady-state capacity of each unit, so that the units can be operated at a variable load and the intermediate storage units decouple their operation from the downstream demand. Interestingly, the resulting flexible designs select the same energy supply units as their corresponding steady-state designs (\cref{fig:steady_BIO}) and differ in the capacity of the process units and in the installed storage. Therefore, we use the steady-state designs as the reference for the following comparison.

\begin{figure}[!ht]
\centering
\includegraphics[width=1\textwidth]{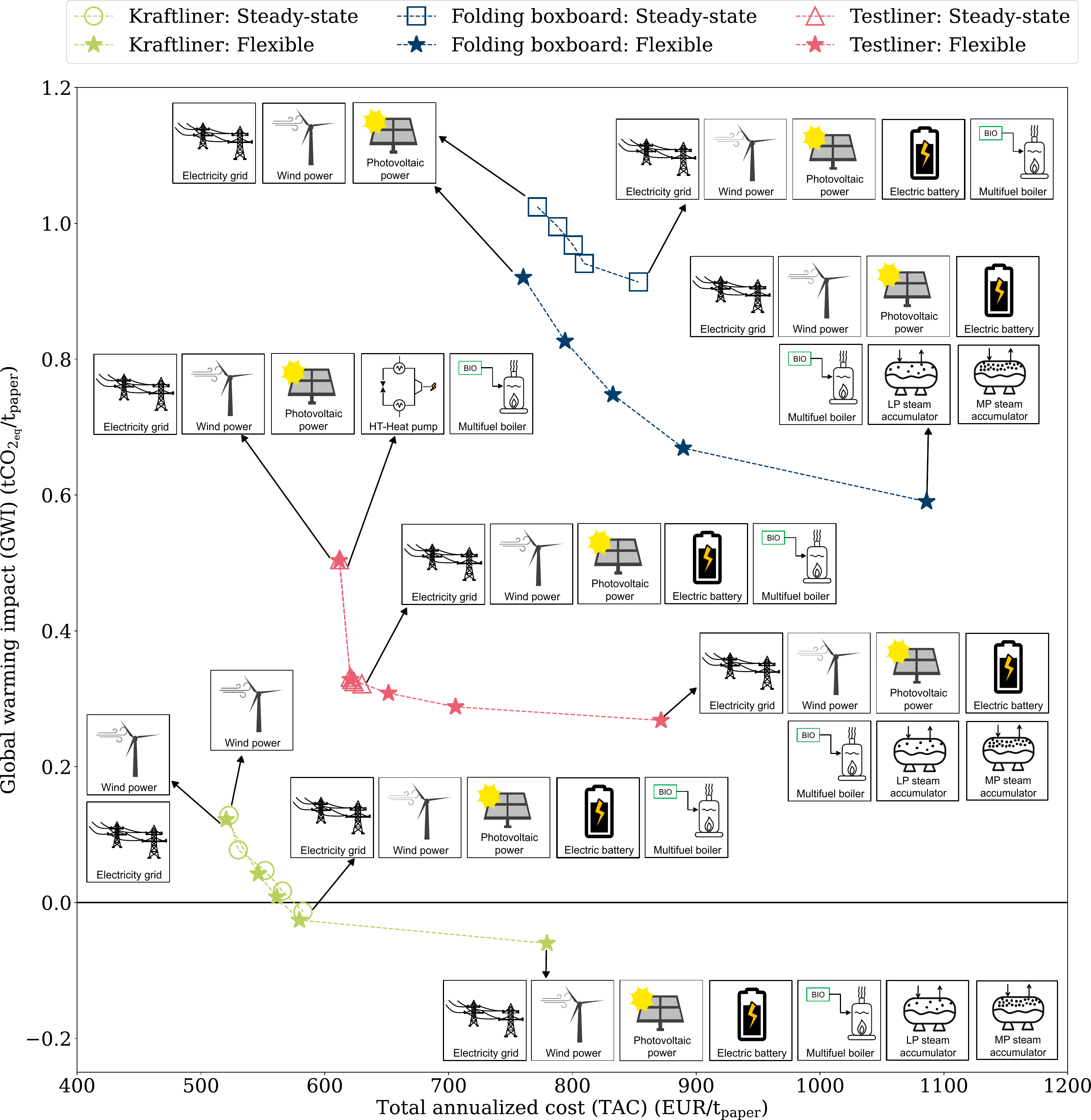}
\caption{Pareto fronts of the steady-state (unfilled markers) and the flexible (star markers) process operation for three packaging paper and board grades with variable renewable electricity (VRE) generation units: kraftliner (circles), folding boxboard (squares) and testliner (triangles). Markers denote the Pareto-optimal designs, and the connecting lines are interpolated to guide the eye. Process configurations are shown for the min-TAC and min-GWI designs only; the intermediate designs select the same energy supply units and differ in the capacity of the process units operated at a variable load and in the installed storage.
\label{fig:quasi_TAC_GWI}
}
\end{figure}

\cref{fig:quasi_TAC_GWI} shows that the flexible and the steady-state fronts almost coincide at their min-TAC end, whereas the flexible fronts extend considerably towards lower GWI. For instance, for the folding boxboard, the TAC of the min-TAC design decreases by 1.5\%, from 772 to 760 EUR/t\textsubscript{paper}, whereas the GWI of the min-GWI design decreases by 35.4\%, from 0.91 to 0.59 tCO\textsubscript{2eq}/t\textsubscript{paper}. In the min-TAC designs, the flexible operation is limited by the investment it requires rather than by the process, i.e., only 5.8, 5.4 and 0.7\% of the electricity demand of the kraftliner, the folding boxboard and the testliner are shifted, and the TAC decreases by 0.4, 1.5 and 0.05\% (\cref{tab:flexibility}). For the testliner, this reduction is below the relative optimality tolerance of 0.1\%, so that the flexible operation provides no significant economic benefit for this grade. In the min-GWI designs, where investment for oversizing is not penalized, the same processes shift 22.7, 60.7 and 36.0\% of their demand and avoid 9.3, 64.7 and 10.8 kt CO\textsubscript{2eq}/y.

\FloatBarrier

The economic benefit is limited by the investment required for the flexible operation, which offsets most of the operational savings. In the min-TAC designs, the annual electricity cost decreases by 567, 2,293 and 98 kEUR for the kraftliner, the folding boxboard and the testliner, whereas the annualized CAPEX increases by 142 kEUR (+0.2\%), 1,555 kEUR (+1.8\%) and 38 kEUR (+0.06\%), respectively. 

Note that the economic savings arise on opposite sides of the electricity balance depending on how much electricity the site purchases. The folding boxboard imports 262 GWh/y, so that its savings of 2.3 MEUR result from purchasing electricity at lower prices. The kraftliner, in contrast, covers most of its demand with the steam turbine and purchases 1.9 GWh/y during the hours of low price, against none in the steady-state operation, while concentrating its exports in the hours of high price, so that its revenues from selling electricity increase from 13.2 to 16.6 EUR/t\textsubscript{paper}.

DR in the PPI has so far been assessed for fixed process designs, with the savings reported relative to the operational cost \citep{HERRE2020115857} or to the energy cost \citep{ADETUNJI20252578, INGVARSSON2023100401}. The savings obtained here could be larger, as we only consider the day-ahead electricity price. \citet{ADETUNJI20252578} report that the cost reduction of the Finnish pulp and paper sector increases from 4\% with the day-ahead prices of 2019 to 7 and 10\% with the day-ahead and intraday prices of 2022, and \citet{HERRE2020115857} obtain a considerably larger share of their cost reduction from the participation in frequency reserve markets than from the response to the energy price. Considering a more volatile price profile or the participation in additional markets would therefore likely increase the operational benefit, although this is beyond the scope of this contribution, as it would imply a different model formulation.

\begin{table}[!ht]
\caption{Flexible process operation compared to the corresponding steady-state designs for the TAC-optimal (top) and GWI-optimal (bottom) solutions of three packaging paper and board grades with variable renewable electricity (VRE) generation units, i.e., reduction of the TAC, annual electricity cost savings, increment of the annualized CAPEX, avoided GWI, and share of the electricity demand shifted in time.}
\centering\resizebox{\textwidth}{!}{
\begin{tabular}{lllll}
\hline
\multicolumn{5}{l}{TAC-optimal solutions} \\
\hline
Paper grade & TAC reductions [\%] & Electricity savings [kEUR] & CAPEX increment [\%] & Load shifting [\%] \\
\hline
Kraftliner        & 0.41 & 567.19 & 0.21  & 5.75  \\
Folding boxboard  & 1.48 & 2292.95 & 1.82 & 5.38 \\
Testliner         & 0.05 & 98.35 & 0.06  & 0.67  \\
\hline
\multicolumn{4}{l}{GWI-optimal solutions} \\
\hline
Paper grade & GWI reductions [kt\textsubscript{CO\textsubscript{2}}] & CAPEX increment [\%] & Load shifting [\%] \\
\hline
Kraftliner        & 9.32 & 51.97 & 22.72  \\
Folding boxboard  & 64.65 & 54.75 & 60.66 \\
Testliner         & 10.76 & 72.62  & 36.01  \\
\hline
\end{tabular}
}
\FloatBarrier \label{tab:flexibility}
\end{table}
\FloatBarrier

\begin{figure}[!ht]
\centering
  \includegraphics[width=1\textwidth]{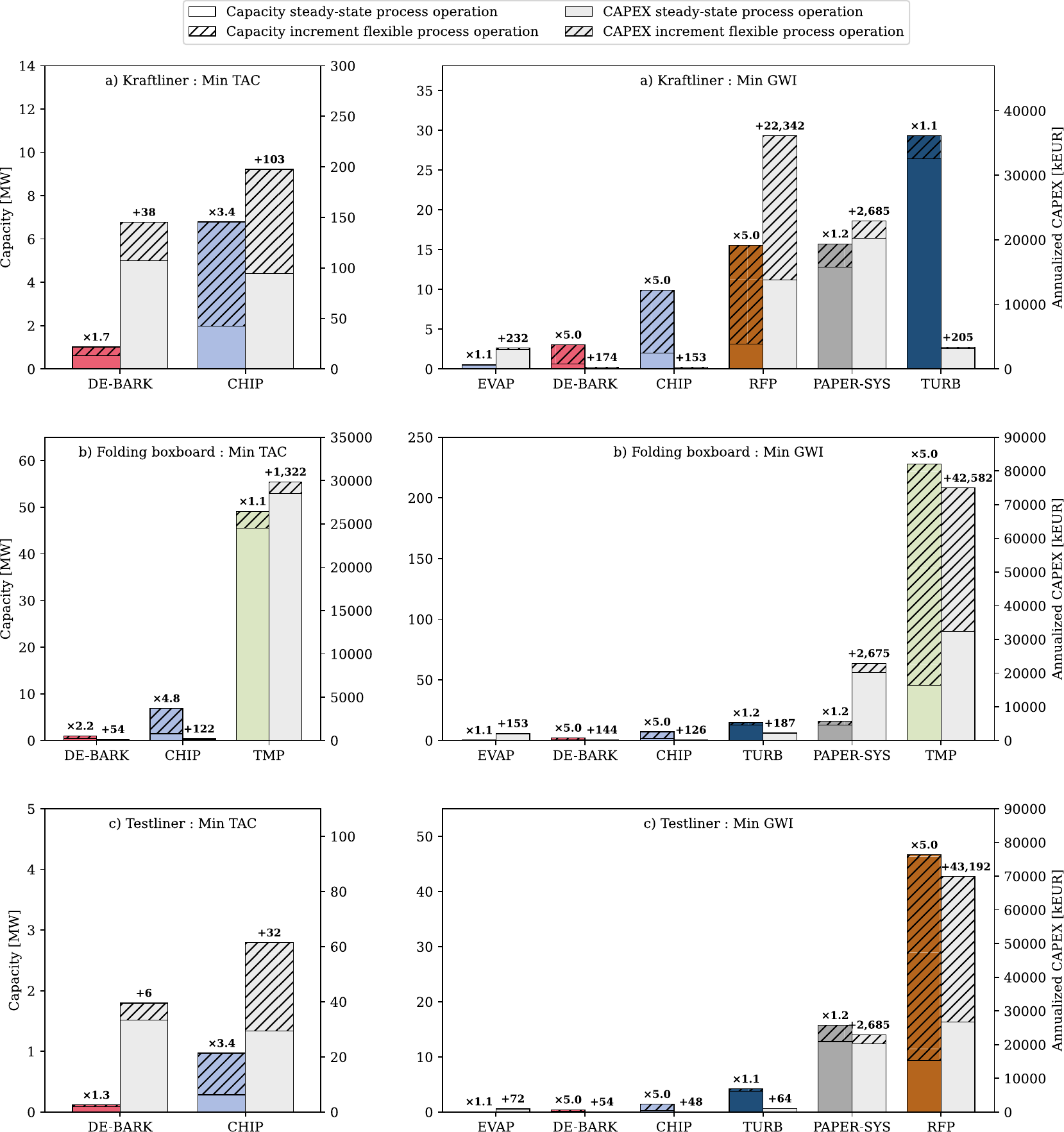}
\caption{Optimal capacities and annualized capital expenditures (CAPEX) of the process units operated at a variable load in the min-TAC (left) and min-GWI (right) flexible designs, compared to the corresponding steady-state designs, for three packaging paper and board grades with variable renewable electricity (VRE) generation units: a) kraftliner, b) folding boxboard and c) testliner. Plain bars denote the steady-state capacity and CAPEX, hatched bars the increment of the flexible design. Labels above the capacity bars indicate the ratio between the flexible and the steady-state capacity, and labels above the CAPEX bars the CAPEX increment in kEUR. EVAP: evaporator; DE-BARK: de-barking drum; CHIP: wood chipper; RFP: recycled fiber pulping; TMP: thermomechanical pulping; PAPER-SYS: paper making system; TURB: steam turbine.
\label{fig:quasi_capacities}
} 
\end{figure}

\cref{fig:quasi_capacities} shows that the two objectives lead to different capacities and involve different units. In the min-TAC designs, only the units that process wood and the TMP plant of the folding boxboard are oversized, i.e., the de-barking drum by factors of 1.3 to 2.2, the wood chipper by 3.4 to 4.8, and the TMP plant by 1.1. The recycled fiber pulping could also be operated at a variable load, but its specific electricity demand is considerably lower than that of the TMP plant \citep{BAT_Suhr_2015}, so that the electricity cost savings do not outweigh the investment. In the min-GWI designs, the de-barking drum, the wood chipper and the pulping line, either RFP or TMP, reach the assumed over-capacity limit in the three grades, whereas the paper machine, the steam turbine and the evaporator are additionally oversized by factors of 1.1 to 1.2, as their operation is constrained by the process. The resulting investment differs by one to three orders of magnitude between the two objectives, e.g., the annualized CAPEX of the testliner increases by 38 kEUR in the min-TAC design against 50,898 kEUR in the min-GWI design, of which 85\% results from oversizing its recycled fiber pulping from 9.4 to 46.7 MW. Overall, the annualized CAPEX increases by 0.06 to 1.8\% in the min-TAC designs and by 52 to 73\% in the min-GWI designs. As the load shifting of the min-GWI designs is determined by the over-capacity, a less restrictive bound would likely increase it further. These additional flexible units also require additional inventories, i.e., the min-GWI designs install kraft and recycled fiber pulp storage, low- and medium-pressure steam accumulators, a battery, and weak and strong black liquor storage, besides the storage of logs, chips, bark and TMP that is selected in the min-TAC designs. The capacities of all storage units are given in the supporting materials.

\FloatBarrier

\begin{figure}
    \centering
    \includegraphics[width=1\linewidth]{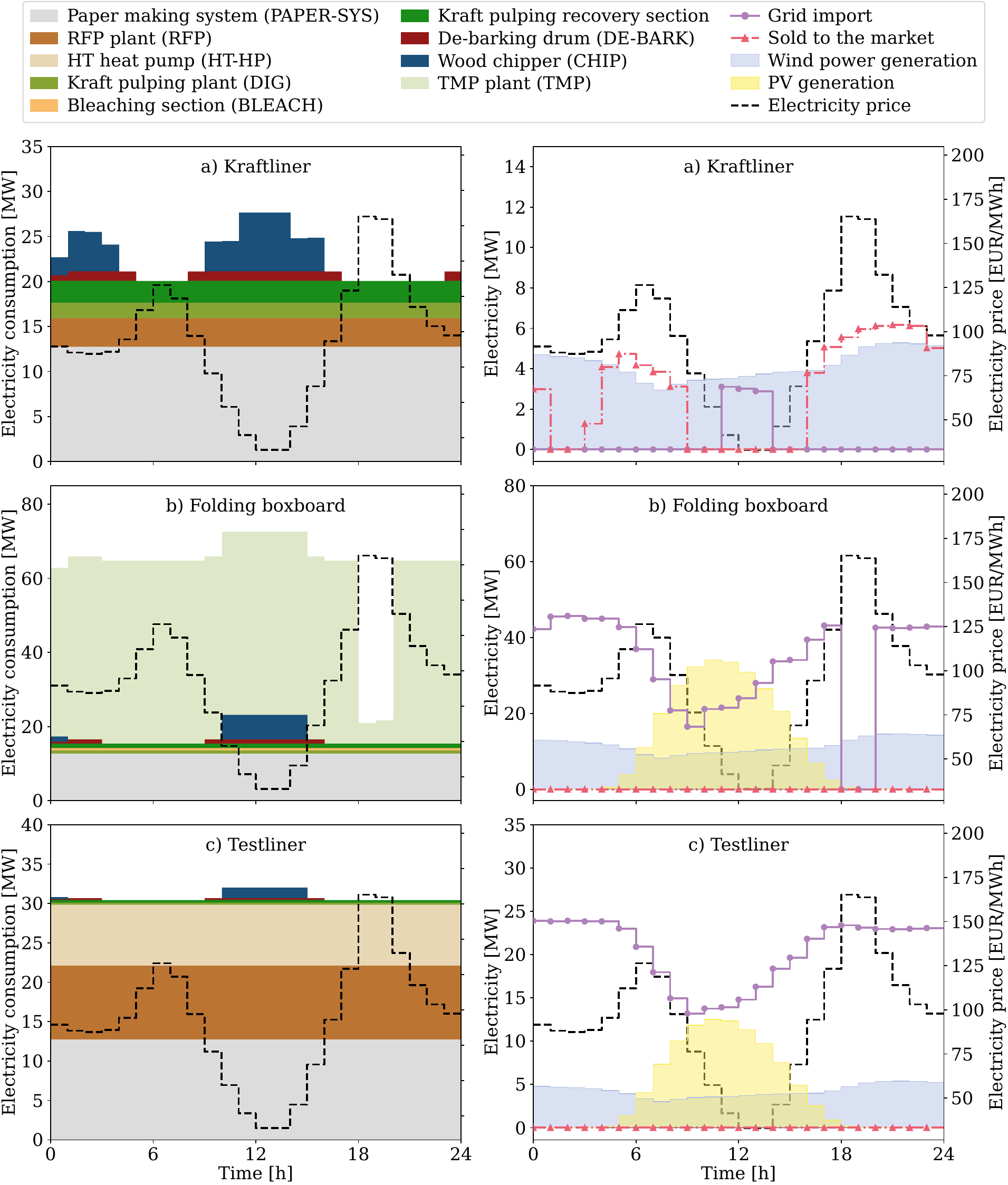}
    \caption{Hourly operation of the \textbf{min-TAC} flexible designs of a) the kraftliner, b) the folding boxboard and c) the testliner with variable renewable electricity (VRE) generation units, for the fourth typical day (cluster 4), which has a probability of occurrence of 21.4\%. Left: electricity consumption of the process units. Right: grid electricity import, electricity sold to the market, and on-site PV and wind power generation. The dashed line denotes the electricity price. For visualization, the kraft pulping recovery section involves the units: evaporator (EVAP), recovery boiler (REC-BOIL) and recausticizing plant (RECAUST).}
    \label{fig:electricity_units}
\end{figure}

\begin{sidewaysfigure}[ht!]
    \includegraphics[width=1 \textwidth]{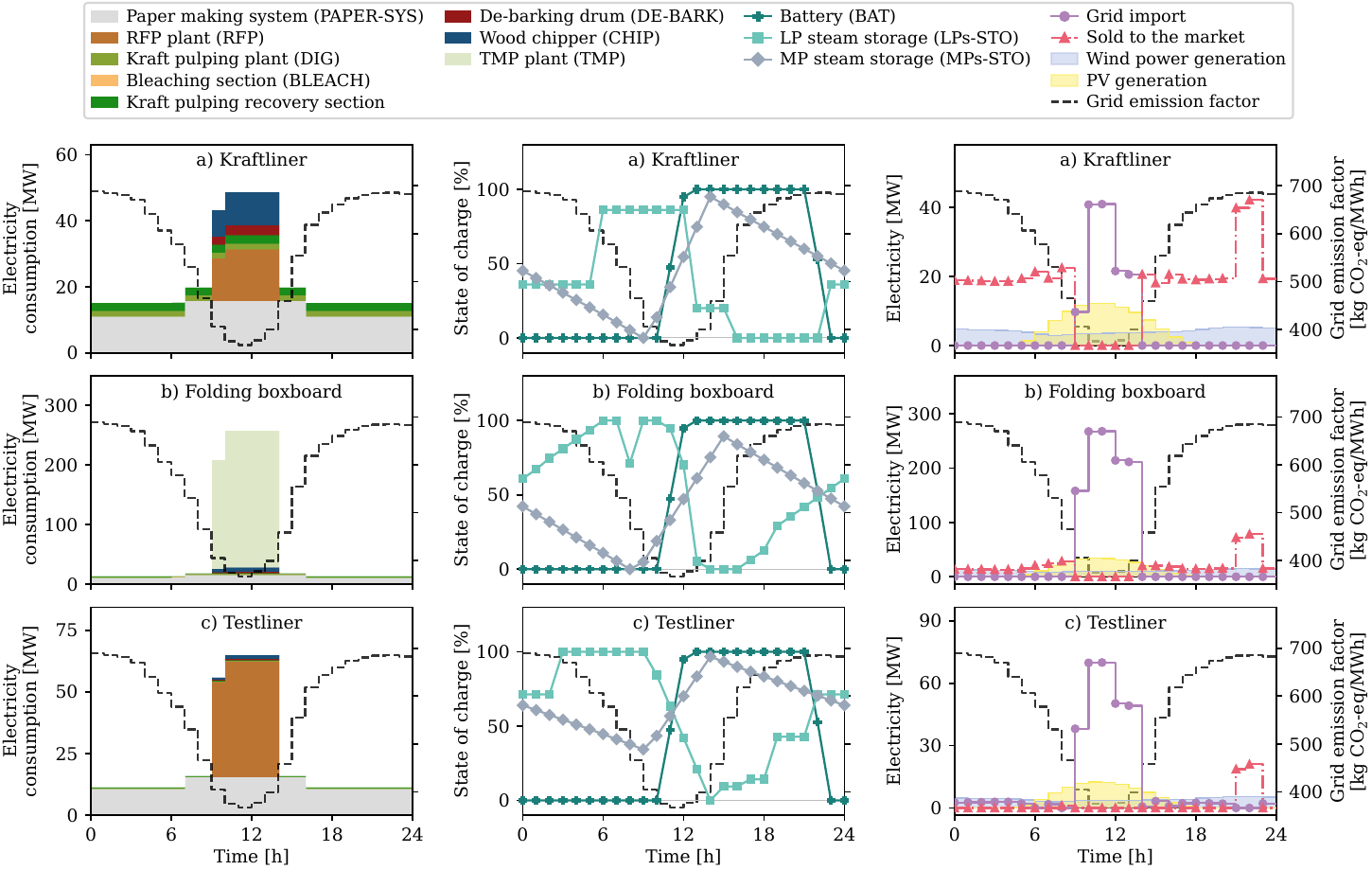}
    \caption{Hourly operation of the \textbf{min-GWI} flexible designs of a) the kraftliner, b) the folding boxboard and c) the testliner with variable renewable electricity (VRE) generation units, for the fourth typical day (cluster 4). Left: electricity consumption of the process units. Center: state of charge of the battery and of the low- and medium-pressure steam accumulators. Right: grid electricity import, electricity sold to the market, and on-site PV and wind power generation. The dashed line denotes the grid emission factor. For visualization, the kraft pulping recovery section involves the units: evaporator (EVAP), recovery boiler (REC-BOIL) and recausticizing plant (RECAUST).}
    \label{fig:electricity_units_gwi}
\end{sidewaysfigure}

In addition, the two objectives lead to different operating strategies. In the min-TAC designs (\cref{fig:electricity_units}), the flexible units follow the electricity price, e.g., the wood chipper operates above its steady-state load during the low-price hours and is stopped during the price peaks. In the min-GWI designs (\cref{fig:electricity_units_gwi}), the grid emission factor reaches its lowest values only once a day, so that the pulping of the whole day is concentrated in these hours, e.g., the folding boxboard consumes up to 256 MW between 9 and 14 h against about 18 MW in the remaining hours and imports 268 MW from the grid during the same period, which also charges the battery. The energy storage units decouple the energy supply from this concentrated production, i.e., the medium-pressure steam accumulator is discharged before this period and recharged during it, whereas the low-pressure steam accumulator is charged before this period and discharged during it, and the battery is charged during this period and discharged in the evening. Therefore, price-responsive operation modulates the load over several low-price periods, whereas emission-responsive operation concentrates the production in a single period, which requires both larger units and energy storage to supply the remaining hours.

\FloatBarrier

\subsection{Integration savings} \label{sec:synergy}

In the following, we assess how much of the benefit of the VRE generation units results from integrating them with the flexible process, and how this benefit depends on the admissible VRE capacity. As this benefit is measured in TAC, we evaluate it for the min-TAC flexible designs of \cref{sec:flexible}, in which no battery is installed, so that the locally generated electricity is either consumed by the process or sold to the market at the time it is generated.

To quantify the benefit of integrating VRE generation units with the plant, we compare two systems: (a) the integrated system, i.e., the flexible operation with VRE generation units, and (b) the non-integrated system, i.e., the flexible operation of the process with a separate electricity generation system considering the VRE capacities installed in the integrated system. Then, we calculate the integration savings as $\mathrm{TAC}_{\mathrm{non\text{-}int}} - \mathrm{TAC}_{\mathrm{int}}$, i.e., the part of the benefit that cannot be obtained by operating the two systems separately.

\cref{tab:synergy} shows that the integrated system reaches a lower TAC than the non-integrated system for the three paper grades, i.e., coupling the VRE generation units with the process creates value beyond their installation. The integration savings amount to 0.6 MEUR for the kraftliner, against 8.6 and 3.3 MEUR for the folding boxboard and the testliner.

\begin{table}[!ht]
\caption{TAC in MEUR of the integrated system and the non-integrated system, and the resulting integration savings, for kraftliner, folding boxboard and testliner. The integration savings correspond to the difference between the non-integrated and the integrated system.}
\centering\begin{tabular}{lcccc}
\hline
Paper grade &  Integrated & Non-integrated & Integration savings \\
\hline
Kraftliner      &  104.1  & 104.7 & 0.6 \\
Folding boxboard &  153.7 & 162.3 & 8.6\\
Testliner        &  122.1  & 125.4 & 3.3  \\
\hline
\end{tabular}
\FloatBarrier \label{tab:synergy}
\end{table}
\FloatBarrier

The integration savings depend on the amount of electricity purchased from the grid, which differs between the paper grades. That is, the locally generated electricity can only displace the electricity that the site purchases, whereas the remainder is sold to the market at the same revenue in the integrated and in the non-integrated system. The kraftliner covers most of its electricity demand with the steam turbine and imports only 16 GWh/y without the VRE generation units, of which the units displace 14 GWh/y, so that most of the electricity generated by the VRE units is sold to the market. In contrast, the folding boxboard and the testliner import 464 and 241 GWh/y, of which 202 and 74 GWh/y are displaced, so that most of the benefit is obtained from the coupling. Therefore, for a site that is close to self-sufficient, e.g., the kraftliner, installing VRE generation units mainly adds an electricity trading activity rather than a supply for the production process, whereas for a grid-dependent site, e.g., the folding boxboard and the testliner, the units displace a large part of the purchased electricity and the coupling to the process is where most of the benefit lies.

In all the designs presented above (\cref{sec:steady_operation,sec:flexible}), each VRE technology that is selected is installed at its maximum admissible capacity, which is bounded by the nominal electricity consumption of the process (\cref{eq:vre_bound}), i.e., 22.7, 62.9 and 23.1 MW per technology for the kraftliner, the folding boxboard and the testliner, respectively. We refer to this admissible capacity as the reference capacity and vary it by a scaling factor between 0.1 and 3.5 to analyze the resulting integration savings.

\begin{figure}[!ht]
\centering
  \includegraphics[width=0.6\textwidth]{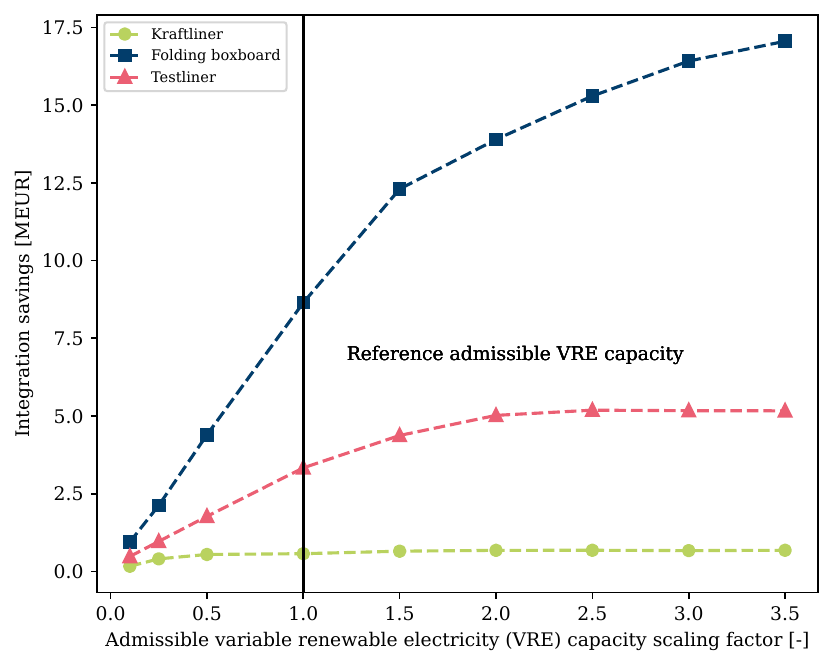}
\caption{Integration savings for the kraftliner, the folding boxboard and the testliner as a function of the admissible VRE capacity, given as a scaling factor of the reference admissible capacity, i.e., the nominal electricity consumption of the process. Markers denote the optimized cases and the connecting lines are interpolated to guide the eye.
\label{fig:sens_synergy}
} 
\end{figure}

\cref{fig:sens_synergy} shows that the integration savings of the folding boxboard increase over the whole range of admissible capacities, reaching 17.1 MEUR at 3.5 times the reference capacity, whereas those of the kraftliner and the testliner saturate at about 0.7 and 5.2 MEUR. For these two grades, the bound is no longer active beyond 2 and 2.5 times the reference capacity, respectively, i.e., the optimal wind power capacity remains at 39.3 and 56.0 MW although larger capacities would be admissible, so that the design and the resulting savings do not change any further. Beyond this point, additional local generation would mainly be sold to the market, whereas in the folding boxboard it still displaces grid import.

Integration savings already arise at small admissible capacities, i.e., at one tenth of the reference capacity they amount to 0.17, 0.95 and 0.48 MEUR for the kraftliner, the folding boxboard and the testliner. This is relevant for existing production sites, where the area for VRE generation is limited and the siting of wind turbines is subject to minimum distances to roads and buildings \citep{SGOBBA2019894}. Integrating VRE generation units with the process is therefore beneficial even when only a fraction of the reference capacity can be installed.

\FloatBarrier

\section{Conclusion}\label{sec:conclusion}

We optimize the design and operation of an integrated pulp and paper mill and its local energy supply system simultaneously for three packaging paper and board grades with different electricity and steam demands, i.e., kraftliner, folding boxboard and testliner. Building on our previous works \citep{OJEDAPAREDES2025109200, OJEDAPAREDES2026109750}, we extend the superstructure optimization approach to the PPI, to on-site VRE generation, and to a flexible process operation that responds to time-varying electricity prices and grid emission factors.

Our results show that the value of on-site VRE generation for an integrated pulp and paper mill is determined by how much electricity the site purchases from the grid, which follows from its pulping route. VRE generation units reduce both the TAC and the GWI of the three grades, and coupling them with the process creates integration savings of 8.6 and 3.3 MEUR for the grid-dependent folding boxboard and testliner, against 0.6 MEUR for the kraftliner, which covers most of its demand with its steam turbine. For the close to self-sufficient kraftliner, the VRE generation units mainly supply the market, which, together with the electricity exported from its steam turbine, enables a negative GWI of $-0.013$ tCO\textsubscript{2eq}/t\textsubscript{paper}. However, this value relies on crediting the exported electricity at the hourly grid emission factor and would decrease with the expected further decarbonization of the electricity sector.

The flexible operation reveals a large gap between its economic and its environmental benefit. In the min-TAC designs, the investment in larger process units offsets 25 to 68\% of the electricity cost savings, so that the TAC decreases by 1.5\% at most, and for the testliner by less than the optimality tolerance. In the min-GWI designs, the GWI decreases by 17 to 35\% for the grid-dependent grades, as the pulping of the whole day is concentrated in the hours of lowest grid emission factor, which requires pulp storage and steam accumulators to decouple the pulping from the downstream demand. However, this environmental benefit requires oversizing the pulping lines up to the assumed bound of five times their steady-state capacity and increases the annualized CAPEX by 52 to 73\%. Therefore, decarbonizing an integrated mill through flexible operation is possible but costly, and its potential is set by the assumed over-capacity rather than by the process itself.

Future research may focus on three aspects. First, the min-GWI flexible designs import up to 268 MW during the hours of concentrated production, so that grid constraints should be represented, either as static import and export capacities at the grid connection or as time-varying grid congestion, as suggested by \citet{CHO2025101954}. In addition, the credit for the exported electricity, which determines the negative GWI of the kraftliner and the environmental benefit of the battery, should be assessed for future, less carbon-intensive electricity mixes. Second, campaign scheduling over weeks or months instead of representative days would allow coordinating the shutdowns of units that cannot be stopped on an hourly basis, such as the paper machine, with the maintenance stops. Whether the economic benefit of the flexible operation remains small at this time scale, as obtained here and for concrete production \citep{OJEDAPAREDES2026109750}, is an open question. Finally, the participation in additional electricity markets, such as intraday or reserve markets, may increase the operational benefit of the flexible operation.

Overall, on-site VRE generation reduces both the TAC and the GWI of integrated pulp and paper mills, and coupling it with the process is economically beneficial in particular for grid-dependent grades, even at small installed capacities. In contrast, the flexible operation offers a large environmental but only a small economic benefit, so that its potential is unlikely to be exploited as long as the investment in oversized process units is not recovered through the electricity market.

\section*{Authorship contribution}
Ariana Y. Ojeda-Paredes: Conceptualization, Methodology, Software, Investigation, Writing – original draft, Visualization. Manuel Dahmen: Conceptualization, Methodology, Writing – review \& editing, Supervision, Funding acquisition.

\section*{Declaration of Competing Interest}
We have no conflict of interest.

\section*{Declaration of Generative AI and AI-assisted technologies}
During the preparation of this article, A.O. used Claude (Anthropic; Claude Opus 5 and Claude Opus 5.5) to improve the language, readability and organization of the text and equations throughout the manuscript and the supporting materials, to support literature search, and to assist with writing plotting scripts. All results were generated by the authors, who reviewed and verified all AI-assisted content and take full responsibility for the manuscript.

\section*{Acknowledgements}
This work was funded by the Helmholtz Association of German Research Centers through program-oriented funding (POF) and the Innovation Pool project  ``Industrielle Transformation 2050'' (industrial transformation 2050). We sincerely thank Alexander Mitsos (Forschungszentrum Jülich, Institute of Climate and Energy Systems) for his valuable comments and suggestions, which improved the manuscript. We also thank Simon Kappenstein (Karlsruhe Institute of Technology, Institute for Automation and Applied Informatics) for the fruitful discussions on how to model the high-temperature heat pump.

\section*{Supporting information}
The following files are available free of charge.
\begin{itemize}
  \item Supporting materials: model parameters, steam turbine model, operational flexibility of the process units, influence of the number of clusters, and additional results (PDF)
\end{itemize}

\renewcommand{\nomname}{Nomenclature}

\renewcommand\nomgroup[1]{%
  \item[\bfseries
  \ifstrequal{#1}{A}{Abbreviations}{%
  \ifstrequal{#1}{B}{Greek symbols}{%
  \ifstrequal{#1}{C}{Latin symbols}{%
  \ifstrequal{#1}{D}{Subscripts}{%
  \ifstrequal{#1}{E}{Superscripts}{}}}}}%
]}

\clearpage
\makeatletter\nom@tempdim 2.4cm\makeatother

\begin{thenomenclature} 
\nomgroup{A}
  \item [{AD}]\begingroup Air-dry\nomeqref {42}\nompageref{35}
  \item [{AEL}]\begingroup Alkaline electrolyzer\nomeqref {42}\nompageref{35}
  \item [{CAPEX}]\begingroup Capital expenditures\nomeqref {42}\nompageref{35}
  \item [{CEPCI}]\begingroup Chemical Engineering Plant Cost Index\nomeqref {42}\nompageref{35}
  \item [{CHIP}]\begingroup Wood chipper\nomeqref {42}\nompageref{35}
  \item [{DE-BARK}]\begingroup De-barking drum\nomeqref {42}\nompageref{35}
  \item [{DIG}]\begingroup Kraft cooking plant\nomeqref {42}\nompageref{35}
  \item [{DR}]\begingroup Demand response\nomeqref {42}\nompageref{35}
  \item [{EUA}]\begingroup European Union Allowances\nomeqref {42}\nompageref{35}
  \item [{EVAP}]\begingroup Evaporator\nomeqref {42}\nompageref{35}
  \item [{GWI}]\begingroup Global warming impact\nomeqref {42}\nompageref{35}
  \item [{HP}]\begingroup High pressure\nomeqref {42}\nompageref{35}
  \item [{HT-HP}]\begingroup High-temperature heat pump\nomeqref {42}\nompageref{35}
  \item [{LHV}]\begingroup Lower heating value\nomeqref {42}\nompageref{35}
  \item [{LP}]\begingroup Low pressure\nomeqref {42}\nompageref{35}
  \item [{MILP}]\begingroup Mixed-integer linear programming\nomeqref {42}\nompageref{35}
  \item [{MP}]\begingroup Medium pressure\nomeqref {42}\nompageref{35}
  \item [{PAPER-SYS}]\begingroup Paper making system\nomeqref {42}\nompageref{35}
  \item [{PEMEL}]\begingroup Proton exchange membrane electrolyzer\nomeqref {42}\nompageref{35}
  \item [{PV}]\begingroup Photovoltaic\nomeqref {42}\nompageref{35}
  \item [{REC-BOIL}]\begingroup Recovery boiler\nomeqref {42}\nompageref{35}
  \item [{RECAUST}]\begingroup Recausticizing plant\nomeqref {42}\nompageref{35}
  \item [{RFP}]\begingroup Recycled fiber pulping\nomeqref {42}\nompageref{35}
  \item [{TAC}]\begingroup Total annualized cost\nomeqref {42}\nompageref{35}
  \item [{TMP}]\begingroup Thermomechanical pulping\nomeqref {42}\nompageref{35}
  \item [{TURB}]\begingroup Steam turbine\nomeqref {42}\nompageref{35}
  \item [{VRE}]\begingroup Variable renewable electricity\nomeqref {42}\nompageref{35}
  \item [{WT}]\begingroup Wind turbine\nomeqref {42}\nompageref{35}
\nomgroup{B}
  \item [{\(\alpha\)}]\begingroup Cost scale factor\nomeqref {42}\nompageref{35}
  \item [{\(\Delta H\)}]\begingroup Heat of reaction\nomeqref {42}\nompageref{35}
  \item [{\(\Delta t\)}]\begingroup Duration of one time step\nomeqref {42}\nompageref{35}
  \item [{\(\eta\)}]\begingroup Efficiency\nomeqref {42}\nompageref{35}
  \item [{\(\gamma\)}]\begingroup Project lifetime\nomeqref {42}\nompageref{35}
  \item [{\(\nu\)}]\begingroup Stoichiometric coefficient\nomeqref {42}\nompageref{35}
  \item [{\(\omega\)}]\begingroup Cluster weight\nomeqref {42}\nompageref{35}
  \item [{\(\phi\)}]\begingroup Recoverable fraction of paper machine heat\nomeqref {42}\nompageref{35}
  \item [{\(\sigma\)}]\begingroup Discount rate\nomeqref {42}\nompageref{35}
  \item [{\(\tau\)}]\begingroup Battery charging and discharging duration\nomeqref {42}\nompageref{35}
  \item [{\(\zeta\)}]\begingroup Mass conversion factor\nomeqref {42}\nompageref{35}
\nomgroup{C}
  \item [{\(\mathcal{B}_{\ell}\)}]\begingroup Set of units supplying steam at pressure level \(\ell\)\nomeqref {42}\nompageref{35}
  \item [{\(\mathcal{C}\)}]\begingroup Set of components\nomeqref {42}\nompageref{35}
  \item [{\(\mathcal{C}^{ns}\)}]\begingroup Set of non-storage components\nomeqref {42}\nompageref{35}
  \item [{\(CEPCI\)}]\begingroup CEPCI value\nomeqref {42}\nompageref{35}
  \item [{\(CF\)}]\begingroup Capacity factor\nomeqref {42}\nompageref{35}
  \item [{\(COP\)}]\begingroup Coefficient of performance\nomeqref {42}\nompageref{35}
  \item [{\(CRF\)}]\begingroup Capital recovery factor\nomeqref {42}\nompageref{35}
  \item [{\(CX\)}]\begingroup Capital expenditures\nomeqref {42}\nompageref{35}
  \item [{\(c_{fee}\)}]\begingroup Grid fee\nomeqref {42}\nompageref{35}
  \item [{\(D\)}]\begingroup Size of component\nomeqref {42}\nompageref{35}
  \item [{\(\mathcal{E}^{el}\)}]\begingroup Set of components with electricity demand\nomeqref {42}\nompageref{35}
  \item [{\(\mathcal{E}^{st}_{\ell}\)}]\begingroup Set of components with steam demand at pressure level \(\ell\)\nomeqref {42}\nompageref{35}
  \item [{\(\dot{E}\)}]\begingroup Energy flow\nomeqref {42}\nompageref{35}
  \item [{\(EF\)}]\begingroup Emission factor\nomeqref {42}\nompageref{35}
  \item [{\(\mathcal{F}^{E}_{c}\)}]\begingroup Set of energy flows of component \(c\)\nomeqref {42}\nompageref{35}
  \item [{\(\mathcal{F}^{M}_{c}\)}]\begingroup Set of mass flows of component \(c\)\nomeqref {42}\nompageref{35}
  \item [{\(\dot{F}\)}]\begingroup Storage inflow or outflow\nomeqref {42}\nompageref{35}
  \item [{\(f^{st}\)}]\begingroup Specific steam requirement\nomeqref {42}\nompageref{35}
  \item [{\(\mathcal{G}\)}]\begingroup Set of electricity-generation units\nomeqref {42}\nompageref{35}
  \item [{\(GWI\)}]\begingroup Global warming impact\nomeqref {42}\nompageref{35}
  \item [{\(\mathcal{H}\)}]\begingroup Set of hourly periods within a day\nomeqref {42}\nompageref{35}
  \item [{\(\hat{h}\)}]\begingroup Specific enthalpy\nomeqref {42}\nompageref{35}
  \item [{\(K\)}]\begingroup Number of typical-day clusters\nomeqref {42}\nompageref{35}
  \item [{\(\mathcal{K}\)}]\begingroup Set of typical-day clusters\nomeqref {42}\nompageref{35}
  \item [{\(\mathcal{M}\)}]\begingroup Set of material sources\nomeqref {42}\nompageref{35}
  \item [{\(\dot{M}\)}]\begingroup Mass flow\nomeqref {42}\nompageref{35}
  \item [{\(\mathcal{N}\)}]\begingroup Set of sinks\nomeqref {42}\nompageref{35}
  \item [{\(\mathcal{O}_{u}\)}]\begingroup Set of products of conversion unit \(u\)\nomeqref {42}\nompageref{35}
  \item [{\(OX\)}]\begingroup Operating expenditures\nomeqref {42}\nompageref{35}
  \item [{\(p\)}]\begingroup Commodity or certificate price\nomeqref {42}\nompageref{35}
  \item [{\(p^{min}\)}]\begingroup Minimum part-load factor\nomeqref {42}\nompageref{35}
  \item [{\(PC\)}]\begingroup Specific electricity requirement\nomeqref {42}\nompageref{35}
  \item [{\(\dot{Q}^{rec}\)}]\begingroup Recovered waste heat\nomeqref {42}\nompageref{35}
  \item [{\(R\)}]\begingroup Revenue from electricity sales\nomeqref {42}\nompageref{35}
  \item [{\(\mathcal{R}_{u}\)}]\begingroup Set of reactants of conversion unit \(u\)\nomeqref {42}\nompageref{35}
  \item [{\(\mathcal{S}\)}]\begingroup Set of commodities\nomeqref {42}\nompageref{35}
  \item [{\(\dot{S}\)}]\begingroup Energy or material flow from source or to sink\nomeqref {42}\nompageref{35}
  \item [{\(SOC\)}]\begingroup State of charge\nomeqref {42}\nompageref{35}
  \item [{\(\mathcal{T}\)}]\begingroup Set of time steps\nomeqref {42}\nompageref{35}
  \item [{\(T^{fix}\)}]\begingroup Maintenance cost factor\nomeqref {42}\nompageref{35}
  \item [{\(TAC\)}]\begingroup Total annualized cost\nomeqref {42}\nompageref{35}
  \item [{\(\mathcal{U}\)}]\begingroup Set of conversion units\nomeqref {42}\nompageref{35}
  \item [{\(\mathcal{W}\)}]\begingroup Set of storage units\nomeqref {42}\nompageref{35}
  \item [{\(w\)}]\begingroup Molecular weight\nomeqref {42}\nompageref{35}
  \item [{\(x\)}]\begingroup Decision to install a component\nomeqref {42}\nompageref{35}
  \item [{\(y\)}]\begingroup Decision to operate a component\nomeqref {42}\nompageref{35}
\nomgroup{D}
  \item [{\(\ell\)}]\begingroup Steam pressure level\nomeqref {42}\nompageref{35}
  \item [{act}]\begingroup Actual\nomeqref {42}\nompageref{35}
  \item [{bat}]\begingroup Battery\nomeqref {42}\nompageref{35}
  \item [{c}]\begingroup Component\nomeqref {42}\nompageref{35}
  \item [{CO$_2$}]\begingroup Fossil CO$_2$ emissions\nomeqref {42}\nompageref{35}
  \item [{cond}]\begingroup Condensing section\nomeqref {42}\nompageref{35}
  \item [{el}]\begingroup Electricity\nomeqref {42}\nompageref{35}
  \item [{exp}]\begingroup Exported electricity\nomeqref {42}\nompageref{35}
  \item [{g}]\begingroup Electricity-generation unit\nomeqref {42}\nompageref{35}
  \item [{grid}]\begingroup Electricity grid\nomeqref {42}\nompageref{35}
  \item [{h}]\begingroup Hourly period\nomeqref {42}\nompageref{35}
  \item [{hp}]\begingroup High-temperature heat pump\nomeqref {42}\nompageref{35}
  \item [{i}]\begingroup Energy/material input stream\nomeqref {42}\nompageref{35}
  \item [{in}]\begingroup Turbine inlet\nomeqref {42}\nompageref{35}
  \item [{is}]\begingroup Isentropic\nomeqref {42}\nompageref{35}
  \item [{j}]\begingroup Energy/material output stream\nomeqref {42}\nompageref{35}
  \item [{k}]\begingroup Typical-day cluster\nomeqref {42}\nompageref{35}
  \item [{LP}]\begingroup Low pressure\nomeqref {42}\nompageref{35}
  \item [{m}]\begingroup Material source\nomeqref {42}\nompageref{35}
  \item [{mech}]\begingroup Mechanical\nomeqref {42}\nompageref{35}
  \item [{MP}]\begingroup Medium pressure\nomeqref {42}\nompageref{35}
  \item [{n}]\begingroup Sink\nomeqref {42}\nompageref{35}
  \item [{ng}]\begingroup Natural gas\nomeqref {42}\nompageref{35}
  \item [{o}]\begingroup Product\nomeqref {42}\nompageref{35}
  \item [{paper}]\begingroup Paper making system\nomeqref {42}\nompageref{35}
  \item [{pv}]\begingroup Photovoltaic\nomeqref {42}\nompageref{35}
  \item [{r}]\begingroup Reactant\nomeqref {42}\nompageref{35}
  \item [{s}]\begingroup Commodity\nomeqref {42}\nompageref{35}
  \item [{th}]\begingroup Thermal storage\nomeqref {42}\nompageref{35}
  \item [{turb}]\begingroup Steam turbine\nomeqref {42}\nompageref{35}
  \item [{u}]\begingroup Conversion unit\nomeqref {42}\nompageref{35}
  \item [{w}]\begingroup Storage unit\nomeqref {42}\nompageref{35}
  \item [{wt}]\begingroup Wind turbine\nomeqref {42}\nompageref{35}
\nomgroup{E}
  \item [{cond}]\begingroup Condensing\nomeqref {42}\nompageref{35}
  \item [{dir}]\begingroup Direct\nomeqref {42}\nompageref{35}
  \item [{E}]\begingroup Energy\nomeqref {42}\nompageref{35}
  \item [{el}]\begingroup Electric\nomeqref {42}\nompageref{35}
  \item [{fix}]\begingroup Fixed\nomeqref {42}\nompageref{35}
  \item [{in}]\begingroup Input\nomeqref {42}\nompageref{35}
  \item [{ind}]\begingroup Indirect\nomeqref {42}\nompageref{35}
  \item [{M}]\begingroup Mass\nomeqref {42}\nompageref{35}
  \item [{max}]\begingroup Maximum\nomeqref {42}\nompageref{35}
  \item [{min}]\begingroup Minimum\nomeqref {42}\nompageref{35}
  \item [{nom}]\begingroup Nominal\nomeqref {42}\nompageref{35}
  \item [{ns}]\begingroup Non-storage\nomeqref {42}\nompageref{35}
  \item [{ope}]\begingroup Operating\nomeqref {42}\nompageref{35}
  \item [{out}]\begingroup Output\nomeqref {42}\nompageref{35}
  \item [{rec}]\begingroup Recovered\nomeqref {42}\nompageref{35}
  \item [{ref}]\begingroup Reference\nomeqref {42}\nompageref{35}
  \item [{ret}]\begingroup Condensate return\nomeqref {42}\nompageref{35}
  \item [{st}]\begingroup Steam\nomeqref {42}\nompageref{35}
  \item [{var}]\begingroup Variable\nomeqref {42}\nompageref{35}
\end{thenomenclature}

\printbibliography

\newpage

\begin{minipage}[b][1.87in]{3.33in}
  \centering
  \includegraphics[width=3.33in, height=1.87in, keepaspectratio]{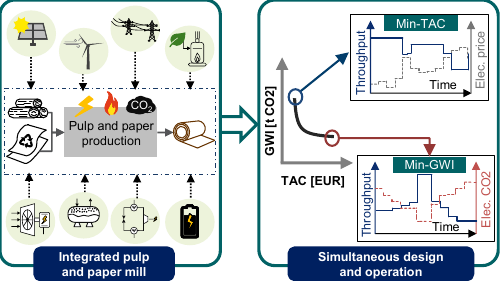}
\end{minipage}

\end{document}

\pagestyle{plain}
  
  \begin{center}
    \begin{large}
      \textbf{Supporting Materials - \mytitle}
    \end{large} \\
    \myauthor
  \end{center}
  \vspace{0.5cm}
  \begin{footnotesize}
    \affil
    \begin{itemize}[leftmargin=3mm, itemsep=0mm]
    \item[$^*$] E-mail: m.dahmen@fz-juelich.de
  \end{itemize}
  \end{footnotesize}
  \vspace{0.5cm}

\doublespacing

\section{Process parameters}\label{sec:process_SI}

To model the pulp and paper production process and the pulping technologies described in Section 2.1 and Section 2.3 of the main manuscript, we consider the parameters listed in \cref{tab:pp_parameters}. The lower heating value of the bark is not reported directly, so we calculate it from its higher heating value on a dry basis, its hydrogen content, and its dry content \citep{Kangas2014EvaluationOF}, by
\begin{equation}
LHV_\mathrm{dry} = HHV_\mathrm{dry} - m_\mathrm{H_2O}\cdot \Delta h_\mathrm{vap},
\end{equation}
where $\Delta h_\mathrm{vap}=2.44$ MJ/kg is the heat of vaporization of water at 25°C \citep{felder2020elementary}, and $m_\mathrm{H_2O}$ is the mass of water formed per unit mass of dry bark from the hydrogen mass fraction in bark $w_\mathrm{H}=0.0565$ \citep{Kangas2014EvaluationOF}. We then convert the lower heating value to a wet basis by accounting for the evaporation of the moisture contained in the bark:
\begin{equation}
LHV_\mathrm{wet}=x_\mathrm{dry} \cdot LHV_\mathrm{dry} - (1 - x_\mathrm{dry}) \cdot \Delta h_\mathrm{vap}.
\end{equation}
With $HHV_\mathrm{dry}=20.53$ MJ/kg and a dry content $x_\mathrm{dry}=0.40$ \citep{Kangas2014EvaluationOF}, we obtain a lower heating value of the wet bark of 6.25 MJ/kg reported in \cref{tab:pp_parameters}.

\begin{table}[!ht]
\centering
\caption{Process parameters for modeling an integrated pulp and paper production plant considering different pulping routes: chemical, thermomechanical and recycling
\label{tab:pp_parameters}}
\resizebox{\textwidth}{!}{
\begin{tabular}{llll} \hline
\centering
Parameter & Value & Unit & Reference\\\hline
Bark content of round wood  & 9 & \% & [1] \\
Kraft pulp yield  & 47.4 & \% & [1] \\
Kraft pulp consistency & 13 & \% & [1] \\
Strong black liquor solids concentration & 80 & \% & [1] \\
Weak black liquor solids concentration & 17.2 & \% & [1] \\
White liquor make-up requirement & 9.2 & kg/t\textsubscript{AD pulp}  & [1] \\
Reject fraction from screening & 1.7 & \%  & [1] \\
Knot fraction from screening & 0.3 & \%  & [1] \\
High pressure steam temperature & 505 & °C  & [1] \\
High pressure steam pressure & 103 & bar  & [1] \\
Smelt production & 750 & kg\textsubscript{smelt}/t\textsubscript{AD pulp}  & [1] \\
White liquor production & 3.98 & m\textsuperscript{3}/t\textsubscript{AD pulp}  & [1] \\
Lime production & 0.23 & t\textsubscript{CaO}/t\textsubscript{AD pulp}  & [1] \\
ClO\textsubscript{2} for bleaching requirement & 39 & kg\textsubscript{ClO\textsubscript{2}}/t\textsubscript{AD pulp} & [1] \\
NaOH for bleaching requirement & 9.8 & kg\textsubscript{NaOH}/t\textsubscript{AD pulp} & [1] \\
H\textsubscript{2}O\textsubscript{2} for bleaching requirement & 3.7 & kg\textsubscript{H\textsubscript{2}O\textsubscript{2}}/t\textsubscript{AD pulp} & [1] \\
Bark lower heating value  & 6.25 & MJ/kg\textsubscript{wet bark} & Calculated from [1], [2] \\
High pressure steam from recovery boiler & 6.9 & t\textsubscript{steam}/t\textsubscript{AD pulp}  & [3] \\
Biogenic CO\textsubscript{2} from black liquor combustion & 2000 & kg\textsubscript{CO\textsubscript{2}}/t\textsubscript{AD pulp}  & Mean from [4] \\
Thermomechanical pulp yield  & 97.5 & \% & [5] \\
Thermomechanical pulp consistency & 4.25 & \% & Mean from [6] \\
Recycled fiber pulp consistency & 4.25 & \% & Mean from [6] \\
Recycled fiber pulp yield  & 81 & \% & [7] \\
H\textsubscript{2}O\textsubscript{2} for brightening requirement & 20 & kg\textsubscript{H\textsubscript{2}O\textsubscript{2}}/t\textsubscript{AD pulp} & [7] \\
Na\textsubscript{2}SiO\textsubscript{3} for brightening requirement & 30 & kg\textsubscript{Na\textsubscript{2}SiO\textsubscript{3}}/t\textsubscript{AD pulp} & [8] \\
NaOH for brightening requirement & 40 & kg\textsubscript{NaOH}/t\textsubscript{AD pulp} & [8] \\
Paper solids content & 95 & \% & Mean from [9] \\
Mix pulp consistency & 4 & \% & Mean from [10] \\
\hline
\end{tabular}
}
\begin{flushleft} 
    \footnotesize
    {t\textsubscript{AD pulp}: Air Dry ton of pulp, defined as pulp with 90\% dry content.}\\ [3mm]
    {[1]: \cite{Kangas2014EvaluationOF}}\\
    {[2]: \cite{felder2020elementary}}\\
    {[3]: \cite{IEGHG2016_pulp_paper}}\\
    {[4]: \cite{Kuparinen2019}}\\
    {[5]: \cite{Sundholm1999_MechanicalPulping}}\\
    {[6]: \cite{Bonhivers2013_ProcessIntegrationPulpPaper}}\\
    {[7]: \cite{Ewijk2018}}\\
    {[8]: \cite{Rouleau1996}}\\
    {[9]: \cite{Sadeghi2003}}\\
    {[10]: \cite{Holik2006HandbookOP}}\\
\end{flushleft}
\end{table}
\FloatBarrier

\section{Commodity and CO\textsubscript{2} certificate prices, and emission factors }\label{sec:prices_emissions_SI}

The prices and the direct and indirect emission factors described in Section 2.7 and Section 2.8 of the main manuscript are summarized in \cref{tab:prices_emission_parameters}. The reported values correspond to market and literature data and are used consistently across all scenarios. In particular, for the price of softwood we considered an average value of 40 EUR/m\textsuperscript{3} of industrial softwood  \citep{WBV2025}. We convert this value to a mass basis by considering a dry wood density of 416 kg/m\textsuperscript{3} and a moisture content of 50\% \citep{Kangas2014EvaluationOF}, which results in a price of 48.1 EUR/t, as reported in \cref{tab:prices_emission_parameters}. The prices of the chemicals, i.e., ClO\textsubscript{2}, H\textsubscript{2}O\textsubscript{2}, NaOH and Na\textsubscript{2}SiO\textsubscript{3}, are updated from their original reference years to 2025 using the Producer Price Index for the manufacture of other inorganic basic chemicals in Germany \citep{EurostatPPI2026}. In addition, we assume the price of white liquor make-up to be that of NaOH, as its amount is expressed in NaOH equivalents \citep{Kangas2014EvaluationOF}. All prices refer to 2025 values, except for recovered paper, which is based on the most recent available data from 2024. The costs that are reported in USD in the literature were converted to EUR with currency exchange factors, see \cref{tab:exchange}.

To quantify the emission factor of recovered paper, we consider a cut-off (recycled content) approach to recycling, i.e., the production impacts of the recovered paper are assigned to its first product system \citep{Gemechu2013ACO}. Therefore, we only account for the emissions due to transportation of the recovered paper to the mill gate. The upstream emission factor for recovered paper is calculated from the transport demand for recovered paper in testliner production reported by the European Federation of Corrugated Board Manufacturers \citep{FEFCO2024}, normalized by a consumption of 1.057 t of recovered paper per tonne of product \citep{FEFCO2024}, together with freighting goods and well-to-tank emission factors from the Department for Energy Security and Net Zero \citep{DESNZ2026}. The resulting factor is 0.033 tCO\textsubscript{2} per tonne of recovered paper. For softwood (virgin fiber), the emission factor includes forestry operations and transport up to the plant gate, reported as 37.48 kg CO\textsubscript{2}/m\textsuperscript{3} for industrial wood \citep{KLEIN201645}. We convert this value to a mass basis assuming a dry wood density of 416 kg/m\textsuperscript{3} \citep{Kangas2014EvaluationOF} and a moisture content of 50\% \citep{Kangas2014EvaluationOF}, resulting in 0.060 tCO\textsubscript{2}/t. For sodium hydroxide (NaOH), used in kraft bleaching and thermomechanical brightening, we consider an emission factor of 1.10 gCO\textsubscript{2}/g \citep{EPA2016}. The same factor is applied to white liquor make-up, as its amount is expressed in NaOH equivalents \citep{Kangas2014EvaluationOF}. The direct emission factor of natural gas combustion is derived from its combustion stoichiometry and combustion reaction in \cref{tab:reactions}.

\begin{table}[!htb]
    \caption{Price and emission data for sources and sinks}
    \centering
    \resizebox{\textwidth}{!}{
    \begin{tabular}{lllc} 
        \hline
         & Value & Unit & Reference\\\hline
        Softwood price  & 48.1 & EUR/t & Calculated from [1], [2]\\
        Wood chips price  & 100.45 & EUR/t & [3]\\
        Green hydrogen price & 7.5 & EUR/kg & [4]\\
        Natural gas price & 67.5 & EUR/MWh & [5]\\
        European Union Allowances price & 73.7 & EUR/t & [6]\\ 
        Recovered paper price & 156 & EUR/t & [7]\\ 
        ClO\textsubscript{2} for bleaching price & 551.76 & EUR/t & Calculated from [1], [8]\\ 
        NaOH for bleaching price & 537.24 & EUR/t & Calculated from [1], [8]\\ 
        H\textsubscript{2}O\textsubscript{2} for bleaching price & 726 & EUR/t & Calculated from [1], [8]\\  
        NaOH for brightening price & 537.24 & EUR/t & Calculated from [1], [8]\\ 
        Na\textsubscript{2}SiO\textsubscript{3} for brightening price & 501.65 & EUR/t & Calculated from [8], [9]\\
        H\textsubscript{2}O\textsubscript{2} for brightening price & 726 & EUR/t & Calculated from [1], [8]\\  
        White liquor price & 537.24 & EUR/t & Calculated from [1], [8]\\
        Upstream softwood emissions & 0.06 & tCO\textsubscript{2}/t & Calculated from [1], [10]\\
        Upstream recovered paper emissions & 0.033 & tCO\textsubscript{2}/t & Calculated from [11], [12]\\
        Upstream white liquor emissions & 1.1 & tCO\textsubscript{2}/t NaOH & [13]\\
        Upstream NaOH emissions & 1.1 & tCO\textsubscript{2}/t NaOH & [13]\\
        Upstream ClO\textsubscript{2} emissions & 6.33 & tCO\textsubscript{2}/t ClO\textsubscript{2} & [14]\\
        Upstream H\textsubscript{2}O\textsubscript{2} emissions & 1.16 & tCO\textsubscript{2}/t H\textsubscript{2}O\textsubscript{2} & [14]\\
        Upstream Na\textsubscript{2}SiO\textsubscript{3} emissions &0.71 & tCO\textsubscript{2}/t Na\textsubscript{2}SiO\textsubscript{3} & [14]\\
        Upstream natural gas emissions & 24.5 & gCO\textsubscript{2}/kWh & [15]\\
        Upstream wood chips emissions  & 15.7 & gCO\textsubscript{2}/kWh & [16]  \\
        Upstream green hydrogen emissions  & 0.97 & kgCO\textsubscript{2}/kgH\textsubscript{2} & [17]  \\
        Emission factor for PV installation & 0.0418 & tCO\textsubscript{2}/(kW\textsubscript{p}$\cdot$a) & [18] \\
        Emission factor for wind power installation & 0.0305 & tCO\textsubscript{2}/(kW$\cdot$a) & [19]\\
        Emission factor for battery installation & 0.011 & tCO\textsubscript{2}/(kWh$\cdot$a) & [20]\\
        Emission factor for natural gas combustion & 2.75 & gCO\textsubscript{2}/g  & Stoichiometry\\
        \hline
    \end{tabular}
    }
    \begin{flushleft} 
        \footnotesize
        {[1]: \citep{Kangas2014EvaluationOF}}\\
        {[2]: \citep{WBV2025}}\\
        {[3]: \citep{CARMEN2025}}\\
        {[4]: \citep{oekobaudat2024}}\\
        {[5]: \citep{Bericht2025}}\\
        {[6]: \citep{EEX2025}}\\
        {[7]: \citep{eurostatrecovered}}\\
        {[8]: \citep{EurostatPPI2026}}\\
        {[9]: \citep{LI2020119868}}\\
        {[10]: \citep{KLEIN201645}}\\
        {[11]: \citep{FEFCO2024}}\\
        {[12]: \citep{DESNZ2026}}\\
        {[13]: \citep{EPA2016}}\\
        {[14]: \citep{Veolia2011}}\\
        {[15]: \citep{ladage2021}}\\
        {[16]: \citep{lauf2026}}\\
        {[17]: \citep{YANG2022133727}}\\
        {[18]: \citep{frischknecht2022}}\\
        {[19]: \citep{Garrett-2013-93681}}\\
        {[20]: \citep{PETERS2017491}}
    \end{flushleft} 
    \label{tab:prices_emission_parameters}
\end{table}

\section{Investment and operational cost parameters}\label{sec:investment_SI}

In Section 3.4 of the main manuscript, we calculate the capital expenditures, i.e., the equipment costs, based on the investment cost correlation parameters in \cref{tab:Investment} and the Chemical Engineering Plant Cost Index (CEPCI) values in \cref{tab:CEPCI_values}. All reference costs are reported for the year of the corresponding source and are updated by means of the CEPCI values to 2025.

To estimate the investment cost of the thermomechanical pulping and recycled fiber pulping plants (TMP and RFP), for which only specific costs were available, we use 1000 USD per annual t\textsubscript{AD pulp} for TMP \citep{Kramer2009} and 485 USD per annual t\textsubscript{AD pulp} for RFP \citep{Lahdetie2009}. As these values are not associated with a reference plant size, we consider the reference capacity of 700 t\textsubscript{AD pulp}/d reported by \citet{BAT_Suhr_2015} for a new integrated mechanical pulp mill, together with 8760 operating hours per year, and assume the same capacity for both units. The resulting reference costs are reported in \cref{tab:Investment}.

For the photovoltaic (PV), the wind turbine (WT), the high-temperature heat pump (HT-HP), the battery (BAT), and the electrolyzers, we consider linear investment costs. For the alkaline electrolyzer (AEL) and the polymer exchange membrane electrolyzer (PEMEL), we consider reference investment costs of 1180 and 1640 EUR/kW\textsubscript{el}, respectively \citep{van2018}. For HT-HP, we consider an average value for industrial heat pumps of 400 EUR/kW \citep{MEYERS2018893}. For PV, we consider 800 EUR/kWp and for WT 1600 EUR/kW, corresponding to the average of the investment cost ranges reported for ground-mounted PV and onshore wind in Germany \citep{KostISE2024}. For BAT, we consider an investment cost of 433 EUR/kWh \citep{GALTELAND2026127723}.

Based on available data, we also consider linear investment costs for the storage units. Bark, wood chips, and stripped logs are stored in outdoor stockpiles (BK-STO, WC-STO and LOG-STO) at a cost of 0.35 EUR/m\textsuperscript{3} \citep{Balsari2010}. For wood chips and bark, we consider a bulk density of 0.209 t\textsubscript{dry}/m\textsuperscript{3} \citep{SAHOO201827}, which corresponds to 0.837 EUR per tonne of wet material given a dry content of 50\%. For logs, we derive the bulk density from a green wood density of 1050 kg/m\textsuperscript{3} \citep{Tomczak2015} and a stacking factor for roundwood piles of 0.6 \citep{Kofman2010}, yielding a storage density of 0.63 t\textsubscript{wet}/m\textsuperscript{3} and a cost of 0.556 EUR per tonne of wet material. For steam storage, we consider steam accumulators with a linear investment cost of 191 EUR/kg of stored steam \citep{GALTELAND2026127723}, which we assume for both pressure levels. We convert this cost to an energy basis using the enthalpy difference of the corresponding steam header, i.e., 0.605 kWh/kg for medium-pressure (MP) steam and 0.620 kWh/kg for low-pressure (LP) steam, resulting in storage costs of 316 EUR/kWh (MPs-STO) and 308 EUR/kWh (LPs-STO), respectively.

\begin{table}[!htb]
\caption{Investment cost correlation parameters}
    \centering
    \resizebox{\textwidth}{!}{

    \begin{tabular}{lllll}
        
        \hline
        \multicolumn{5}{l}{Pulp and paper production system} \\
        \hline
        Component & Base cost (EUR) & Base size & Scale factor & Reference \\
        \hline
        DE-BARK  & 439,072 &  38 t/h & 0.6 & [1]\\
        CHIP & 389,967 &  35 t/h  & 0.6 & [1]\\
        DIG & 107,000,000  &  116 t\textsubscript{AD pulp}/h & 0.6 & [2]\\
        BLEACH & 52,000,000 &  83 t\textsubscript{AD pulp}/h  & 0.6 & [3]\\
        EVAP  & 50,000,000 &  603 t H\textsubscript{2}O/h  & 0.6 & [3]\\
        RECAUST & 52,000,000 &  348 m\textsuperscript{3}/h  & 0.6 & [3]\\
        TMP  & 216,580,487 &  29.2 t\textsubscript{AD pulp}/h  & 0.6 & Calculated from [4]\\
        RFP & 133,173,025 &  29.2 t\textsubscript{AD pulp}/h  & 0.6 & Calculated from [5]\\
        PAPER-SYS & 136,000,000 &  46 t\textsubscript{AD pulp}/h  & 0.6 & [2]\\
        \hline
        \hline
        \multicolumn{5}{l}{Energy generation and supply} \\
        \hline
        Component & Base cost (EUR) & Base size & Scale factor & Reference \\
        \hline
        BK-BOIL  & 56,000,000 &  82,000 kW  & 0.6 & [2] \\
        REC-BOIL  & 82,327,113 &  441,000 kW  & 0.6 & [6]\\
        TURB  & 49,000,000 &  175,000 kW & 0.6 & [2]\\
        EL-BOIL  & 2,269,216 &  50,000 kW  & 0.606 & [7]\\
        MULTI-BOIL  & 56,000,000 &  82,000 kW  & 0.6 & Assumed as bark boiler\\
        \hline
        \hline        
        \multicolumn{5}{l}{Storage tanks} \\
        \hline
        Component & Base cost (EUR) & Base size & Scale factor & Reference \\
        \hline
        BLw-STO & 174,000 &  76.7 m\textsuperscript{3}  & 0.7 & [8]\\
        BLs-STO &  174,000 &  76.7 m\textsuperscript{3}  & 0.7 & [8]\\
        KRAFT-STO & 51,000 &  379 m\textsuperscript{3}  & 0.6 & [9]\\
        TMP-STO & 51,000 &  379 m\textsuperscript{3}  & 0.6 & [9]\\
        RFP-STO & 51,000 &  379 m\textsuperscript{3}  & 0.6 & [9]\\
        \hline
    \end{tabular}
    }
    \begin{flushleft} 
        \footnotesize
        {[1]: \citep{MANOUCHEHRINEJAD2021483}}\\
        {[2]: \citep{IEGHG2016_pulp_paper}}\\
        {[3]: \citep{Kangas2014EvaluationOF}}\\
        {[4]: \citep{Kramer2009}}\\
        {[5]: \citep{Lahdetie2009}}\\
        {[6]: \citep{Lundberg2014}}\\
        {[7]: \citep{zuberi2022electrification, OJEDAPAREDES2025109200}}\\
        {[8]: \citep{BL2F2024}}\\
        {[9]: \citep{Loh2002}}\\
    \end{flushleft} 
    \label{tab:Investment}
\end{table}

\FloatBarrier
\begin{table}[!htb]
    \caption{CEPCI parameters values}
    \centering
    \begin{tabular}{lllc} 
        \hline
        Parameter & Value & Reference  \\\hline
        ${CEPCI_{1998}}$ & 389.5  & \citep{CEPCI1989}\\
        ${CEPCI_{2000}}$ & 394.1  & \citep{CEPCI1989}\\
        ${CEPCI_{2003}}$ & 402.0  & \citep{CEPCI2005}\\
        ${CEPCI_{2005}}$ & 468.2  & \citep{CEPCI2005}\\
        ${CEPCI_{2010}}$ & 550.8  & \citep{CEPCI2005}\\
        ${CEPCI_{2012}}$ & 584.6  & \citep{CEPCI2016}\\
        ${CEPCI_{2017}}$ & 567.5  & \citep{CEPCI2017}\\
        ${CEPCI_{2018}}$ & 603.1  & \citep{CEPCI2018}\\
        ${CEPCI_{2025}}$ & 836.5 & \citep{CEPCI2025}\\
        \hline
    \end{tabular}
    \label{tab:CEPCI_values}
\end{table}
\FloatBarrier

Costs reported in USD in the literature are converted to EUR using the currency exchange factors listed in \cref{tab:exchange}. For the recovery boiler, the investment cost is reported in Swedish krona (SEK), so we use the exchange rate of 9.11 SEK/EUR in 2003 \citep{Lundberg2014}.

\FloatBarrier
\begin{table}[!htb]
    \caption{Currency exchange rate values \citep{Exchangerate}}
    \centering
    \begin{tabular}{cc} 
        \hline
        Cost year reported & Value (USD/EUR) \\\hline
        2000 & 0.9305  \\
        2005 & 1.1797  \\
        2010 & 1.3362  \\
        2017 & 1.1993  \\
        2018 & 1.1450  \\
        2025 & 1.1750  \\
        \hline
    \end{tabular}
    \label{tab:exchange}
\end{table}
\FloatBarrier

\cref{tab:opex_base} summarizes the project lifetime and discount rate used to annualize capital expenditures, together with the fixed operational expenditures, expressed as an annual percentage of the investment cost.

\begin{table}[!htb]
    \caption{Capital recovery factor and fixed operational expenditures parameters}
    \centering
    \begin{tabular}{lllc} 
        \hline
        Parameter & Value & Unit & Reference\\\hline
        Discount rate & 6.6 & \%/y & [1]\\
        Project lifetime & 25 & years & [2]\\
        AEL fixed OPEX ($T_{AEL}^{fix}$) & 4 & \%/y & [3]\\
        PEMEL fixed OPEX ($T_{PEMEL}^{fix}$) & 4 & \%/y & [3]\\
        EL$-$BOIL fixed OPEX ($T_{EL-BOIL}^{fix}$) & 1 & \%/y & [4]\\
        HT$-$HP fixed OPEX ($T_{HT-HP}^{fix}$) & 2.5 & \%/y & [5]\\
        EVAP fixed OPEX ($T_{EVAP}^{fix}$) & 6 & \%/y & [2]\\
        REC$-$BOIL fixed OPEX ($T_{REC-BOIL}^{fix}$) & 6 & \%/y & [2]\\
        RECAUST fixed OPEX ($T_{RECAUST}^{fix}$) & 6 & \%/y & [2]\\
        PV fixed OPEX ($T_{PV}^{fix}$) & 1.83 & \%/y & [6]\\
        WT fixed OPEX ($T_{WT}^{fix}$) & 1.17 & \%/y & [6]\\
        BAT fixed OPEX ($T_{BAT}^{fix}$) & 2 & \%/y & [7]\\
        LPs$-$STO fixed OPEX ($T_{LPs-STO}^{fix}$) & 2 & \%/y & [7]\\
        MPs$-$STO fixed OPEX ($T_{MPs-STO}^{fix}$) & 2 & \%/y & [7]\\
        PAPER$-$SYS fixed OPEX ($T_{PAPER-SYS}^{fix}$) & 4 & \%/y & [2]\\
        LOG$-$STO fixed OPEX ($T_{LOG-STO}^{fix}$) & 1 & \%/y & [8]\\
        BK$-$STO fixed OPEX ($T_{BK-STO}^{fix}$) & 1 & \%/y & [8]\\
        WC$-$STO fixed OPEX ($T_{WC-STO}^{fix}$) & 1 & \%/y & [8]\\
        BLs$-$STO fixed OPEX ($T_{BLs-STO}^{fix}$) & 2 & \%/y & based on [9]\\
        BLw$-$STO fixed OPEX ($T_{BLw-STO}^{fix}$) & 2 & \%/y & based on [9]\\
        KRAFT$-$STO fixed OPEX ($T_{KRAFT-STO}^{fix}$) & 2 & \%/y & based on [9]\\
        TMP$-$STO fixed OPEX ($T_{TMP-STO}^{fix}$) & 2 & \%/y & based on [9]\\
        RFP$-$STO fixed OPEX ($T_{RFP-STO}^{fix}$) & 2 & \%/y & based on [9]\\        
        Fixed OPEX ($T_{c}^{fix}$)* & 3 & \%/y & [2]\\
        \hline
    \end{tabular}
    
    \begin{flushleft} 
        \footnotesize
        {[1]: \citep{KPMG2025}}\\
        {[2]: \citep{IEGHG2016_pulp_paper}}\\
        {[3]: \citep{van2018}}\\
        {[4]: \citep{zuberi2022electrification}}\\
        {[5]: \citep{MEYERS2018893}}\\
        {[6]: \citep{hecking2018leitstudie}}\\
        {[7]: \citep{GALTELAND2026127723}}\\
        {[8]: \citep{KUHMAIER2016544}}\\
        {[9]: \citep{PetersTimmerhausWest2003}}\\
        {*: Used for: DE$-$BARK, CHIP, BK$-$BOIL, DIG, TURB, BLEACH, TMP, RFP and MULTI$-$BOIL} \\
    \end{flushleft} 

    \label{tab:opex_base}
\end{table}

\section{Steam turbine model}
In Section 3.2 of the main manuscript, we model the steam turbine as an extraction-condensing unit supplied with high-pressure steam from the recovery boiler. The model is based on specific enthalpies calculated with the IAPWS-IF97 fluid property method \citep{Wagner2002}. The operating conditions and efficiencies are listed in \cref{tab:turbine_conditions}.

The isentropic outlet enthalpies $\hat{h}_{is}$ are evaluated at the respective outlet pressure for an isentropic expansion from the turbine inlet conditions. The actual outlet enthalpies $\hat{h}_{act}$ follow from the definition of the isentropic efficiency $\eta_{is}$ \citep{smith2016}, i.e.,
\begin{align}
    \hat{h}_{\ell,act} = \hat{h}_{in} - \eta_{is}\,\bigl(\hat{h}_{in} - \hat{h}_{\ell,is}\bigr)
    \qquad \ell \in \{\mathrm{LP}, \mathrm{MP}\}.
\end{align}

The condensate returning from the process is assumed to be saturated liquid at the respective header pressure \citep{Panofen2025}. The resulting enthalpies are given in \cref{tab:turbine_enthalpies}.

\FloatBarrier
\begin{table}[!htb]
    \caption{Operating conditions and efficiencies of the steam turbine.}
    \centering
    \begin{tabular}{lccc}
        \hline
        Parameter & Value & Unit & Reference \\\hline
        High pressure steam temperature & 505 & \textdegree C & \citep{Kangas2014EvaluationOF} \\
        High pressure steam pressure & 103 & bar & \citep{Kangas2014EvaluationOF} \\
        Medium pressure steam pressure & 15 & bar & \citep{Panofen2025} \\
        Low pressure steam pressure & 5 & bar & \citep{Panofen2025} \\
        Condenser pressure & 0.07 & bar & \citep{Kangas2014EvaluationOF} \\
        Turbine electrical efficiency & 0.97 & -- & \citep{Panofen2025} \\
        Turbine mechanical efficiency & 0.98 & -- & \citep{Panofen2025} \\
        Turbine isentropic efficiency & 0.70 & -- & \citep{Panofen2025} \\
        \hline
    \end{tabular}
    \label{tab:turbine_conditions}
\end{table}

\begin{table}[!htb]
    \caption{Specific enthalpies of the steam turbine model, calculated with the IAPWS-IF97 formulation \citep{Wagner2002} from the conditions in \cref{tab:turbine_conditions}. $T_{sat}$ is the saturation temperature at the respective pressure and $\hat{h}^{ret}$ is the specific enthalpy of the saturated condensate returning from the process.}
    \centering
    \begin{tabular}{lcccc}
        \hline
         & $T_{sat}$ & $\hat{h}_{is}$ & $\hat{h}_{act}$ & $\hat{h}^{ret}$ \\
         & in \textdegree C & \multicolumn{3}{c}{in kJ\,kg$^{-1}$} \\\hline
        High pressure inlet & -- & \multicolumn{2}{c}{$\hat{h}_{in} = 3384.3$} & -- \\
        Medium pressure (MP) & 198.3 & 2866.5 & 3021.8 & 844.7 \\
        Low pressure (LP) & 151.8 & 2653.8 & 2873.0 & 640.2 \\
        Condensing section & 39.0 & 2048.6 & -- & -- \\
        \hline
    \end{tabular}
    \label{tab:turbine_enthalpies}
\end{table}
\FloatBarrier

\section{Reactions and lower heating values}\label{sec:reactions}

The chemical reactions for hydrogen production and fuel combustion are summarized in \cref{tab:reactions}, and the corresponding lower heating values (LHVs) of the fuels are shown in \cref{tab:LHV}. For hydrogen and natural gas, the LHVs are calculated from the reaction enthalpies. For the wood chips, we consider a value from literature for a moisture content of 35\%, whereas for wood bark we calculate the LHV as described in \cref{sec:process_SI}. The combustion of the concentrated black liquor in the recovery boiler is not modeled by a stoichiometric reaction, but by specific coefficients per air-dry tonne of pulp for the steam production, i.e., 6.9 t\textsubscript{steam}/t\textsubscript{AD pulp} \citep{IEGHG2016_pulp_paper}, and for the biogenic emissions, i.e., 2000 kg\textsubscript{CO\textsubscript{2}}/t\textsubscript{AD pulp} \citep{Kuparinen2019}. For bark combustion, we account for the biogenic emissions based on the carbon content of the dry bark, i.e., 0.499 kg\textsubscript{C}/kg\textsubscript{dry bark} \citep{Kangas2014EvaluationOF}.

\begin{table}[!htb]
    \caption{Reactions for the hydrogen production and fuel combustion.}
    \centering
    \begin{tabular}{ll}
        \hline
        Unit operation & Reaction \\
        \hline
        Water electrolysis  & \ce{H2O -> H2 + 1/2 O2} \\
        Hydrogen combustion  & \ce{H2 + 1/2 O2 -> H2O} \\
        Natural gas combustion & \ce{CH4 + 2 O2 -> CO2 + 2H2O} \\
        Wood chips combustion & \ce{CH_{1.44}O_{0.66} + 1.03 O2 -> 0.72 H2O + CO2} \\
        \hline 
    \end{tabular}
    \label{tab:reactions} 
\end{table}
    
\begin{table}[!htb]
    \caption{Lower heating values of fuels}
    \centering
    \begin{tabular}{llll}
        \hline
        Fuel & Value & Unit & Reference\\
        \hline
        Hydrogen  &  241.83 & kJ/mol & \citep{felder2020elementary}\\
        Natural gas & 802.77 & kJ/mol & \citep{mcallister2011fundamentals}\\
        Wood chips & 12.45 & MJ/kg & \citep{10.1007/978-1-59259-837-3_4}\\
        Bark & 6.25 & MJ/kg & Calculated from \citep{Kangas2014EvaluationOF, felder2020elementary}\\
        \hline 
    \end{tabular}
    \label{tab:LHV}
\end{table}

\section{Operational flexibility of the process units}\label{sec:dynamics_SI}

In Section 3.3 of the main manuscript, we introduce operational constraints for the quasi steady-state process operation that depend on the operation of the process units. We classify the process units as continuous, i.e., units that cannot be switched off, and non-continuous, i.e., units that can be switched off. In addition, we assign a minimum part load to each unit. \cref{tab:SM_flexibility} shows the operational flexibility parameters and assumptions. 

\citet{INGVARSSON2023100401} evaluate the flexibility of a chemical pulp mill and assume a flexibility span of 0 to 120\% of the steady-state capacity for the wood yard, i.e., it can be operated at any load down to zero, and \citet{SiahchehreKholerdi2022} confirm that the wood chips production unit requires short shut-down times. We therefore consider that the de-barking drum and the chipper can be switched off and operated without a minimum part load.

Similarly, \citet{HELIN20171681} and \citet{ADETUNJI20252578} state that mechanical pulping units can provide short-term flexibility by switching them off, and \citet{Klobasa2009} states that thermomechanical pulping units can be shut down at short notice. We therefore consider that the thermomechanical plant can be switched off and, as no minimum part load is reported, assume that it can be operated without one. For the recycled fiber plant, \citet{Klobasa2009} state that the pulpers used for wastepaper processing are suitable for load management, and \citet{Gils2015} assumes a minimum utilization level of 0\%, which we adopt, i.e., this unit can be operated at any load down to zero.

For the chemical pulping process, in particular the digester plant, the pulp bleaching, and the recausticizing plant, no minimum load is reported in the literature. \cite{Santos2012IntegratedPA} model the digester as a continuous unit that is never idle. We therefore assume that these units cannot be switched off and that they operate at their nominal capacity in all time steps. For the units of the chemical recovery cycle and the bark boiler, \cite{INGVARSSON2023100401} reports minimum loads of 80\% for the evaporation process, 60\% for the recovery boiler and the bark boiler, and 50\% for the steam turbine. We therefore assume that these units cannot be switched off, and we adopt the reported values as minimum part loads. In addition, we assume the same minimum part load for the multi-fuel boiler as for the bark boiler. 

For the paper machine, \cite{Klobasa2009} state that high utilization rates are targeted, which leaves little room for load shifting, although the throughput can be regulated to a limited extent. Accordingly, \cite{Gils2015} reports a minimum part load of 70\%, which we adopt. Moreover, \cite{SiahchehreKholerdi2022} report minimum turning-off times of 500--620 min for a paper production line. We therefore consider that the paper machine cannot be switched off.

\cite{HELIN20171681} model two electric boilers that can be quickly activated to supply steam to the pulp production processes, since electric boilers can ramp to full power within seconds and adjust their power consumption very fast. We therefore assume that this unit can be switched off. Regarding the high-temperature heat pump, we adopt the minimum part load of 30\% reported by \cite{Everllence2024} for heat pumps driven by turbo compressors. Finally, we assume a minimum part load of 20\% for both electrolyzers based on \cite{BUTTLER20182440}.

\begin{table}[htbp]
\centering
\caption {Parameters and assumptions to evaluate the operational flexibility of the process units considered in the superstructure. Units that cannot be shut down operate above their minimum part load in all time steps. Labels in parentheses refer to the abbreviations of the process units in Fig. 3 of the main manuscript.}
\label{tab:SM_flexibility}
\footnotesize
\begin{tabular}{@{}lcccc@{}}
\toprule
Process unit & Shut-down & Flexible load & Min. part load  & Reference \\
\midrule
De-barking drum (DE-BARK) & Yes & Yes & 0\% & Based on [1], [2] \\
Chipper (CHIP) & Yes & Yes & 0\% & Based on [1], [2] \\
Kraft cooking plant (DIG) & No & No$^*$ & 100\%$^*$ & Based on [3] \\
Bleaching section (BLEACH) & No$^*$ & No$^*$ & 100\%$^*$  & Assumption \\
Evaporator (EVAP) & No & Yes & 80\% & [1] \\
Recovery boiler (REC-BOIL) & No & Yes & 60\% & [1] \\
Recausticizing plant (RECAUST) & No$^*$ & No$^*$ & 100\%$^*$ & Assumption \\
Steam turbine (TURB) & No & Yes & 50\% & [1] \\
Thermomechanical plant (TMP) & Yes & Yes & 0\%$^*$ & [4], [6], [7] \\
Recycled fiber plant (RFP) & Yes & Yes & 0\% & [4], [5] \\
Paper making system (PAPER-SYS) & No & Yes & 70\% & [2], [4], [5] \\
Bark boiler (BK-BOIL) & No & Yes & 60\% & [1] \\
Multi-fuel boiler (MULTI-BOIL) & No$^*$ & Yes & 60\%$^*$ & Assumed based on [1]\\
Electric boiler (EL-BOIL) & Yes & Yes & 0\%$^*$ & [6] \\
High-temperature heat pump (HT-HP) & Yes$^*$ & Yes & 30\% & [8] \\
Alkaline electrolyzer (AEL) & Yes$^*$ & Yes & 20\% & Based on [9]\\
PEM electrolyzer (PEMEL) & Yes$^*$ & Yes & 20\% & Based on [9]\\
\bottomrule
\end{tabular}
\begin{flushleft} 
        \footnotesize
        {[1]: \citep{INGVARSSON2023100401}}\\
        {[2]: \citep{SiahchehreKholerdi2022}}\\
        {[3]: \citep{Santos2012IntegratedPA}}\\
        {[4]: \citep{Klobasa2009}}\\
        {[5]: \citep{Gils2015}}\\
        {[6]: \citep{HELIN20171681}}\\
        {[7]: \citep{ADETUNJI20252578}}\\
        {[8]: \citep{Everllence2024}}\\
        {[9]: \citep{BUTTLER20182440}}\\        
        {*: Assumption}
    \end{flushleft} 
\end{table}

\section{Influence of the number of clusters}
\begin{figure}[htbp]
    \centering
    
    \begin{subfigure}[b]{0.5\textwidth}
        \centering
        \includegraphics[width=\textwidth]{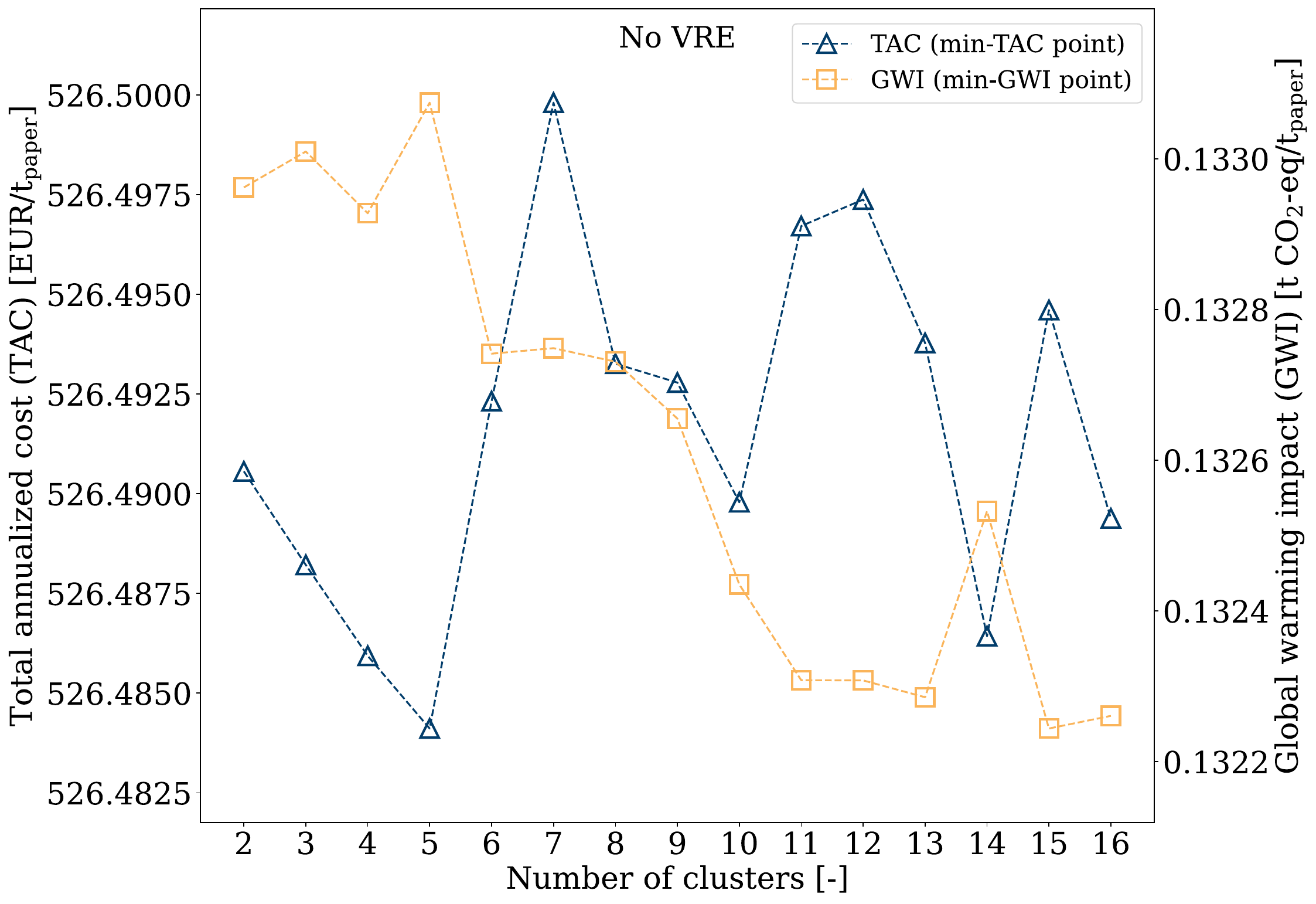}
        
    \end{subfigure}
    \hfill
    \begin{subfigure}[b]{0.47\textwidth}
        \centering
        \includegraphics[width=\textwidth]{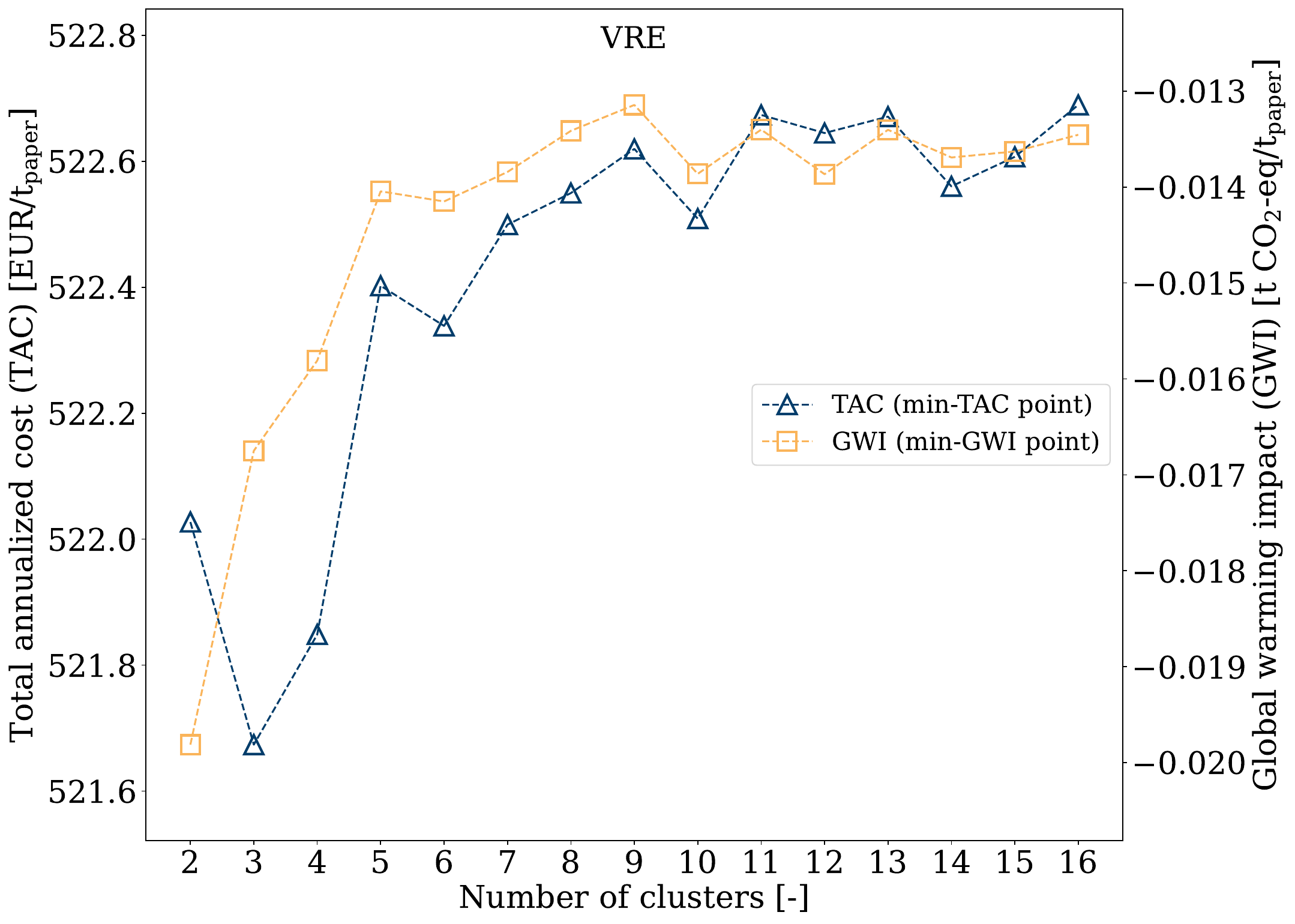}
        
    \end{subfigure}
    
    \caption{TAC (left axis) and GWI (right axis) of the Kraftliner scenarios for different number of clusters. The left panels show scenarios without and the right panels scenarios with installation of variable renewable electricity (VRE).}   
    \label{fig:cluster_sens_kraft}
\end{figure}

\begin{figure}[htbp]
    \centering
    
    \begin{subfigure}[b]{0.49\textwidth}
        \centering
        \includegraphics[width=\textwidth]{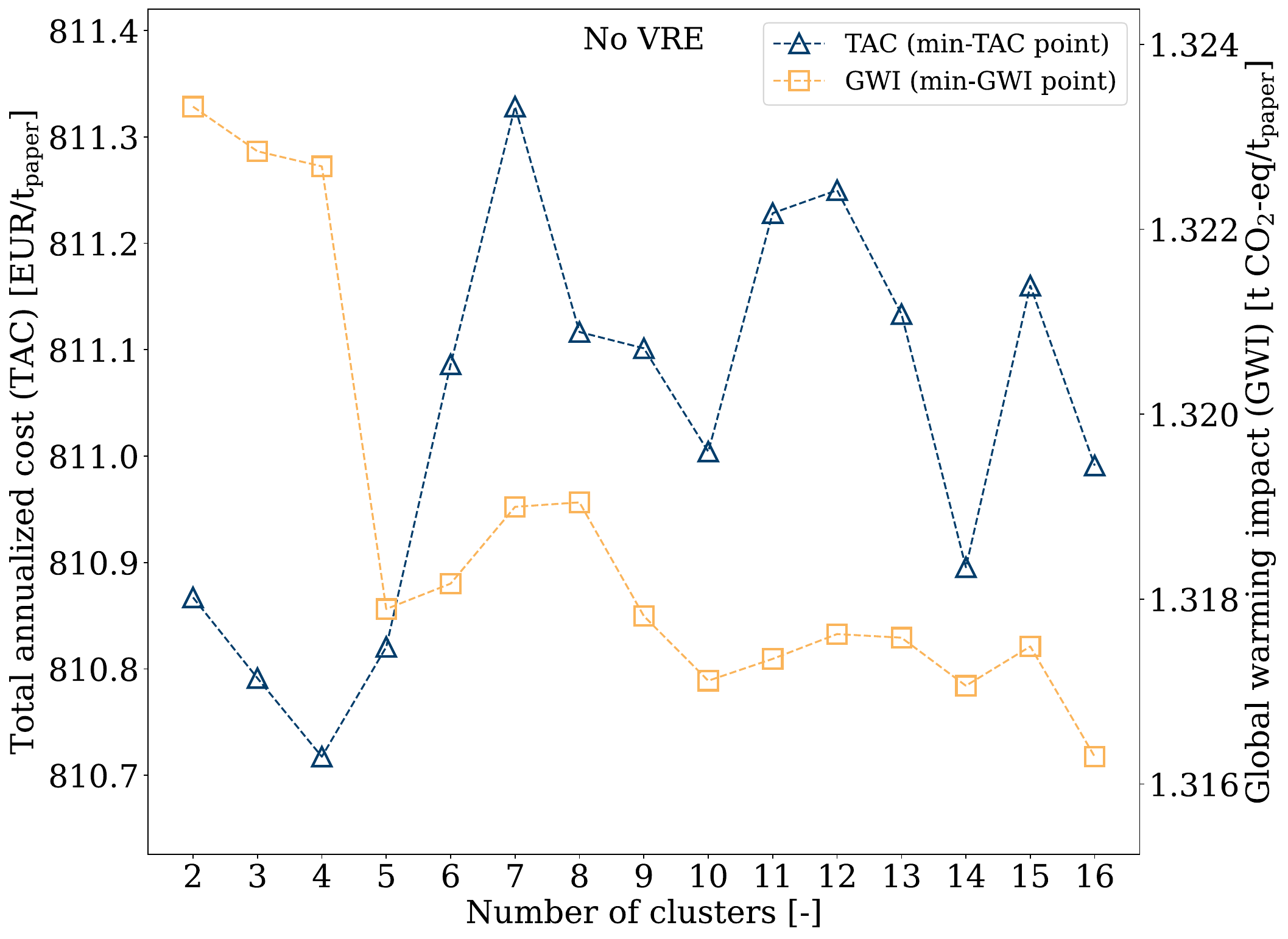}
        
    \end{subfigure}
    \hfill
    \begin{subfigure}[b]{0.48\textwidth}
        \centering
        \includegraphics[width=\textwidth]{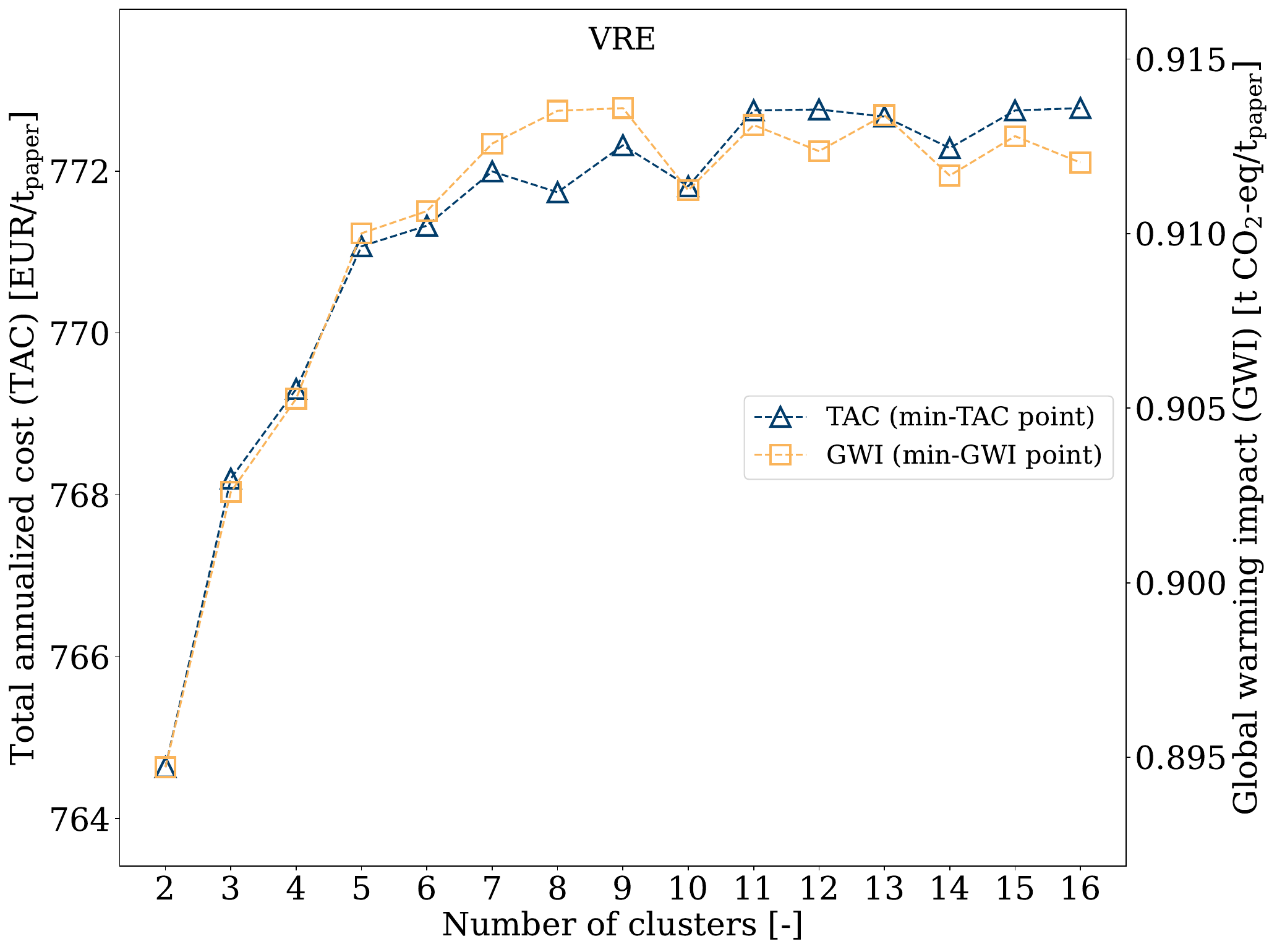}
        
    \end{subfigure}
    
    \caption{Total annualized cost (TAC, left axis) and global warming impact (GWI, right axis) of the Folding boxboard scenarios for different number of clusters. The left panels show scenarios without and the right panels scenarios with installation of variable renewable electricity (VRE).}
    \label{fig:cluster_sens_box}
\end{figure}

\begin{figure}[htbp]
    \centering
    
    \begin{subfigure}[b]{0.49\textwidth}
        \centering
        \includegraphics[width=\textwidth]{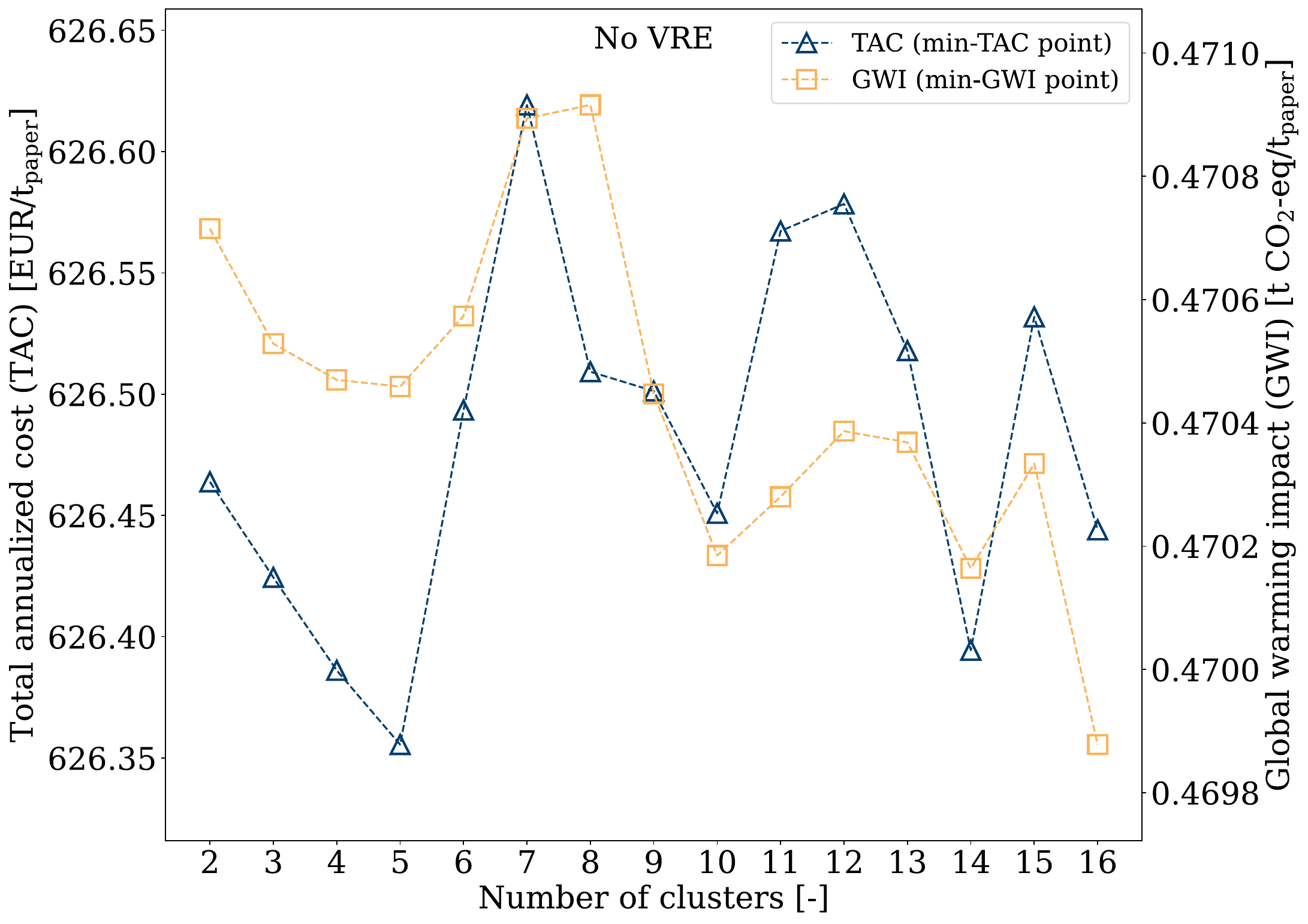}
        
    \end{subfigure}
    \hfill
    \begin{subfigure}[b]{0.48\textwidth}
        \centering
        \includegraphics[width=\textwidth]{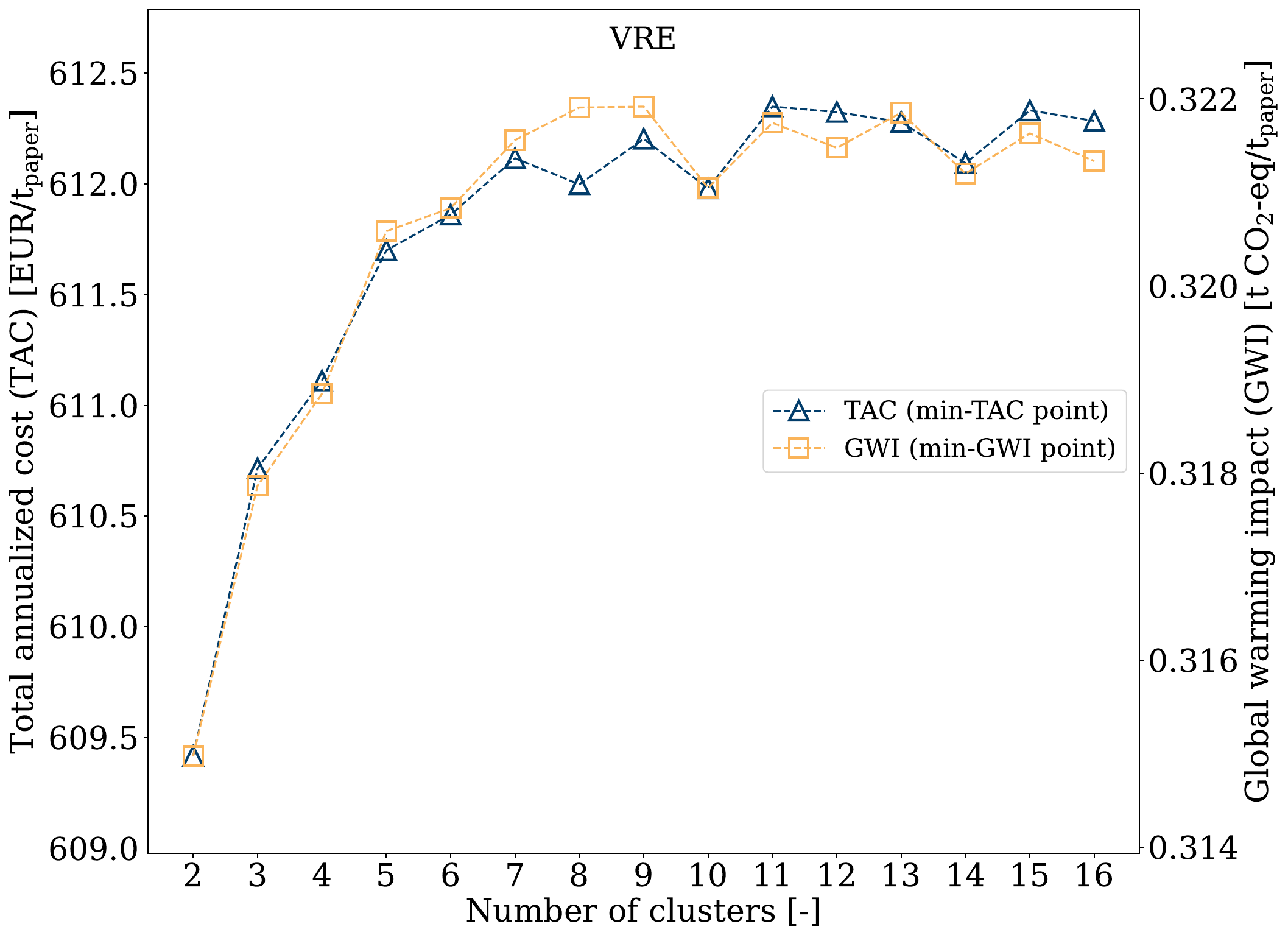}
        
    \end{subfigure}
    
    \caption{Total annualized cost (TAC, left axis) and global warming impact (GWI, right axis) of the Testliner scenarios for different number of clusters. The left panels show scenarios without and the right panels scenarios with installation of variable renewable electricity (VRE).}
    \label{fig:cluster_sens_test}
\end{figure}

We solve each scenario, defined in Section 4.1 of the main manuscript, for 2 to 16 representative days, and we show the resulting economic (total annualized costs (TAC)) and the environmental (global warming impact (GWI)) objectives, see \cref{fig:cluster_sens_kraft}, \cref{fig:cluster_sens_box} and \cref{fig:cluster_sens_test}. Solving the full 8400-hour (350 operating days) problem is computationally prohibitive for the present model. 

The (TAC) is evaluated at the min-TAC Pareto point and the GWI at the min-GWI point. \cref{fig:cluster_sens_kraft}, \cref{fig:cluster_sens_box} and \cref{fig:cluster_sens_test} show the objective values as a function of the number of representative days for the twelve scenarios. 

The objective values do not increase or decrease monotonically with the number of representative days. Instead, for roughly 8 and more they fluctuate within a narrow band that does not narrow further as the the number of representative days increases. We therefore adopt $K = 8$ for the analysis in the main manuscript.

\section{Supporting figures for the steady-state process operation}

\begin{figure}[!ht]
\centering
  \includegraphics[width=0.6\textwidth]{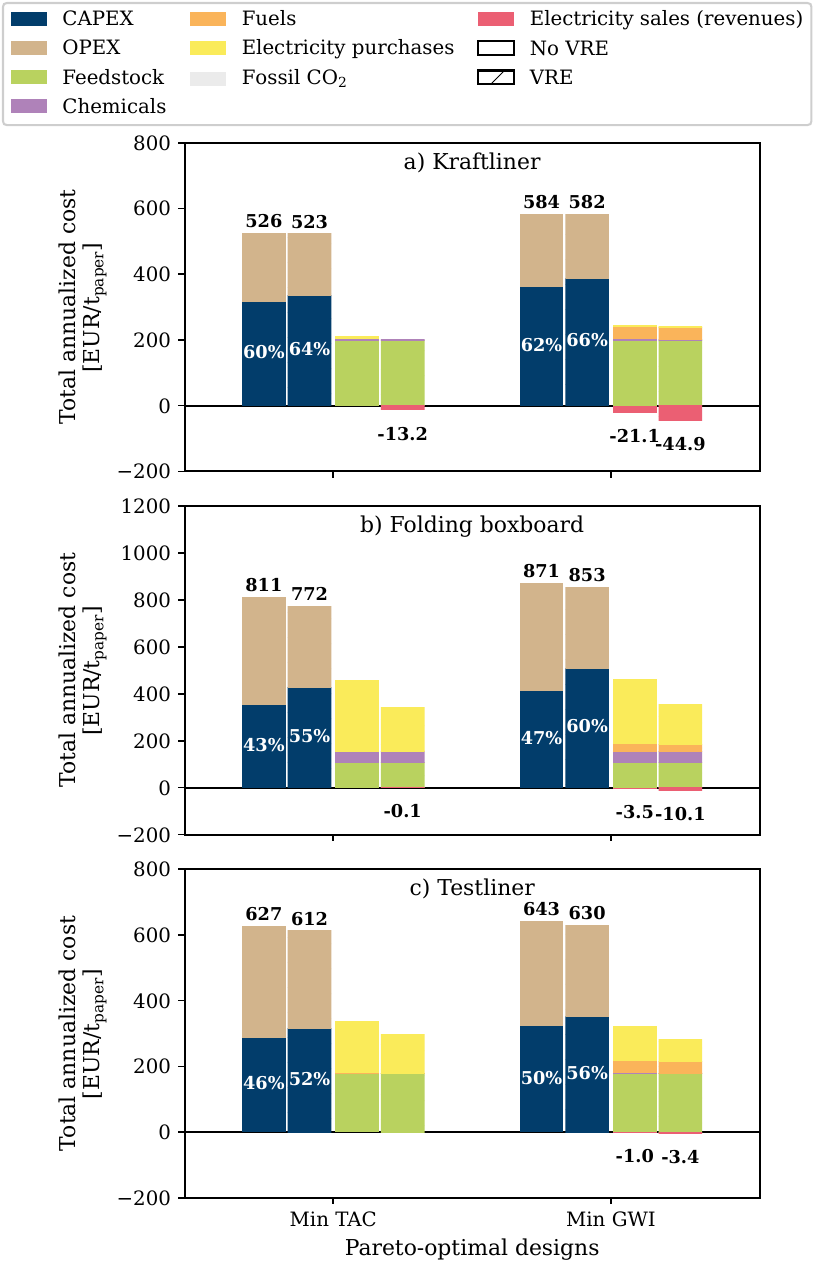}
\caption{Contributions of OPEX and CAPEX to the TAC and breakdown of OPEX for the min-TAC and min-GWI designs of Fig. 4 of the main manuscript, i.e., for three packaging paper and board grades: a) kraftliner, b) folding boxboard, and c) testliner. Results are shown for scenarios without variable renewable electricity (VRE) generation units (plain bars) and with variable renewable electricity (VRE) generation units (hatched bars). Negative values denote the revenues from the electricity sold to the market.
\label{fig:steady_costs}
} 
\end{figure}

In Section 4.1 of the main manuscript, we discuss the optimal designs for the steady-state process operation. \cref{fig:steady_costs} shows the cost breakdown of the corresponding min-TAC and min-GWI designs.

VRE generation units reduce the TAC of both the min-TAC and the min-GWI designs by 0.2 to 4.9\%, although they increase the CAPEX by up to 7.5\% for the kraftliner, 23.1\% for the folding boxboard and 9.7\% for the testliner. The largest CAPEX increase occurs for the folding boxboard, as its admissible capacity is the largest, i.e., 62.9 MW per technology against 22.7 and 23.1 MW for the kraftliner and the testliner. The recovery of the additional investment depends on whether the site purchases electricity from the grid. For the folding boxboard and the testliner, the VRE generation units reduce the electricity purchases by up to 38.5 and 36.9\%, respectively, so that their TAC decreases by up to 4.9 and 2.3\%. For the kraftliner, which purchases little electricity, the additional CAPEX is instead mainly offset by the revenues from selling the surplus electricity, so that its TAC decreases by 0.8\% at most.

The OPEX distribution differs between the three paper grades, in particular regarding electricity. In the min-TAC designs without VRE generation units, electricity purchases account for 66.8 and 47.0\% of the OPEX of the folding boxboard and the testliner, respectively, against only 4.5\% for the kraftliner, for which the feedstock is the dominant share (93.8\%). For the testliner, the OPEX of the min-GWI designs is lower than that of the min-TAC designs, as the wood chips replace the electricity purchased for the HT-HP at a lower cost. The revenues from selling electricity in the min-GWI designs with VRE generation units reach 44.9 EUR/t\textsubscript{paper} for the kraftliner against 10.1 and 3.4 EUR/t\textsubscript{paper} for the folding boxboard and the testliner. In the kraftliner, the surplus comes mainly from the steam turbine, which already yields 21.1 EUR/t\textsubscript{paper} in the min-GWI design without VRE generation units. 

\FloatBarrier

\section{Supporting information for the flexible process operation}

\cref{tab:storage_minTAC,tab:storage_minGWI,tab:storage_minGWI_energy} show the optimal capacities of the storage units installed in the min-TAC and min-GWI flexible designs. For material storage, the maximum outflow of the corresponding upstream unit operation is also given, which indicates how many hours of operation each storage unit can buffer.

In the min-TAC designs, only material storage is installed, i.e., bark, stripped logs and wood chips and, for the folding boxboard, thermomechanical pulp. The storage of bark and wood chips buffers 6 to 8 hours of operation at maximum outflow, the storage of stripped logs 10 to 18 hours, and the thermomechanical pulp storage of the folding boxboard only 2 hours. This difference can be attributed to the investment cost, as pulp is stored in tanks, whereas logs, chips and bark are stored in outdoor stockpiles.

\begin{table}[!ht]
\caption{Optimal capacities of the material storage units in the \textbf{min-TAC} flexible designs and maximum outflow of the corresponding upstream unit operation, for three packaging paper and board grades with variable renewable electricity (VRE) generation units: a) kraftliner, b) folding boxboard and c) testliner.}
\centering\begin{tabular}{llll}
\hline
\multicolumn{4}{l}{(a) Kraftliner} \\
\hline
Storage material &
\makecell[l]{Capacity\\\,[ton]} &
Upstream unit operation &
\makecell[l]{Maximum outflow\\\,[ton/h]} \\
\hline
Bark            & 65 & De-barking drum & 11\\
Stripped logs            & 1,275 & De-barking drum & 120 \\
Wood chips                 & 1,533  & Chipper & 224 \\
\hline
\multicolumn{4}{l}{(b) Folding boxboard} \\
\hline
Storage material &
\makecell[l]{Capacity\\\,[ton]} &
Upstream unit operation &
\makecell[l]{Maximum outflow\\\,[ton/h]} \\
\hline
Bark            & 76 & De-barking drum & 10\\
Stripped logs            & 1,116 & De-barking drum & 106\\
Wood chips                 & 1,416  & Chipper & 228 \\
Thermomechanical pulp         & 624  & Thermomechanical plant & 358 \\
\hline
\multicolumn{4}{l}{(c) Testliner} \\
\hline
Storage material &
\makecell[l]{Capacity\\\,[ton]} &
Upstream unit operation &
\makecell[l]{Maximum outflow\\\,[ton/h]} \\
\hline
Bark            & 6 & De-barking drum & 1\\
Stripped logs            & 217 & De-barking drum & 12\\
Wood chips                 & 229  & Chipper & 32\\
\hline
\end{tabular}
\FloatBarrier
 \label{tab:storage_minTAC}
\end{table}
\FloatBarrier 

In the min-GWI designs, the storage extends to the pulping line and the recovery cycle, i.e., kraft pulp, recycled fiber or thermomechanical pulp, and weak and strong black liquor are stored in the three grades, and the low- and medium-pressure steam accumulators and the battery are installed. The material storage units buffer up to 4 hours of operation at maximum outflow. This follows from the assumed over-capacity, i.e., a unit oversized by a factor of five produces the daily demand in about five hours, so that its storage has to supply the downstream units for the rest of the day. In contrast, the storage of stripped logs is negligible, as the de-barking drum and the wood chipper are operated at nearly the same throughput during the same hours.  The resulting capacities of 3 to 5 t have a cost far below the optimality tolerance of 0.1\% and are therefore not meaningful. The battery is installed at its maximum admissible capacity, i.e., 45, 126 and 46 MWh for the kraftliner, the folding boxboard and the testliner.

\begin{table}[!ht]
\caption{Optimal capacities of the material storage units in the \textbf{min-GWI} flexible designs and maximum outflow of the corresponding upstream unit operation, for three packaging paper and board grades with variable renewable electricity (VRE) generation units: a) kraftliner, b) folding boxboard and c) testliner.}
\centering\begin{tabular}{llll}
\hline
\multicolumn{4}{l}{(a) Kraftliner} \\
\hline
Storage material &
\makecell[l]{Capacity\\\,[ton]} &
Upstream unit operation &
\makecell[l]{Maximum outflow\\\,[ton/h]} \\
\hline
Bark            & 125 & De-barking drum & 32\\
Stripped logs            & 3 & De-barking drum & 326 \\
Wood chips                 & 1,307  & Chipper & 327 \\
Kraft pulp                 & 307  & Digester & 119 \\
Recycled fiber pulp         & 2,920  & Recycled fiber pulp plant & 760 \\
Weak black liquor         & 179  & Digester & 100 \\
Strong black liquor         & 39  & Evaporator & 24 \\
\hline
\multicolumn{4}{l}{(b) Folding boxboard} \\
\hline
Storage material &
\makecell[l]{Capacity\\\,[ton]} &
Upstream unit operation &
\makecell[l]{Maximum outflow\\\,[ton/h]} \\
\hline
Bark            & 90 & De-barking drum & 23\\
Stripped logs            & 4 & De-barking drum & 238\\
Wood chips                 & 654  & Chipper & 237 \\
Thermomechanical pulp         & 6,332  & Thermomechanical plant & 1,660 \\
Kraft pulp                 & 154  & Digester & 60 \\
Weak black liquor         & 73  & Digester & 50 \\
Strong black liquor         & 16  & Evaporator & 12 \\
\hline
\multicolumn{4}{l}{(c) Testliner} \\
\hline
Storage material &
\makecell[l]{Capacity\\\,[ton]} &
Upstream unit operation &
\makecell[l]{Maximum outflow\\\,[ton/h]} \\
\hline
Bark            & 18 & De-barking drum & 5\\
Stripped logs            & 5 & De-barking drum & 46\\
Wood chips                 & 187  & Chipper & 47\\
Recycled fiber pulp         & 8,762  & Recycled fiber pulp plant & 2,287 \\
Kraft pulp                 & 44  & Digester & 17 \\
Weak black liquor         & 26  & Digester & 14 \\
Strong black liquor         & 6  & Evaporator & 3 \\
\hline
\end{tabular}
\FloatBarrier \label{tab:storage_minGWI}
\end{table}
\FloatBarrier

\begin{table}[!ht]
\caption{Optimal capacities of the energy storage units in the \textbf{min-GWI} flexible designs for three packaging paper and board grades with variable renewable electricity (VRE) generation units: a) kraftliner, b) folding boxboard and c) testliner.}
\centering\begin{tabular}{lccc}
\hline
\makecell[l]{Storage unit} &
\makecell{Kraftliner\\\,[MWh]} &
\makecell{Folding boxboard\\\,[MWh]} &
\makecell{Testliner\\\,[MWh]} \\
\hline
Low-pressure steam accumulator    & 30  & 20  & 53 \\
Medium-pressure steam accumulator & 230 & 150 & 33 \\
Battery                           & 45  & 126 & 46 \\
\hline
\end{tabular} \label{tab:storage_minGWI_energy}
\end{table}
\FloatBarrier

\bibliographystyle{elsarticle-harv}
\bibliography{BibTex.bib}